\documentclass[12pt]{article}

\usepackage{amsmath,amssymb,mathabx}
\usepackage{mathrsfs,upgreek,calligra}
\usepackage{amsthm}
\usepackage{dsfont}
\usepackage[utf8]{inputenc}
\usepackage[T1]{fontenc}
\usepackage{lmodern} 
\usepackage{ucs}
\usepackage{fullpage}
\usepackage{booktabs}  
\usepackage{pgfplots}\pgfplotsset{compat=1.18}
\usepackage{graphicx}
\usepackage{caption}
\usepackage{subcaption}

\usepackage{array}
\usepackage{multicol}
\usepackage{multirow}
\usepackage{color}
\usepackage{authblk}
\usepackage{esint}
\usepackage{enumitem,hyperref}

\usepackage{accents}

\usepackage{tikz}
\usetikzlibrary{decorations}
\usetikzlibrary{decorations.pathreplacing}
\usetikzlibrary{arrows}

\newtheorem{theorem}{Theorem}

\newtheorem{lemma}{Lemma}[section]

\newtheorem{rmk}[lemma]{Remark}
\newtheorem{proposition}[lemma]{Proposition}

\newtheorem{coro}[lemma]{Corollary}

\DeclareMathAlphabet{\mathpzc}{OT1}{pzc}{m}{it}
\DeclareMathAlphabet{\mathcalligra}{T1}{calligra}{m}{n}
\newcommand*{\overbigdot}[1]{%
   \accentset{\mbox{\large\bfseries .}}{#1}}

\makeatletter
\def\namedlabel#1#2{\begingroup
    #2%
    \def\@currentlabel{#2}%
    \phantomsection\label{#1}\endgroup
}
\makeatother

\makeatletter
\renewcommand*{\eqref}[1]{%
  \hyperref[{#1}]{\textup{\tagform@{\ref*{#1}}}}%
}
\makeatother

\newcommand{\QED}{\mbox{}\hfill \raisebox{-0.2pt}{\rule{5.6pt}{6pt}\rule{0pt}{0pt}} \medskip\par}
\newcommand{\Sph}{\mathbb{S}^{N-1}}
\newcommand{\Sym}{\mathrm{Sym}}
\newcommand{\Symp}{\mathrm{Sym}^{+}}
\newcommand{\Symc}{\overline{\mathrm{Sym}}_+}

\newcommand{\R}{\mathbb{R}}

\newcommand{\cP}{\mathcal{P}}
\newcommand{\cH}{\mathcal{H}}
\newcommand{\cB}{\mathcal{B}}
\newcommand{\cI}{\mathcal{I}}
\newcommand{\cE}{\mathcal{E}}
\newcommand{\cG}{\mathcal{G}}
\newcommand{\cV}{\mathcal{V}}
\newcommand{\cS}{\mathcal{S}}
\newcommand{\cJ}{\mathscr{J}}

\newcommand{\ds}{\displaystyle}
\newcommand{\ud}{\, {\mathrm{d}}}

\DeclareMathOperator{\Tr}{Tr}
\DeclareMathOperator{\dist}{dist}

\title{Ellipsoidal equilibria for anisotropic Riesz energies\\ with quadratic confinement}

\author[1]{Thierry~Goudon\thanks{ {\tt thierry.goudon@univ-cotedazur.fr}}}

\date{}

\affil[1]{\small Universit\'e C\^ote d'Azur, CNRS, Inria, LJAD

Parc Valrose, F-06108 Nice, France}

\begin{document}
\maketitle

\begin{abstract}
We consider the minimization among probability measures of Riesz energies with a quadratic, but non isotropic, confining potential. We show that the minimizers are given by Barenblatt-type profiles supported 
on ellipsoids. The results cover the case of Riesz potentials, on 
 the full range $0<s\leq 2$, $s<\frac N2$ for the underlying  fractional Laplacian and in any space dimension, and their perturbations by even and homogeneous kernels
when
 $0<s< 1$. 
The analysis relies on Ferrers-type formulae and the Euler-Lagrange conditions lead to a matrix equation for determining the profile depending on the confining 
term. This equation can be interpreted as  the optimality condition of a strictly convex minimization problem
and  is amenable to a numerical treatment in order to effectively identify the profile.
\end{abstract}

\vspace*{.5cm}
{\small
Euler--Lagrange conditions. Ferrers formula. 
\\[.4cm]

\noindent{\bf Math.~Subject Classification.} 
31B15 %: potentials and capacity, harmonic measure, extremal length and related notions in two dimensions. mathscinet.ams.org
31A15 %: potentials and capacities, extremal length, in higher-dimensional potential theory. 
%49J20: existence theories for optimal control problems involving PDEs. mathscinet.ams.org
49K20 %: optimality conditions for problems involving PDEs. mathscinet.ams.org
%35J20: variational methods for second-order elliptic equations.

\section{Introduction}

This paper is concerned with the minimization, among probability measures on $\R^N$, of energies of the form
\[
\mathcal E(\mu)=\frac12\iint _{\mathbb R^N\times\mathbb R^N} W(x-y)\ud\mu(x)\ud\mu(y)+\int_{\mathbb R^N}
\Lambda x\cdot x\ud\mu(x),
\]
or 
\[
\tilde{\mathcal E}(\mu)=\frac12\iint _{\mathbb R^N\times\mathbb R^N} \big(W(x-y)+
\Lambda(x-y)\cdot(x-y) \big)
\ud\mu(x)\ud\mu(y),
\]
where $\Lambda$ is a symmetric positive definite matrix and $W$ is a perturbation of the  
 Riesz kernel 
 $$W(x)=E_s(x)h\Big(\ds\frac{x}{|x|}\Big),\qquad E_s(x)=|x|^{2s-N}, \qquad s >0.$$ 
These problems,
 which belong to the general topic of finding equilibrium measures of Coulomb and Riesz gases \cite{ST,Ser_bk},
  are motivated by many applications in 
mathematical biology,
mathematical physics \cite{chiron,DuSe}, material sciences \cite{CMMRSV1,CMMRSV2,MMRSV} or economics \cite{BMS}.
They are intended to describe competing repulsive effects at short distances and attractive effects at long distances. 
It is expected that this competition results in self-organisation and pattern formation, 
producing stable structures -- obtained as minimizers of $\cE$ or $\tilde{\cE}$ --
for dynamical problems associated to this energetic framework. 
The analysis of 
collective behaviors in life sciences, after  \cite{CuS2,CuS1,Pain,Vic2}, 
has been a strong motivation, 
with the will of understanding 
 the 
flocking of birds \cite{Parrish},
the formation of ant trails \cite{Amo, Fourc}, the schooling of fish \cite{fish}, the swarms of bacteria \cite{bact,Xue}, 
  etc.
The analysis of such phenomena has led to a very intensive research activity
\cite{Balag,Carr1,Carr2,CDM,Choksi,Lieb,ShuTadmor,Simione}; we also refer the reader to \cite{Bailo}
for a  recent overview with further  comments on relevant applications and illustrative numerical  experiments.
A further motivation for the present work  comes from the derivation of hydrodynamic 
limits from 
 kinetic 
equations in the regimes of  strong interaction forces.
The asymptotic effect is two fold: on the one hand, the macroscopic density 
converges to a minimizer 
of the energy functional $\mathcal E$, on the other hand, 
the momentum satisfies a non homogeneous version of the  incompressible Euler 
system, the lake equation \cite{chiron,GM25,GM26}. A similar asymptotics can be derived from particle systems \cite{RS}.
In order to fully justify the asymptotic analysis, detailed properties of the minimizer are requested, far beyond existence-uniqueness statements, and the present analysis fills the gap for a wide class of interaction potentials
(see Appendices of \cite{GM25,RS}).

Therefore, the understanding of the pattern structure
relies on the analysis 
of the energy functional $\cE$ or $\tilde {\cE}$
 and the determination of energy minimizers
on the set $\cP(\mathbb R^N)$ of 
probability measures on $\mathbb R^N$. 
Existence, uniqueness and  regularity properties of the global (and local) minimizers 
are thoroughly discussed in 
\cite{Abatangelo,Balag,Carr1,chiron,Carr2,CDM,
CarrilloShu,CarrilloShu2d,CarrilloShu3d,
Choksi, Lieb,GM25,GM26,
RS,Ser_bk,
 ShuTadmor,Simione}.
 A part of the analysis relies on the connection with the 
  obstacle problem satisfied by the potential $\Phi=W*\rho$. This is the starting point of the regularity theory for minimizers and their supports \cite{ARO20,CaVa,Imbert,CDM}. 
However, only in a few situations the  equilibrium measure is explicitly known.
According to the intuition, 
the convolution kernel being radially symmetric,
the case where $\Lambda=\mathbb I$ leads to
radially symmetric solutions:
 this is well-established  for the Coulomb case $s=1$, where the solution is nothing but the characteristic function of a ball.
The case of Riesz potentials has been addressed in 
\cite{Imbert, CaVa}, \cite[Theorem~5.1]{CarrilloShu};
 a synthesis of the literature and explicit formulae can be found in 
 \cite{FrMa}.
 Roughly speaking, for $0<s<2$, minimizers can be obtained from  
 the Barenblatt-type profile $$u(x)=[1-|x|^2]_+^{1-s}.$$
 In particular, we point out that 
 when $0<s<1$, $u$ is  a continuous function  that vanishes on $\Sph$, 
but when $1<s<2$, $u$ is an integrable function that blows up 
on $\Sph$, see Fig.~\ref{B_prof}.
When $2\leq s<N/2$, the minimizers become more singular,  becoming  measures supported on the sphere $\Sph$.
Such formulae rest on explicit computations of fractional Laplacians of powers of $[1-|x|^2]_+$, that can be expressed through hypergeometric functions \cite{Aba, Imbert}.

\begin{figure}[!ht]
\begin{center}\includegraphics[height=6cm]{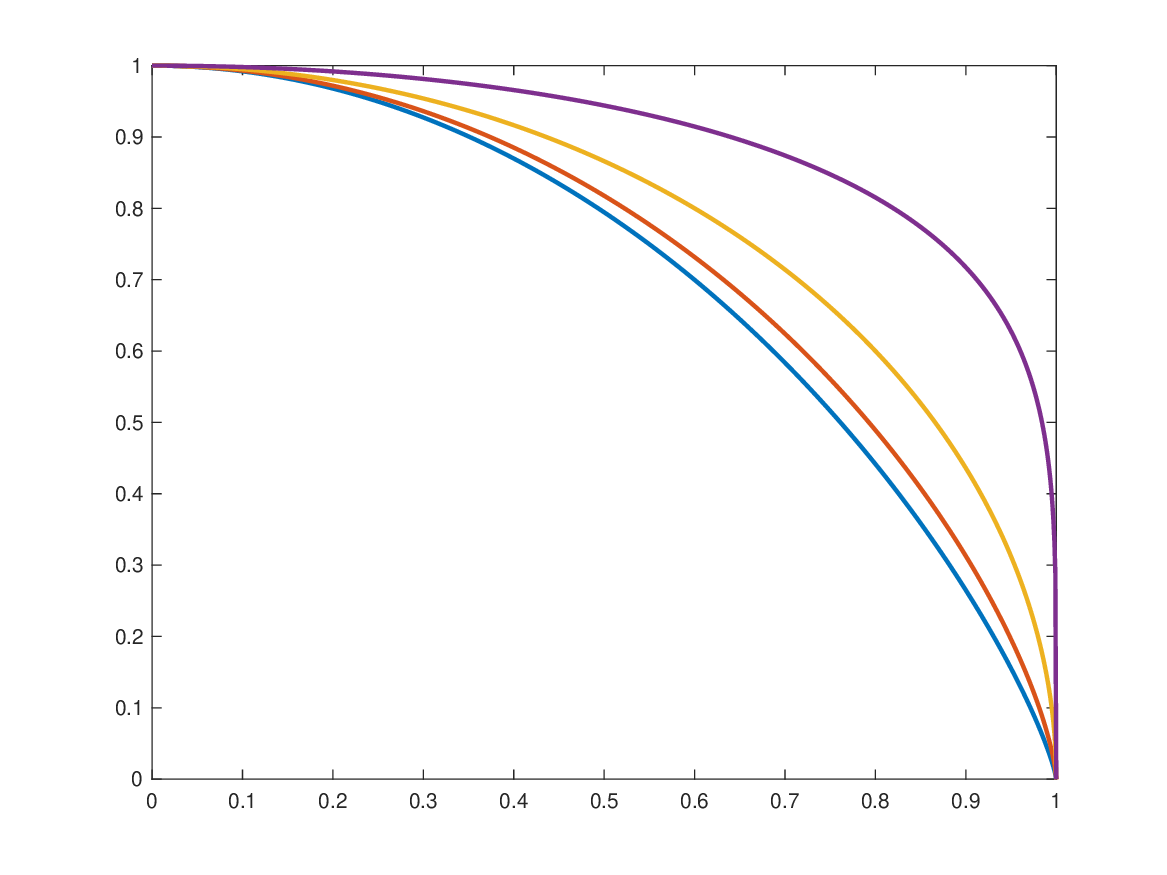}~\includegraphics[height=6cm]{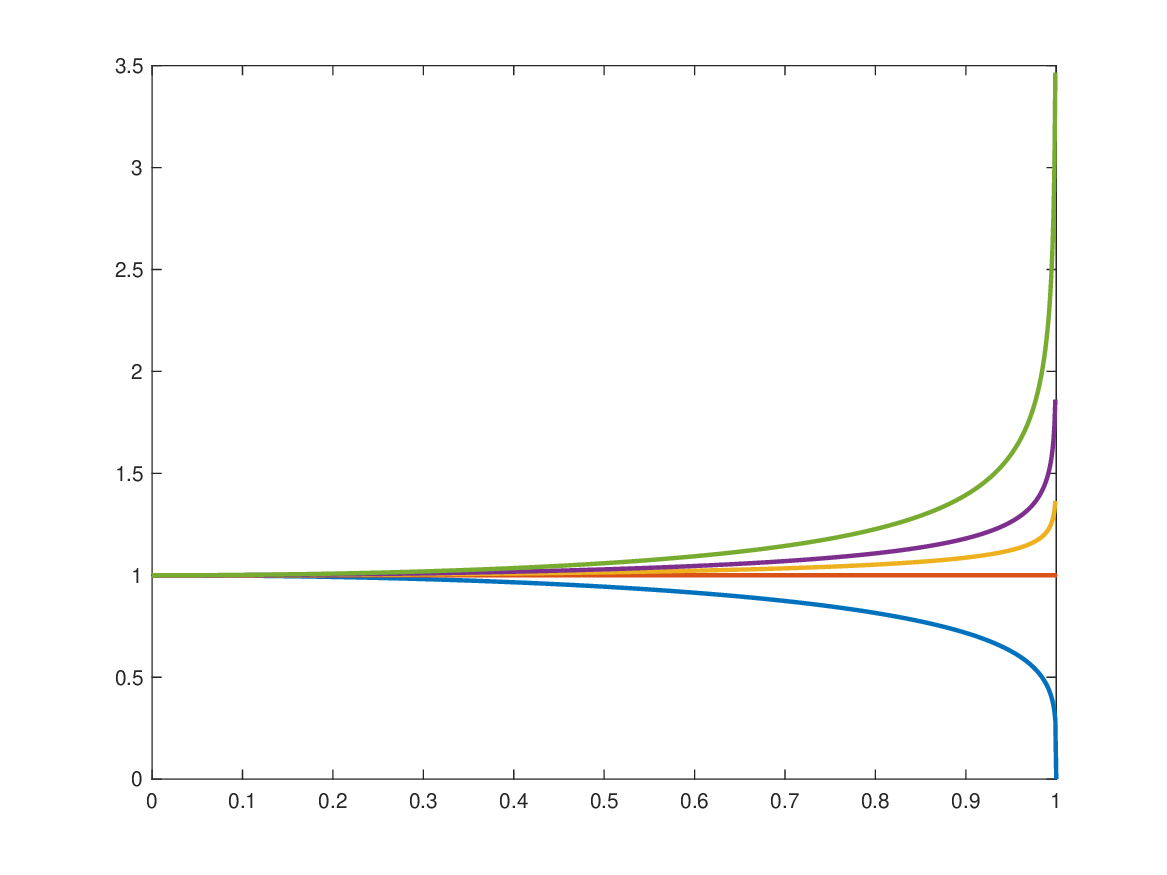}
\caption{Graph of the Barenblatt profile for 
 $s\in \{.2, .3, .5, .8\}$ (left) and for   $s\in \{.8, 1, 1.05, 1.1, 1.2\}$ (right).}\label{B_prof}
\end{center}\end{figure}

Breaking the isotropy of the kernel or of the confinement makes the support of  minimizers
more intricate, and  ellipsoids shapes emerge in many such situations. 
This is established in dimension 2 for perturbation of 
the logarithmic kernel 
in  \cite{CMMRSV1,MMRSV}. Higher-dimensional versions are studied  in \cite{CMMRSV2,MMRSV2}. For general anisotropic Coulomb kernels in dimension three, the minimizer is either the normalized characteristic function of an ellipsoid or a measure carried by a two-dimensional ellipse \cite{MMRSV3}. The persistence of ellipsoids under small even perturbations of the Coulomb kernel with the same homogeneity is proved in \cite{MMRSV}. For anisotropic Riesz-type kernels 
with the $|x|^2$ confining potential,  
explicit ellipsoids are obtained in dimension 2 and 3 \cite{CarrilloShu2d,CarrilloShu3d}, 
which can be related to
 expressions of fractional Laplacians derived in \cite{Abatangelo,Dyda}.
The problem is tackled  for higher   dimensions in \cite{FMMRSV}:
assuming $s\in(0,\frac32]\cap[\frac{N-5}2,\frac N2)$, 
 for an even and positive $h$ 
 with positive Fourier transform, 
  the minimizer is a Barenblatt-type profile on an ellipsoid. The proof relies on a Fourier representation of the potential which involves Bessel and hypergeometric functions. 
Dealing with $\Lambda\neq \mathbb I$ leads to a quite surprising fact: the shape of the support of the minimizers is still an ellipsoid, 
which can be deduced from \cite{FMMRSV} by a mere change of variables, 
but it differs from 
the level set of $\Lambda$. This is analyzed in \cite{chiron} for the Coulomb case, extending the classical computations in \cite[Chapter
VII, $\S$ 6]{Kellogg} and \cite{Chand,Ferr,Furman_1994},
and for Riesz potential in dimension 2 in \cite{GM25}, by using similar approaches as in \cite{Abatangelo,Imbert,CarrilloShu2d,CarrilloShu3d,Dyda}.

In this paper, we consider the Riesz kernel $E_s$ with an anisotropic quadratic confinement $\Lambda x\cdot x$, and even perturbations of $E_s$ with the same homogeneity. Of course, the change of variables $y=\Lambda^{1/2}x$ turns the confinement into $|y|^2$ and the kernel into $|\Lambda^{-1/2}y|^{2s-N}$,  which is of the type considered in \cite{FMMRSV}. Hence, when $0<s\le\frac32$ and $N\le5+2s$, the minimizer is known to be a Barenblatt-type profile on some ellipsoid. Our focus is mainly on the explicit dependence of this ellipsoid on $\Lambda$. We will also develop  elementary arguments that are not restricted in dimension, extending the range covered by \cite{FMMRSV}. To be more specific, we compute the Riesz potential of $[1-Ax\cdot x]_+^{1-s}$, by means of 
Ferrers-type formula. This allows us to establish a correspondence  
between the confinement $\Lambda$ and the matrix $A$ of the ellipsoid $C_A$ that supports the minimizer,
 in line with the framework established for the 
Coulomb case in \cite{chiron}. 
We derive a characterization of this correspondence in terms of the 
minimization of a strictly
convex function. 
Consequently,  when $h=1$, for $0<s<1$ and in every dimension, 
 it associates to any symmetric definite positive matrix $\Lambda$ a unique matrix $A$ that determines the minimizer
(Theorem~\ref{thm:A}). This extends the  Coulomb case $s=1$  considered in \cite{chiron} and the low dimensional case in \cite{GM25}.
Next, by means of a slicing argument, we  show that the potential of an ellipsoidal profile is a quadratic polynomial inside the ellipsoid, for every even kernel homogeneous of degree $2s-N$ with an integrable angular part. This yields the persistence of ellipsoidal minimizers under anisotropic perturbations of $E_s$, in the spirit of \cite{MMRSV}. 
Interestingly,  a non-perturbative statement applies to the range  $0<s\le\frac12$: 
any continuous, even and positive $h$ is allowed (Theorem~\ref{thm:C}),
whereas for $\frac12<s<1$ we need $h$ to be close to $1$ (Theorem~\ref{thm:B}). Independently of this, none of these results is restricted in the space dimension.
 For $1<s\le2$, the minimizers  blow up at the boundary of the ellipsoid and, for $s=2$, we obtain measures carried by this boundary (Theorem~\ref{thm:D}). 

Section~\ref{sec:prel} establishes some basic facts about the minimization problem for $\cE$ in $\cP(\R^N)$ and gives the statement of the main results. The threshold $s=\frac12$ already appears at this stage
for deciding of the positivity of the Fourier transform of the kernel $\widehat {W_h}$, which is critical to establish coercivity properties that guarantee uniqueness of minimizers.
We also bring out the central role of the Euler-Lagrange relations.
Section~\ref{sec:comp}
is devoted to the computations
of $E_s*[1-Ax\cdot x]_+^{1-s}$, showing it equals a quadratic polynomial
inside the ellipsoid $C_A=\{x\in \R^N,\, Ax\cdot x\leq 1\}$
and above it outside.
This designs the strategy to identify $A$ with respect to the confining matrix $\Lambda$.
This is done in Section~\ref{sec:unperturbed}  for the perturbation-less case ($h=1$), 
by working on a  eigenbasis of $\Lambda$ and showing that 
the Euler--Lagrange conditions reduce to the optimality condition of a strictly convex function of the squared semi-axes.
Section~\ref{sec:perturb} extends the analysis to perturbed kernels. 
A neat distinction appears between the cases $0<s\leq \frac 12$ and $s>\frac 12$.
For the former case we can find a unique symmetric definite positive matrix $A$ defining the minimizer, for very general even perturbation $h$; the latter needs smallness assumptions. 
Section~\ref{sec:large-s} discusses the case $1<s\leq 2$, when $h=1$, which leads to singular profiles, with possible blow up or concentration. 
The convex formulation is also amenable to a numerical treatment  in order to determine effectively the support $C_A$ of the minimizers: Section~\ref{sec:algorithms}  describes the resulting algorithms, illustrates the shape of the minimizers and the admissible confinements for $s>\frac32$, and reports numerical experiments on the smallness assumption of Theorem~\ref{thm:B}.

\section{Preliminary observations about the minimization problem}
\label{sec:prel}

We will make use of the Fourier transform, defined for integrable functions by 
\[\xi\in \mathbb R^N\longmapsto \widehat f(\xi)=\int_{\mathbb R^N} f(x)e^{-ix\cdot \xi}\ud x.\]
The Fourier transform of the Riesz kernel
\[x\mapsto 
E_s(x)=|x|^{2s-N},
\]
is
$\gamma_0 |\xi|^{-2s}$, with $\gamma_0=\frac{2^{2s}\pi^{N/2}\Gamma(s)}{\Gamma(\frac N2-s)}>0 $
and 
 $E_s$  is a positive multiple of the fundamental solution of $(-\Delta)^s$, see
\cite[Theorem~1.2]{Aba}, \cite[Chapter I]{Lan}.
We consider the kernel
\begin{equation}\label{eq:kernel}
W_h(x)=E_s(x)\,h\Big(\frac{x}{|x|}\Big),\qquad x\in\R^N\setminus\{0\},
\end{equation}
where $h$ is even and, at least, continuous on $\Sph$.
The kernel $W_h$  is therefore even and positively homogeneous of degree $2s-N$.
We write $\ud\theta$ for the Lebesgue measure on $\Sph$ and $|\Sph|=\frac{2\pi^{N/2}}{\Gamma(\frac N2)}$. For $g\in C^k(\Sph)$ we let $\tilde g(x)=g(\frac{x}{|x|})$ denote its extension, homogeneous of degree $0$, over $\mathbb R^N$. 
Regularity of a function $g:\Sph\to \mathbb R$ is measured by means of the norms
\begin{equation}\label{eq:Ck}
\|g\|_{C^k(\Sph)}=\max_{j\in \{0,..., k\}}\ \sup_{|x|=1}|\nabla^j\tilde g(x)|.
\end{equation}
It will be convenient to use decomposition in spherical harmonics,  see \cite{PG} and \cite[Ch.~IV, Sect.~2]{SW}:
we denote by $\cH_k$ the space of spherical harmonics of degree $k$, that is, restrictions to $\Sph$ of harmonic polynomials homogeneous of degree $k$. They provide an orthogonal decomposition $L^2(\Sph)=\bigoplus_{k\ge0}\cH_k$,  \cite[Ch.~IV, Cor.~2.3 \& 2.4, Lemma~2.18]{SW}.
Hence, for $g\in L^2(\Sph)$,  we write $g=\sum_kg_k$, $g_k\in\cH_k$.
The function $g$ is even if and only if $g_k=0$ for all odd $k$. The Laplace--Beltrami operator 
is defined by $\Delta_{\mathbb S}g=(\Delta\tilde g)|_{\Sph}$ and it
 satisfies $\Delta_{\mathbb S}Y=-k(k+N-2)Y$ for $Y\in\cH_k$, see \cite[Prop.~3.0.1]{PG}. Finally, $d_k=\dim\cH_k\le C_N(1+k)^{N-2}$ and, for $Y\in\cH_k$, we have
\begin{equation}\label{eq:sup-harmonic}
\|Y\|_{L^\infty(\Sph)}\le\Big(\frac{d_k}{|\Sph|}\Big)^{1/2}\|Y\|_{L^2(\Sph)}
\leq \Big(\frac{C_N(1+k)^{N-2}}{|\Sph|}\Big)^{1/2}\|Y\|_{L^2(\Sph)}
 ;
\end{equation}
see \cite[Ch.~IV]{SW} and \cite[Prop.~6.0.1]{PG}.

We denote by $\Sym$ the space of real symmetric $N\times N$ matrices, endowed with the Frobenius inner product $\langle H,K\rangle=\mathrm{Tr}(HK)$
and the associated norm $|H|=\sqrt{\mathrm{Tr}(H^2)}$.
We set $\lambda_{\min}(H)$ for the smallest eigenvalue of $H\in\Sym$. 
  The open cone of positive definite matrices is denoted $\Symp\subset\Sym$.   
  For $A\in\Symp$ we set
\begin{equation}\label{eq:profile}
C_A=\{x\in\R^N,\ Ax\cdot x\le 1\},\qquad u_A:x\in \mathbb R^N\mapsto [1-Ax\cdot x]_+^{1-s} .
\end{equation}
The set $C_A$ is the closed solid ellipsoid whose semi-axes are given by  $\lambda$, 
with $\frac{1}{\lambda^2}$ ranging over the eigenvalues of $A$.
For $0<s<1$,  $u_A$ is a H\"older continuous profile supported in $C_A$; for $s=1$, $u_A=\mathbf 1_{C_A}$ and  for $1<s<2$, $u_A(x)$ blows up as $x$ approaches the boundary of the ellipsoid $C_A$, a similar behavior  to 
that depicted in Fig.~\ref{B_prof}.
We keep track of the dependence of the energy with respect to $h$ and $\Lambda\in \Symp$ by denoting   \[
\mathcal E_{h,\Lambda}(\mu)=\frac12\iint _{\mathbb R^N\times\mathbb R^N} W_h(x-y)\ud\mu(x)\ud\mu(y)+\int_{\mathbb R^N}
\Lambda x\cdot x\ud\mu(x).
\]
If $h$ is the identity, we simply denote $\mathcal E_{\Lambda}(\mu)$.

\begin{rmk}
The analysis of the minimization problems for $\cE_{h,\Lambda}$ and $\tilde{\cE}_{h,\Lambda}$ are equivalent, 
the difference being only a matter of   context in which they arise.
We note that $\cE_{h,\Lambda}$ is the sum of two non negative contributions, so that it is finite when the two are finite:
 minimizers are sought in the space of probability measures with finite second order moment.
For such a measure $\mu$, we denote $   \langle x\rangle_\mu=\int x\ud\mu(x)$ and $\mu_a$ the measure such that 
$\int \varphi(x)\ud \mu_a=\int \varphi(x-a)\ud \mu$.
We observe that, on the one hand, 
$$
\tilde{\cE}_{h,\Lambda}(\mu_a)=\tilde{\cE}_{h,\Lambda}(\mu)=\cE_{h,\Lambda}(\mu)-\Lambda \langle x\rangle_\mu \cdot \langle x\rangle_\mu,$$
and, on the other hand,
$$
\cE_{h,\Lambda}(\mu_a)=\cE_{h,\Lambda}(\mu)+\Lambda a\cdot a-2a\cdot \Lambda\langle x\rangle_\mu.
$$
Since $a\mapsto \Lambda a\cdot a-2a\cdot \Lambda\langle x\rangle_\mu$ has a strict  minimum for $a=\langle x\rangle_\mu$, we get
$$\cE_{h,\Lambda}(\mu_a)> \cE_{h,\Lambda}(\mu_{\langle x\rangle_\mu})\quad \text{for any $a\in \mathbb R^N$, $a\neq \langle x\rangle_\mu$}$$
 where $\int x\ud \mu_{\langle x\rangle_\mu}=\int (x-\langle x\rangle_\mu)\ud \mu=0$.
Accordingly a minimizer of $\cE_{h,\Lambda}$ has its center of mass at 0. It also provides a minimizer $\mu^0$ for $\tilde {\cE}_{h,\Lambda}$, and 
for any $a\in \mathbb R^N$, $\mu^0_a$ is also a minimizer of 
$\tilde {\cE}_{h,\Lambda}$. 
\end{rmk}

The Riesz kernel naturally leads to introduce the homogeneous Sobolev space \cite[Section~1.3]{BCD}
\[\overbigdot{H}^{-s}(\R^N)
=\Big\{f:\R^N\to \R,\ \ds\int_{\R^N} \frac{|\widehat f(\xi)|^2}{|\xi|^{2s}}\ds\frac{\ud \xi}{(2\pi)^N}<\infty\Big\}.\] 
A key step of the analysis of the minimization problem for $\cE_{h,\Lambda}$ consists in establishing a coercivity estimate that exhibits a constant $\alpha_0>0$ such that 
\[
\iint_{\R^N\times\R^N}  W_h(x-y)\ud\sigma(x)\ud\sigma(y)\geq \alpha_0\int_{\R^N}\frac{|\widehat\sigma(\xi)|^2}{|\xi|^{2s}}\ud\xi,
\]
for any \emph{signed} measure $\sigma\in \mathcal M^1$.
As far as $h=1$, this seems evident since we formally have
\begin{equation}\label{coer_ob}
\iint _{\R^N\times\R^N}E_s(x-y)\ud\sigma(x)\ud\sigma(y)=\gamma_0\int_{\R^N}
\ds\frac{|\widehat\sigma(\xi)|^2}{|\xi|^{2s}}\ds\frac{\ud\xi}{(2\pi)^N}.\end{equation}
With a non constant $h$, we can be worried that the Fourier transform $\widehat {W_h}$ 
makes a convolution product appear. However, homogeneity properties is expected 
to lead to a similar relation since, still formally, we have 
\[\begin{array}{lll}
\widehat {W_h}(\xi)&=&\ds\int_{\R^N}
E_s(x)h\Big(\ds\frac{x}{|x|}\Big)e^{-ix\cdot \xi}\ud x
=\ds\int_{0}^\infty\ds\int_{\Sph} 
r^{2s-N} h(\theta) e^{-ir\theta\cdot \xi} r^{N-1}\ud r \ud \theta
\\[.3cm]&=&
\ds\int_{\Sph} h(\theta)\left(
\ds\frac12\ds\int_{\R} 
|r|^{2s-1}e^{-ir\theta\cdot \xi}\ud r
\right)\ud \theta.\end{array}
\]
For $0<s<\frac12$, the Fourier transform of 
the locally integrable function $r\in \R\mapsto |r|^{2s-1}$ is $2\Gamma(2s)\cos(\pi s)\,|t|^{-2s}$
(by letting $\epsilon\to 0$ in $\int_{\R} |r|^{2s-1} e^{-(\epsilon |r|+irt)}\ud r$)  so that,
with $\tau =|\xi|$, $\omega=\frac{\xi}{|\xi|}$,  
\begin{equation}\label{Fou_per}
\widehat {W_h}(\tau \omega)=\Gamma(2s)\cos(\pi s)\, \tau^{-2s}\, 
\ds\int_{\Sph} h(\theta)
\,|\theta\cdot \omega |^{-2s}\ud \theta,
\end{equation}
where $\theta\mapsto |\theta\cdot \omega |^{-2s}\in L^1(\Sph)$. 
In particular, if $h$ is positively valued, we obtain 
$\widehat {W_h}(\xi)=|\xi|^{-2s}M_h(\frac{\xi}{|\xi|})$, with $M_h$ positively valued too.
With $s=\frac12$, the same reasoning leads to 
$\widehat {W_h}(\xi)=\pi
\int_{\Sph} h(\theta)
\delta_{\theta\cdot \xi=0} \ud \theta=|\xi|^{-1} M_h(\frac{\xi}{|\xi|})$, with $M_h(\omega)=\pi\int_{\Sph\cap {\omega}^\perp}h(\theta)\ud\theta$.
These formula are suggesting, but they are not sufficient for our purposes.
First of all, \eqref{Fou_per}, which can be made fully rigorous 
by testing on $\mathscr S(\R^N)$,
 is meaningful only when $0<s\leq \frac12$, while we wish to cover a larger range of exponents. Second of all, \eqref{coer_ob} and its extension with such a perturbation, can be justified 
for smooth densities,  but Plancherel equality  cannot be obtained directly
when $W_h$ belongs neither to $L^1(\R^N)$ nor to $L^2(\R^N)$, and the
measure $\sigma$ need not be a function in $L^2(\R^N)$.
In order to justify such an estimate, we proceed by regularising the kernel rather than the measure, in order not to assume  decay or regularity on $\sigma$.

\begin{lemma}[{\cite[Ch.~III, Thm.~5]{Stein}}]\label{lem:stein}
Let $k\ge0$ be an integer, $P$ a harmonic polynomial on $\R^N$, homogeneous of degree $k$, and $0<\alpha<N$. Then the following equality holds in $\cS'(\R^N)$
\[
\mathscr F\big[P(x)\,|x|^{-k-N+\alpha}\big](\xi)=\gamma_{k,\alpha}\,P(\xi)\,|\xi|^{-k-\alpha},\qquad
\gamma_{k,\alpha}=(-i)^k\,2^\alpha\,\pi^{N/2}\,\frac{\Gamma(\frac{k+\alpha}2)}{\Gamma(\frac{k+N-\alpha}2)} .
\]
\end{lemma}

For $k=0$ this is the classical formula for the Fourier transform of Riesz kernels \cite{Aba}
and we set
$\gamma_k=\gamma_{k,2s}$ where $0<s<\frac N2$.
Accordingly, 
for $Y\in\cH_k$, 
this
gives $\widehat{W_Y}(\xi)=\gamma_k\,|\xi|^{-2s}\,Y(\xi/|\xi|)$.
This statement provides examples where positivity fails to transfer to the Fourier side when $s>\frac12$. Indeed, take
$$h=1+\varepsilon\,Y,\qquad Y(\theta)=\theta_1^2-\tfrac1N\in\mathcal H_2 .$$
In Lemma~\ref{lem:stein}, $\frac{\gamma_2}{\gamma_0}=-\frac{2s}{N-2s}$, so $M_h=\gamma_0(1-\frac{2s}{N-2s}\varepsilon Y)$. 
Positivity condition 
$h>0$ on the sphere holds iff $\varepsilon<N$ but 
$M_h(\pm e_1)<0$ as soon as $\varepsilon>\frac{N(N-2s)}{2s(N-1)}$.
The conditions are compatible  when $\frac{2s(N-1)}{N-2s}>1$, that is  $s>\frac12$. 
Therefore, we infer 
that additional conditions are needed to obtain a positive Fourier transform for $W_h$  when $s>\frac12$.

\begin{proposition}\label{prop:fourier}
Let $h$ be an even function on $\Sph$. In each of the following cases, we have 
$\widehat{W_h}(\xi)=|\xi|^{-2s}M_h(\frac{\xi}{|\xi|})$ in $\mathscr S'(\R^N)$, with $M_h\in C^0(\Sph)$:\begin{enumerate}
\item[(i)] If $0<s<\frac12$ and $h\in L^\infty(\Sph)$, then $M_h$ is given by \eqref{Fou_per}.
If $h\ge0$, then $\gamma_0\operatorname*{ess\,inf}h\le M_h\le\gamma_0\operatorname*{ess\,sup}h$;
if moreover $h\not\equiv0$, then $M_h>0$ on $\Sph$.
\item[(ii)] If $s=\frac12$ and $h\in C^0(\Sph)$, then
$
M_h(\omega)=\pi\int_{\Sph\cap\,\omega^\perp}h\ud\theta ,
$
and, if  $h\ge0$, then  $\gamma_0\min h\le M_h\le\gamma_0\max h$.
In particular if $h>0$ on $\Sph$, then, $M_h>0$ on $\Sph$ too.

\item[(iii)] If $\frac12<s<1$ and $h\in C^2(\Sph)$, then $M_h=\sum_{k\, \mathrm{ even}}\gamma_kh_k$, the
series converging uniformly on $\Sph$. Moreover, denoting by $h_0$ the mean of $h$ on $\Sph$, we have
\[
\|M_h-\gamma_0h_0\|_{L^\infty(\Sph)}\le C_{N,s}\,\gamma_0\,\|h-h_0\|_{C^2(\Sph)} ,
\]
so that $\min M_h\ge\gamma_0\big(h_0-C_{N,s}\|h-h_0\|_{C^2(\Sph)}\big)$.
\end{enumerate}
\end{proposition}

\noindent
{\bf Proof.}
We have already discussed the case $0<s\leq \frac12$. For $s>\frac12$, we appeal to the spherical harmonic expansion of $h$.
By \cite[(5.11.12)]{DLMF}, $\frac{\Gamma(x+a)}{\Gamma(x+b)}\sim x^{a-b}$ as $x\to+\infty$. With
$x=\frac k2$, $a=s$ and $b=\frac N2-s$, this gives
$\frac{|\gamma_k|}{\gamma_0}\sim\frac{\Gamma(\frac N2-s)}{\Gamma(s)}\big(\frac k2\big)^{2s-\frac N2}$ as
$k\to\infty$. Since every $\gamma_k$ is finite, it follows that
$\frac{|\gamma_k|}{\gamma_0}\le C(1+k)^{2s-\frac N2}$ for all integers $k\ge0$.
For even $k\ge2$ we have $k(k+N-2)\ge c(1+k)^2$ and 
we can use
$k(k+N-2) h_k=-(\Delta_{\mathbb S}h)_k$. Together with~\eqref{eq:sup-harmonic}, this gives
\[
\sum_{k\ge2}|\gamma_k|\,\|h_k\|_{L^\infty}
\le C\gamma_0\sum_{k\ge2}(1+k)^{2s-\frac N2+\frac{N-2}2-2}\big\|(\Delta_{\mathbb S}h)_k\big\|_{L^2}
\le C\gamma_0\Big(\sum_{k\ge2}(1+k)^{4s-6}\Big)^{1/2}\|\Delta_{\mathbb S}h\|_{L^2(\Sph)} .
\]
The last series converges since   $s<1$, so that $4s-6<-1$. Moreover, we have  $\|\Delta_{\mathbb S}h\|_{L^2}\le|\Sph|^{1/2}\sup_{\Sph}|\Delta\tilde h|\le C\|h\|_{C^2}$, and the term for $k=0$ is bounded by $\gamma_0\|h\|_{L^\infty}$. This proves the uniform convergence and the bound on $M_h$.

Let $h^{(n)}=\sum_{k\le n}h_k$. By Lemma~\ref{lem:stein}, $\widehat{W_{h^{(n)}}}=|\xi|^{-2s}M_{h^{(n)}}(\frac{\xi}{|\xi|})$, where $M_{h^{(n)}}=\sum_{k\le n}\gamma_kh_k$. As $n\to\infty$, $h^{(n)}\to h$ in $L^2(\Sph)\subset L^1(\Sph)$, hence $W_{h^{(n)}}\to W_h$ in $\mathscr S'(\R^N)$, because for every $\varphi\in\mathscr S(\R^N)$
\[
\Big|\int(W_{h^{(n)}}-W_h)\varphi\Big|\le\|h^{(n)}-h\|_{L^1(\Sph)}\int_0^\infty r^{2s-1}\sup_{|x|=r}|\varphi(x)|\ud r .
\]
Similarly, $|\xi|^{-2s}M_{h^{(n)}}(\frac{\xi}{|\xi|})\to|\xi|^{-2s}M_h(\frac{\xi}{|\xi|})$ in $\mathscr S'(\R^N)$ by uniform convergence and the local integrability of $|\xi|^{-2s}$. The identity for $\widehat{W_h}$ follows from the continuity of the Fourier transform on $\mathscr S'(\R^N)$. 
The proof shows that positivity of $M_h$ only requires $h-h_0$ to be small in $H^t(\Sph)$ for some $t>2s-\frac12$; we use the $C^2$ norm for simplicity.
\QED

\begin{rmk}
The kernel  $W_h$ is homogeneous of degree $2s-N$, hence its Fourier transform is homogeneous of degree $-2s$ \cite[Sect.~3.6]{FG}.
The obtained equality identifies the restriction $M_h$ of $\widehat{W_h}$ to $\Sph$ and establishes that this restriction is a continuous function. Once this is
known, the identity $\widehat{W_h}(\xi)=|\xi|^{-2s}M_h(\frac{\xi}{|\xi|})$ holds both  in $\mathscr S'(\R^N)$, and pointwise in $\R^N\setminus\{0\}$. Indeed, a difference supported at the origin would be a finite
combination of derivatives of $\delta_0$ \cite[Th.~4.1.7]{FG}, whose degrees of homogeneity differ
from $-2s$.
\end{rmk}

In particular, for the 
perturbations considered in Proposition~\ref{prop:fourier}, we can derive a coercivity estimate for the energy, which naturally applies for the perturbation-free case.

\begin{proposition}\label{lem:posdef}
Let $0<s<\frac N2$.
Let $h\in C^0(\Sph)$ satisfy
 $$
 \text{$\min h>0$, $\widehat{W_h}(\xi)=|\xi|^{-2s}M_h(\xi/|\xi|)$ in $\mathscr S'(\R^N)$ 
 with $M_h\in C^0(\Sph)$, $M_- =\min M_h>0$.}$$ 
 Let $\sigma$ be a finite  signed Borel measure on $\R^N$ such that
$
\iint_{\R^N\times\R^N}W_h(x-y)\ud|\sigma|(x)\ud|\sigma|(y)<\infty,
$
Then, the integral $\iint_{\R^N\times\R^N} W_h(x-y)\ud\sigma(x)\ud\sigma(y)$ converges absolutely, and
\begin{equation}\label{eq:posdef}
\iint_{\R^N\times\R^N} W_h(x-y)\ud\sigma(x)\ud\sigma(y)=(2\pi)^{-N}\int_{\R^N}\widehat{W_h}(\xi)\,|\hat\sigma(\xi)|^2\ud\xi\ \ge\ (2\pi)^{-N}M_- \int_{\R^N}\frac{|\hat\sigma(\xi)|^2}{|\xi|^{2s}}\ud\xi .
\end{equation}
In particular, the left-hand side vanishes only if $\sigma=0$.
\end{proposition}

\noindent{\bf Proof.}
As said above, we proceed by regularization of the kernel: for $t>0$, 
consider the heat kernel $$\mathscr H_t(y)=(4\pi t)^{-N/2}e^{-|y|^2/(4t)}$$
and set $W_{h,t}=\mathscr H_t*W_h$.
We claim that we can find a constant $C_{N,s}>0$ such that $\mathscr H_t*E_s\le C_{N,s}E_s$ on $\R^N\setminus\{0\}$ for every $t>0$.
Indeed, given $x\neq0$, split $\R^N$ into $D_1=\{y\in \R^N, \ |x-y|\ge\frac{|x|}{2}\}$ and $D_2=\{y\in \R^N,\, |x-y|<\frac{|x|}{2}\}$. On $D_1$ we have $|x-y|^{2s-N}\le2^{N-2s}|x|^{2s-N}$, so the contribution of $D_1$ is at most $2^{N-2s}|x|^{2s-N}$. On $D_2$ we have $|y|>\frac{|x|}{2}$, hence
\[
\mathscr H_t(y)\le(4\pi t)^{-N/2}e^{-|x|^2/(16t)}=(4\pi)^{-N/2}|x|^{-N}\Big(\frac{|x|^2}{t}\Big)^{N/2}e^{-|x|^2/(16t)}\le C_N|x|^{-N},
\]
with $C_N=(4\pi)^{-N/2}\sup_{u>0}(u^{N/2}e^{-u/16})$. Therefore the contribution of $D_2$ is at most
\[
C_N|x|^{-N}\int_{|z|<|x|/2}|z|^{2s-N}\ud z=C_N\,\frac{|\Sph|}{2s}\,2^{-2s}\,|x|^{2s-N}.\]

The
function $(x,y)\mapsto W_h(x-y)$ belongs to $L^1(|\sigma|\otimes|\sigma|)$. Consequently, it is
finite $|\sigma|\otimes|\sigma|$-a.e., and since $W(0)=+\infty$, this means that
$|\sigma|\otimes|\sigma|(D)=0$ for the diagonal $D=\{x=y\}$, i.e.\ $|\sigma|$ has no atoms. The integral
$\iint W_h(x-y)\ud\sigma(x)\ud\sigma(y)$ is therefore absolutely convergent, and it is computed
on the complement of $D$.

The function $W_h$ is locally integrable, continuous on
$\R^N\setminus\{0\}$ and bounded by $\max(h) E_s$; hence $x\mapsto W_{h,t}(x)$ is continuous, and $W_{h,t}(x)\to W_h(x)$
as $t\to0$ for every $x\neq0$ by a standard approximate-identity argument. Thus
$W_{h,t}(x-y)\to W_h(x-y)$ for every $(x,y)\notin D$, that is $|\sigma|\otimes|\sigma|$-a.e.
Moreover, we have the following pointwise estimates
\[
0\le W_{h,t}\le \max(h)\,\mathscr H_t*E_s\le \max(h) C_{N,s}E_s\le\frac{\max{h}C_{N,s}}{\min{h}}\,W_h,
\]
where the right-hand side, evaluated at $x-y$, belongs to $L^1(|\sigma|\otimes|\sigma|)$.
Dominated convergence with respect to $|\sigma|\otimes|\sigma|$ gives
$\lim_{t\to 0}\iint W_{h,t}\ud\sigma\ud\sigma=\iint W_h\ud\sigma\ud\sigma$.

On the Fourier side, since $\mathscr H_t\in\mathscr S(\R^N)$ with $\widehat{\mathscr H_t}(\xi)=e^{-t|\xi|^2}$, 
we can apply the standard
convolution theorem in $\mathscr S'(\R^N)$ which gives
$
\widehat{W_{h,t}}(\xi)=\widehat W_h(\xi)\,e^{-t|\xi|^2}=|\xi|^{-2s}M_h\big(\tfrac{\xi}{|\xi|}\big)\,e^{-t|\xi|^2}.
$
This function is nonnegative, and it is integrable because $M_h$ is bounded and $2s<N$. Its
inverse Fourier transform is therefore a continuous function.
Since $W_{h,t}$ is continuous as well, the two functions coincide
everywhere:
\[
W_{h,t}(x)=(2\pi)^{-N}\int_{\R^N}\widehat{W_{h,t}}(\xi)\,e^{ix\cdot\xi}\ud\xi\qquad\text{for every }x\in\R^N .
\]
Therefore, we can write
$$\iint _{\R^N\times \R^N}W_{h,t}(x-y)\ud\sigma(x)\ud\sigma(y)=
\iiint_{\R^N\times \R^N\times \R^N} \widehat{W_{h,t}}(\xi) e^{i(x-y)\cdot \xi}\ud\sigma(x)\ud\sigma(y)\ud \xi.$$
Since 
$|\widehat{W_{h,t}}(\xi)\,e^{i(x-y)\cdot\xi}| \leq \widehat{W_{h,t}}(\xi)
\in L^1(\ud\xi\otimes|\sigma|\otimes|\sigma|)$,  
Fubini's theorem applies and
we obtain
\[
\iint _{\R^N\times \R^N}W_{h,t}(x-y)\ud\sigma(x)\ud\sigma(y)
=(2\pi)^{-N}\int_{\R^N}\widehat{W_{h,t}}(\xi)\,|\widehat\sigma(\xi)|^2\ud\xi .
\]
We let  $t$ go to 0 in the right hand side by  monotone convergence; it  yields the identity in~\eqref{eq:posdef}
(where both
sides of~\eqref{eq:posdef} are finite or infinite simultaneously).
 The inequality in \eqref{eq:posdef} follows from $M_h\ge M_- $. If the left-hand side vanishes, then $\hat\sigma\equiv0$, since $\hat\sigma$ is continuous, and therefore $\sigma=0$.
\QED

\begin{coro}\label{cor:min}
Let the assumptions of Proposition~\ref{lem:posdef} be fulfilled.
Then, there exists a unique minimizer $\mu_0$ of $\cE_{h,\Lambda}$ in $\cP(\mathbb R^N)$.
 The measure $\mu_0$ is compactly supported and it satisfies the following Euler-Lagrange conditions
 \begin{eqnarray}
 \label{EL1}
 W_h*\mu_0+ \Lambda x\cdot x=C_0 \quad \text{$\mu_0$-a.e on $\mathrm{supp}(\mu_0)$},
 \\
 \label{EL2}
 W_h*\mu_0+ \Lambda x\cdot x\geq C_0  \quad \text{on $\R^N\setminus \mathcal N$ where $\mathrm{Cap}_{2s}(\mathcal N)=0$,}
 \end{eqnarray}
 for a certain constant $C_0\in \R$, where $\mathrm{Cap}_{2s}$ stands for the $2s$-Riesz
capacity (see \cite[Chapter~II]{Lan}).
 
 Conversely, if $\mu_0\in \cP(\mathbb R^N)$, compactly supported, 
 such that $W_h*\mu_0\in L^\infty(\R^N)$  satisfies \eqref{EL1}-\eqref{EL2} for some $C_0\in \R$, 
then $\mu_0$ is the unique minimizer of $\cE_{h,\Lambda}$ on $\cP(\R^N)$.
\end{coro}

\noindent{\bf Proof.}
Uniqueness of the minimizer is a direct consequence of Proposition~\ref{lem:posdef} which implies that 
$\cE_{h,\Lambda}$ is strictly convex over $\cP(\mathbb R^N)$.
Existence 
follows from  the compactness of minimizing sequences, see for example \cite[Theorem~3.1]{Simione},
using techniques introduced in \cite{PLLcomp}.
The confining term 
provides tightness properties and 
permits to show that any global minimizer is compactly supported 
\cite[Theorem 1.4 and Remark 2.8]{Carr2}.
We refer the reader to  \cite{Balag,CDM} for further discussions about the
 Euler-Lagrange conditions. 

Next, suppose that \eqref{EL1}-\eqref{EL2} hold, with $\mu_0\in \cP(\mathbb R^N)$, compactly supported, 
 such that $W_h*\mu_0\in L^\infty(\R^N)$.
 In particular,    $\cE_{h,\Lambda}(\mu_0)<\infty$. 
  Let $\mu\in\cP(\R^N)$ such that $\cE_{h,\Lambda}(\mu)<\infty$.
Then,  $\int\Lambda x\cdot x\ud\mu<\infty$ and 
\[
\int_{\R^N} W_h*(\mu+\mu_0)\ud(\mu+\mu_0)=\int _{\R^N}W_h*\mu\ud\mu+2\int_{\R^N} W_h*\mu_0\ud\mu+\int_{\R^N} W_h*\mu_0\ud\mu_0<\infty.
\]
As an aside remark, \eqref{EL2} holds $\mu$-a.e. Indeed, let
$\mathcal N =\{x\in\R^N,\ W_h*\mu_0(x)+\Lambda x\cdot x<C_0\}$ be the set where \eqref{EL2} fails. It is a Borel set,
since $W_h\ge0$ is lower semicontinuous (because $\min h>0$), and so is $W_h*\mu_0$ by Fatou's lemma.
If $\mu(\mathcal N )>0$, inner regularity gives a compact set $K\subset \mathcal N $ with $\mu(K)>0$. Since
$W_h\ge(\min h)\,E_s$, the probability measure $\frac{\mu|_K}{\mu(K)}$ has finite $E_s$-energy, so that
$\mathrm{Cap}_{2s}(K)>0$, a contradiction. Thus $\mu(\mathcal N )=0$; this is the classical fact that measures of
finite energy do not charge sets of zero capacity \cite[Lemma~2.3.1]{Fuglede}.
So Proposition~\ref{lem:posdef} applies to $\sigma=\mu-\mu_0$. Using that $\mu$ and $\mu_0$ have the same mass together with~\eqref{EL1}, we get
\[
\cE_{h,\Lambda}(\mu)-\cE_{h,\Lambda}(\mu_0)
=\frac12\iint_{\R^N\times \R^N} W_h\ud\sigma\ud\sigma+\int_{\R^N}
\underbrace{\big(W_h*\mu_0+\Lambda x\cdot x-C_0\big)}_{\geq 0 \text{ by \eqref{EL2}}}\ud\mu
\ \ge\ \frac12\iint_{\R^N\times \R^N} W_h\ud\sigma\ud\sigma.
\]
That both $\mu$ and $\mu_0$ minimize $\cE_{h,\Lambda}$ forces $\iint W_h\ud\sigma\ud\sigma=0$, hence $\mu=\mu_0$ by Proposition~\ref{lem:posdef}.
\QED

We can now give the statements of our main results: 
Theorem~\ref{thm:A}  deals with the perturbation-free kernel $E_s$, 
Theorem~\ref{thm:C} and   Theorem \ref{thm:B}
 consider even and homogeneous pertubations, possibly with  smallness assumptions 
 depending whether $0<s\leq 1/2$ or $1/2<s<1$.
 This will be completed by Theorem~\ref{thm:D} for $1<s\leq 2$, where the minimizer of $\cE_\Lambda$ becomes more singular, possibly a measure concentrated on a Lebesgue-negligible  hypersurface.  
 
\begin{theorem}\label{thm:A}
Let $N\ge2$ and $s\in(0,1)$.
For every $\Lambda\in\Symp$, we can find 
$\alpha=(\alpha_1,...,\alpha_N)\in (0,\infty)^N$ 
such that 
\begin{equation}\label{eq:minimizer2}
\varrho_\alpha(x)=\frac{1}{m_{N,s}\prod_k\alpha_k^{1/2}}\Big[1-\sum_{k=1}^N\frac{x_k^2}{\alpha_k}\Big]_+^{1-s},
\end{equation}
where $m_{N,s}=\frac{\pi^{N/2}\,\Gamma(2-s)}{\Gamma(\frac N2+2-s)}$,
defines the minimizer of $\cE_{\Lambda}$ over $\cP(\R^N)$ as $x\mapsto \varrho_\alpha(R^\top x)$, 
with $R$ an orthogonal matrix such that $R^\top \Lambda R$ is diagonal.
\end{theorem}

For $A\in\Symp$ and $0<s<1$, we set
\begin{equation}\label{eq:rhoA}
x\in\R^N\longmapsto \varrho_A(x)=\frac{\det(A)^{1/2}}{m_{N,s}}\,[1-Ax\cdot x]_+^{1-s}.
\end{equation}
We shall see that it is a probability density supported by the ellipsoid $C_A=\{x\in\R^N,\, Ax\cdot x\le1\}$ (see Section~\ref{sec:unperturbed} below).
To $\alpha\in(0,\infty)^N$ we associate $A_\alpha=\mathrm{diag}(\alpha_1^{-1},...,\alpha_N^{-1})$
and  $C_{A_\alpha}=\{x\in\R^N,\, \sum_{k=1}^Nx_k^2/\alpha_k\le1\}$, the ellipsoid with semi-axes $\alpha_k^{1/2}$ along the coordinate axes. 
Then, \eqref{eq:minimizer2} reads $\varrho_\alpha=\varrho_{A_\alpha}$ and  the minimizer of Theorem~\ref{thm:A} 
is  given by \eqref{eq:rhoA} with $A=RA_\alpha R^\top.$

\begin{theorem}\label{thm:C}
Let $N\ge2$ and  $s\in(0,\frac12]$.
For every 
 $\Lambda\in\Symp$
and every even function  $h\in C^0(\Sph)$   with $\min h>0$ 
we can find $A\in \Symp $ 
 such that  the energy $\cE_{h,\Lambda}$ has a unique minimizer on $\cP(\R^N)$
 given by  \eqref{eq:rhoA}.
If $\Lambda$ is diagonal and $h$ is invariant under the reflections $x_j\mapsto-x_j$,
for any $j\in \{1,...,N\}$, then $A$ is diagonal.
\end{theorem}

\begin{theorem}\label{thm:B}
Let $N\ge2$ and  $s\in(0,1)$.
For every 
 $\Lambda\in\Symp$,
there exists
$\epsilon>0$,
depending only on $N$, $s$ and $\Lambda$, with the following
property: for any even function $h=1+\Omega$, with 
 $\Omega\in C^2(\Sph)$  verifying   $\|\Omega\|_{C^2(\Sph)}\le\epsilon$, 
 we can find $A\in \Symp $ 
 such that  the energy $\cE_{h,\Lambda}$ has a unique minimizer on $\cP(\R^N)$
 given by  \eqref{eq:rhoA}.
If $\Lambda$ is diagonal and $h$ is invariant under the reflections $x_j\mapsto-x_j$,
for any $j\in \{1,...,N\}$, then $A$ is diagonal.
\end{theorem}

\section{Computation of Riesz potentials}
\label{sec:comp}

The key ingredient of our study 
relies on the ability to compute explicitly the 
potential associated to the function $u_A$, given in 
\eqref{eq:profile}. We will compare the expression to the Euler-Lagrange equations \eqref{EL1}-\eqref{EL2}, 
which will allow us to identify the minimizer, by virtue of Corollary~\ref{cor:min}.

We use the constants
\begin{equation}\label{eq:constants}
k_{N,s}=\frac{\pi^{N/2}\,\Gamma(2-s)}{\Gamma(\frac N2-s)},\qquad
m_{N,s}=\frac{\pi^{N/2}\,\Gamma(2-s)}{\Gamma(\frac N2+2-s)},\qquad
c_s=\Gamma(s)\,\Gamma(2-s).
\end{equation}
For $A\in\Symp$ and $\tau\ge0$ let $w_A(\tau)=\det(\mathbb I+\tau A)^{-1/2}$, and define
\begin{equation}\label{eq:B}
b(A)=k_{N,s}\int_0^\infty\tau^{s-1}w_A(\tau)\ud\tau,\qquad
\cB(A)=k_{N,s}\int_0^\infty\tau^{s-1}w_A(\tau)\,(A^{-1}+\tau \mathbb I)^{-1}\ud\tau .
\end{equation}
Both integrals converge, since $0<w_A(\tau)\le\min\{1,\det(A)^{-1/2}\tau^{-N/2}\}$ and $0<s<N/2$. If $A=\mathrm{diag}(a_1^{-2},...,a_N^{-2})$, then 
$w_A(\tau)=\prod_{j=1}^N (1+\tau/a_j^2)^{-1/2}$,
$b(A)=k_{N,s} \int_0^\infty \tau^{s-1}\prod_{j=1}^N (1+\tau/a_j^2)^{-1/2}\ud \tau  $ and 
$\cB(A)=\mathrm{diag}(\beta_1(A),...,\beta_N(A))$, where
\begin{equation}\label{eq:beta-intro}
\beta_j(A)=k_{N,s}\int_0^\infty  \frac{\tau^{s-1}}{\tau+a_j^2}\prod_{k=1}^N\Big(1+\frac{\tau}{a_k^2}\Big)^{-1/2}\ud\tau .
\end{equation}

\begin{proposition}\label{cor:ferrers}
Let $N\ge1$, $0<s<\min\{1,N/2\}$.
Let $b: \Symp\to \R$ and $\cB:\Symp\to \Symp$ be defined by \eqref{eq:B}.
\begin{itemize}
\item [(a)] Let $A\in\Symp$. For every $x\in\R^N$, we have
\begin{equation}\label{eq:gap-ferrers}
E_s*u_A(x)+\cB(A)x\cdot x-b(A)=k_{N,s}\int_0^\infty\big[(A^{-1}+\tau \mathbb I)^{-1}x\cdot x-1\big]_+\tau^{s-1}w_A(\tau)\ud\tau\left\{\begin{array}{l}
=0\text{ on $C_A$},
\\
>0 \text{ on $\R^N\setminus C_A$}.\end{array} \right.
\end{equation}
\item [(b)] The functions $b$ and $\cB$ are of class $C^\infty$ on $\Symp$. For every $A\in\Symp$ and every orthogonal matrix $R$, 
$\cB(A)$ commutes with $A$, and $\cB(RAR^\top)=R\,\cB(A)R^{\top}$.
\end{itemize}
\end{proposition}

\noindent
{\bf Proof.}
We start by examining the integral depending whether  $x\in C_A$ or $x\notin C_A$.
Since $A^{-1}+\tau \mathbb I\ge A^{-1}$ in the sense of quadratic forms, we get  $(A^{-1}+\tau \mathbb I)^{-1}x\cdot x\le Ax\cdot x$. Hence the integrand in~\eqref{eq:gap-ferrers} vanishes identically when $x\in C_A$. If $x\notin C_A$, then $Ax\cdot x>1$, so by continuity $(A^{-1}+\tau \mathbb I)^{-1}x\cdot x$ remains $>1$ on an interval $[0,\tau_0]$, for a sufficiently small $\tau_0$, so that the integral is positive. 
Smoothness in (b) follows by differentiation under the integral sign: all derivatives with respect to $A$ of $w_A(\tau)$ and of $w_A(\tau)(A^{-1}+\tau I)^{-1}$ are bounded by $C\,w_A(\tau)$ locally uniformly in $A$. The remaining assertions are immediate from~\eqref{eq:B}.

We are going to show  
\begin{equation}\label{eq:ferrers}
(E_s*u_A)(x)=k_{N,s}\int_0^\infty\big[1-(A^{-1}+\tau \mathbb I)^{-1}x\cdot x\big]_+\,\tau^{s-1}\,w_A(\tau)\ud\tau .
\end{equation}
Since $q=[q]_+-[-q]_+$, this gives \eqref{eq:gap-ferrers} by coming back to the definition of $b(A)$ and $\cB(A)$.
Let $R$ be an orthogonal matrix such that $R^\top AR$ is diagonal. Then $u_A(y)=u_{R^\top AR}(R^\top y)$, 
$w_A=w_{R^\top AR}$ and 
$(A^{-1}+\tau I)^{-1}x\cdot x=((R^\top AR)^{-1}+\tau I)^{-1} R^\top x\cdot R^\top x$,
while 
 $E_s$ is rotation invariant. We may therefore assume that $A=\mathrm{diag}(a_1^{-2},...,a_N^{-2})$ is diagonal.

The $\Gamma$ function is  defined, when $\mathrm{Re}(z)>0$, by $\Gamma(z)=\int_0^\infty e^{-t} t^{z-1}\ud t$,
so that $$|x-y|^{2s-N}=\ds\frac{1}{\Gamma(N/2-s)}
\ds\int_0^\infty t^{N/2-s-1}e^{-t|x-y|^2}\ud t.$$
Therefore, for $\alpha>0$, we can compute
\[
\mathcal I(\alpha)=
\ds\int_{\R^N} 
|x-y|^{2s-N} e^{-\alpha Ay\cdot y}\ud y
=
\ds\frac{1}{\Gamma(N/2-s)}
\ds\int_0^\infty t^{N/2-s-1}
\left(\ds\int_{\R^N} 
 e^{-t|x-y|^2-\alpha Ay\cdot y}
\ud y
\right)\ud t.
\]
(The integrand being non negative, we can permute freely the integrals.)
It involves the product of the integrals
\[\begin{array}{lll}
\ds\int_{\R} e^{-t(x_j-y_j)^2-\alpha y^2_j/a_j^2}\ud y_j
&=&e^{-x_j^2 (\alpha t/a_j^2)/(t+\alpha/a^2_j)}
\ds\int_{\R} e^{-(y_j\sqrt{t+\alpha/a_j^2} -tx_j/\sqrt{t+\alpha/a_j^2})^2}\ud y_j
\\[.4cm]&=&e^{-x_j^2 (\alpha t/a^2_j)/(t+\alpha/a^2_j)}\ds\int_{\R} \ds\frac{e^{-\upsilon_j^2}\ud \upsilon_j}{(t+\alpha/a^2_j)^{1/2}}
=\sqrt{\ds\frac{\pi}{t+\alpha/a^2_j}}e^{-x_j^2 (\alpha t/a_j^2)/(t+\alpha/a^2_j)}. 
\end{array}\]
We arrive at 
\[\begin{array}{lll}
\mathcal I(\alpha)&=&
\ds\frac{\pi^{N/2}}{\Gamma(N/2-s)}
\ds\int_0^\infty t^{N/2-s-1}\prod_{j=1}^N (t+\alpha/a^2_j)^{-1/2}e^{-x_j^2 (\alpha t/a_j^2)/(t+\alpha/a^2_j)}\ud t
\\[.4cm]
&=&
\ds\frac{\pi^{N/2}}{\Gamma(N/2-s)}
\ds\int_0^\infty t^{-s-1}w_A(\alpha/t)
e^{-\alpha(A^{-1}+(\alpha/t)\mathbb I)^{-1}x\cdot x}\ud t
\\[.4cm]
&=&
\ds\frac{\alpha^{-s}\pi^{N/2}}{\Gamma(N/2-s)}
\ds\int_0^\infty \tau^{s-1}w_A(\tau)
e^{-\alpha(A^{-1}+\tau \mathbb I)^{-1}x\cdot x}\ud \tau.
\end{array}\]
This equality applies for any $\alpha\in (0,\infty)$. 
However, both sides of the equality can also be considered as 
holomorphic functions on $\{z\in \mathbb C,\, \mathrm {Re}(z)>0\}$
and the equality extends to this set:
\[\mathcal I(z)=
\ds\int_{\R^N} 
|x-y|^{2s-N} e^{-z Ay\cdot y}\ud y=
\ds\frac{z^{-s}\pi^{N/2}}{\Gamma(N/2-s)}
\ds\int_0^\infty \tau^{s-1}w_A(\tau)
e^{-z(A^{-1}+\tau \mathbb I)^{-1}x\cdot x}\ud \tau,\quad \mathrm{Re}(z)>0
.\]
We combine 
this identity with
\begin{equation}\label{int_c}
\frac1{2 \pi }\int_{-\infty}^{+\infty}e^{(\alpha+i\beta)t}(\alpha+i\beta)^{-p-1}\ud \beta=\frac{t_+^p}{\Gamma(p+1)},
\qquad p>0, \, \alpha>0, \, t\in \R.
\end{equation}
We will justify this identity later on; the obtained quantity  does not depend on $\alpha$ as a consequence of Cauchy's theorem since $z\mapsto e^{zt}z^{-p-1}$ is holomorphic on
$\{\mathrm{Re}( z)>0\}$ and is $\mathscr O(|z|^{-p-1})$ uniformly in vertical strips. 
It allows us to express the profile as
\[
u_A(y)=\frac{\Gamma(2-s)}{2\pi }\int_{-\infty}^{+\infty}e^{(\alpha+i\beta)(1-Ay\cdot y)}(\alpha+i\beta)^{s-2}\ud \beta,\]
which can be combined to the previous result; we obtain
\[\begin{array}{lll}
E_s*u_A(x)&=&
\ds\frac{\pi^{N/2}\Gamma(2-s)}{2\pi \Gamma(N/2-s)}\int_{-\infty}^{+\infty}
\ds\frac{e^{(\alpha+i\beta)}}{(\alpha+i\beta)^{2}}\left(
\ds\int_0^\infty \tau^{s-1}w_A(\tau)
e^{-(\alpha+i\beta)(A^{-1}+\tau \mathbb I)^{-1}x\cdot x}\ud \tau\right)
\ud \beta
\\[.4cm]
&=&
\ds\frac{\pi^{N/2}\Gamma(2-s)}{2\pi \Gamma(N/2-s)}
\ds\int_0^\infty \tau^{s-1}w_A(\tau)
\left(
\int_{-\infty}^{+\infty}
\ds\frac{e^{(\alpha+i\beta)}}{(\alpha+i\beta)^{2}}
e^{-(\alpha+i\beta)(A^{-1}+\tau \mathbb I)^{-1}x\cdot x}
\ud \beta\right)
 \ud \tau
\\[.4cm]
&=&
\ds\frac{\pi^{N/2}\Gamma(2-s)}{\Gamma(N/2-s)\Gamma(2)}
\ds\int_0^\infty \tau^{s-1}w_A(\tau)
[1-(A^{-1}+\tau \mathbb I)^{-1}x\cdot x]_+
 \ud \tau,
\end{array}\]
where we use \eqref{int_c} and
Fubini's theorem applies since
the integrand is dominated, up to a constant,  by $
\frac{1}{\alpha^2+\beta^2}
\min(\frac{1}{\tau^{1-s}},
\frac{1}{\tau^{N/2-s+1}})\in L^1(\R\times (0,\infty))$. 
This is \eqref{eq:ferrers} (since $\Gamma(2)=1$).
\\

We turn to the justification of \eqref{int_c}. For real $\alpha>0$ we have $\int_0^\infty  t^p e^{-\alpha t}\ud t=\alpha^{-p-1}\Gamma(p+1)$ by  definition of the Gamma function. 
Both sides can be interpreted as the evaluation on the half real axis of  functions which are  holomorphic in $\{\mathrm{Re}( z)>0\}$, so the identity extends to $z=\alpha+i\beta$, with $\alpha>0$. For $\alpha>0$, the function $g_\alpha: t\mapsto [t]_+^pe^{-\alpha t}$ is continuous and integrable, and its Fourier transform  $\widehat{g_\alpha}(\beta)=\Gamma(1+p)(\alpha+i\beta)^{-p-1}$ is integrable, since $|\alpha+i\beta|^{-p-1}=(\alpha^2+\beta^2)^{-(p+1)/2}$ with $\frac{p+1}{2}>1$. 
It is thus legitimate to write $g_\alpha(t)=\frac{\Gamma(1+p)}{2\pi}\int_\R(\alpha+i\beta)^{-p-1}e^{i\beta t}\ud \beta$ for any $t\in \R$. Multiplying by $e^{\alpha t}$ 
 leads to \eqref{int_c}.
\QED

\begin{rmk}\label{rem:ferrers}
The computation of the Newtonian potential of densities $[1-Ax\cdot x]_+^n$, $n\in\mathbb N$, dates back to \cite{Ferr}, showing that it is a polynomial of degree $2n+2$ inside the ellipsoid; see also\cite[Chapter~3]{Chand}. Proposition~\ref{cor:ferrers} is an analogue for the Riesz kernel $E_s$: the exponent $1-s$ of the profile is matched to the kernel so that the potential inside $C_A$ is quadratic. Related explicit computations of fractional Laplacians of powers of $[1-|x|^2]_+$ in balls, expressed through hypergeometric functions, can be found in \cite{Imbert,Dyda}, and for functions supported in
ellipsoids in~\cite{Abatangelo}. The case $s=1$ is further discussed in Remark~\ref{rem:s=1}.
\end{rmk}

\section{The unperturbed case: Proof of Theorem~\ref{thm:A}}\label{sec:unperturbed}

We take advantage of the fact that $E_s(Rx)=E_s(x)$ for any orthogonal matrix $R$.
As a consequence,  a probability density $\rho$
minimises $\cE_\Lambda$ if and only if $x\mapsto \rho(R^\top x)$ minimises $\cE_{R\Lambda R^\top}$.
We may therefore  reduce to the case where $\Lambda$ is diagonal, and look for a minimizer whose support
is an ellipsoid with axes along the coordinate axes. The unknowns are then the $N$ squared
semi-axes $\alpha_1,...,\alpha_N$ of the support.  Computations are quite explicit and 
$\alpha$ will be obtained as  the unique minimizer of a convex function.

To this end, 
for $0<s<\frac N2$, we introduce the application 
\begin{equation}\label{new:eq:V}
\cV:\alpha=(\alpha_1,...,\alpha_N)\in(0,\infty)^N\longmapsto \cV(\alpha)=2\Big(\frac N2-s\Big)\Big(\frac N2+1-s\Big)\int_0^\infty\tau^{s-1}\prod_{k=1}^N(\tau+\alpha_k)^{-1/2}
\ud\tau.
\end{equation}
It  is invariant under the permutations of the coordinates, and 
it satisfies the scaling property $\cV(t\alpha)=t^{s-\frac N2}\cV(\alpha)$ for $t>0$.
The function $\cV$ is  $C^\infty$ on $(0,\infty)^N$, with
\begin{align*}
\partial_j\cV(\alpha)&=-\Big(\frac N2-s\Big)\Big(\frac N2+1-s\Big)\int_0^\infty\frac{\tau^{s-1}}{\tau+\alpha_j}
\prod_{\ell=1}^N(\tau+\alpha_\ell)^{-1/2}
\ud\tau<0,\\
\partial^2_{jk}\cV(\alpha)&=\frac12\Big(\frac N2-s\Big)\Big(\frac N2+1-s\Big)\int_0^\infty
\tau^{s-1}\frac{(1+2\delta_{jk})}{(\tau+\alpha_j)(\tau+\alpha_k)}\prod_{\ell=1}^N(\tau+\alpha_\ell)^{-1/2}\ud\tau .
\end{align*}
 For $\xi\in\R^N$, we have
\[
D^2\cV(\alpha)\xi\cdot\xi=\frac12\Big(\frac N2-s\Big)\Big(\frac N2+1-s\Big)\int_0^\infty\tau^{s-1}W_\alpha(\tau)\Big[\Big(\sum_j
\ds\frac{\xi_j}{\tau+\alpha_j}\Big)^2+2\sum_j\ds\frac{\xi_j^2}{(\tau+\alpha_j)^2}\Big]\ud\tau,
\]
which is positive for $\xi\neq0$: the Hessian matrix $D^2\cV$
is positive definite, so that $\cV$ is strictly convex on $(0,\infty)^N$.

For $0<s<1$, 
$\cV$ can be related to the quantities defined in \eqref{eq:B}
\begin{equation}\label{relVB}
\begin{array}{l}
\text{with $A=\mathrm{diag}\Big(\frac{1}{\alpha_1},...,\frac{1}{\alpha_N}\Big)$, we have}
\\
b(A)=\ds\frac{m_{N,s}}2\Big(\prod_{k=1}^N\alpha_k\Big)^{1/2}\cV(\alpha) \text{ and } \beta_j(A)=-m_{N,s}\Big(\prod_{k=1}^N\alpha_k\Big)^{1/2}\partial_j\cV(\alpha).\end{array}
\end{equation}
Consequently, 
\eqref{eq:gap-ferrers}
can be recast as 
\[
E_s*u_A(x)\ \ge\ m_{N,s}\Big(\prod_{k=1}^N\alpha_k\Big)^{1/2}\Big[\frac12\cV(\alpha)+\sum_{j=1}^N\partial_j\cV(\alpha)\,x_j^2\Big]\quad\text{on }\R^N,\qquad\text{with equality on }C_A,
\]
where 
\[
\ds\int_{\R^N}u _A\ud x=m_{N,s}\left(\prod_{k=1}^N \alpha_k\right)^{1/2}.\]
The latter equality comes from 
\begin{align*}
\int_{\R^N}u_A\ud x&=
\int_{\R^N}\left[1-\ds\sum_{k=1}^N \ds\frac{x^2_k}{\alpha_k}\right]_+^{1-s}\ud x
=
\Big(\prod_{k=1}^N\alpha_k\Big)^{1/2}|\Sph|\int_0^1(1-r^2)^{1-s}r^{N-1}\ud r\\
&=\Big(\prod_{k=1}^N\alpha_k\Big)^{1/2}\frac{|\Sph|}2B\Big(\frac N2,2-s\Big)=\Big(\prod_{k=1}^N\alpha_k\Big)^{1/2}\frac{\pi^{N/2}\Gamma(2-s)}{\Gamma(\frac N2+2-s)} .
\end{align*}
Accordingly, the function $\varrho_\alpha$
 defined in \eqref{eq:minimizer2} -- proportional to $u_A$ --  is a probability density, and it satisfies
\begin{equation}\label{EstarRho}
E_s*\varrho_\alpha(x)-\sum_{j=1}^N\partial_j\cV(\alpha)\,x_j^2-\frac12\cV(\alpha)\ \ge0\quad\text{on $\R^N$ with equality on $\Big\{x\in \R^N,\, \ds\sum_{k=1}^N  \ds\frac{x^2_k}{\alpha_k}\leq 1\Big\}$}.
\end{equation}

We extend \eqref{new:eq:V} to $\alpha\in[0,\infty)^N\setminus\{0\}$, with values in $(0,+\infty]$, and set $\cV(0)=+\infty$.
Based on these observations, and owing to the convexity of $\cV$, we are going to 
set up 
a variational approach in order that \eqref{EstarRho} matches the Euler-Lagrange equations \eqref{EL1}-\eqref{EL2}  involving  $\Lambda$.

\begin{proposition}\label{new:thm:convex}
Let $0<s<\frac N2$,   $\lambda_1,...,\lambda_N>0$, and set 
$$\alpha\in[0,\infty)^N\longmapsto j(\alpha)=\cV(\alpha)+\sum_{k=1}^N\frac{\alpha_k}{\lambda_k^2}.$$
\begin{enumerate}
\item[(i)] $j$ has a unique minimizer on $[0,\infty)^N$.
\item[(ii)]  $\alpha \in(0,\infty)^N$ is this minimizer if and only if $-\nabla\cV(\alpha)=(\frac{1}{\lambda_1^2},...,\frac1{\lambda_N^2})$. The map $-\nabla\cV$ is a $C^\infty$ diffeomorphism of $(0,\infty)^N$ onto an open cone $\mathcal C_s\subset(0,\infty)^N$, which is invariant under the permutations of the coordinates.
\item[(iii)] If $s\le\frac32$, the minimizer lies in $(0,\infty)^N$; hence $\mathcal C_s=(0,\infty)^N$.
\end{enumerate}
\end{proposition}

\noindent{\bf Proof of Theorem~\ref{thm:A}.}
Let $\Lambda=R\,\mathrm{diag}(1/\lambda_1^2,...,1/\lambda_N^2)R^\top\in \Symp$. By Proposition~\ref{new:thm:convex}, since $s<1\le\frac32$, there is a unique $\alpha\in(0,\infty)^N$ such that $-\partial_k\cV(\alpha)=\frac{1}{\lambda_k^2}$ for all $k\in \{1...,N\}$, and it is the unique minimizer of $j$. With the definition \eqref{eq:minimizer2}, set 
$\rho(x)=
\varrho_\alpha(R^\top x)$, or equivalently,
$$x\mapsto \rho(x)
=
\frac{\mathrm{det}(A)^{1/2}}{m_{N,s}}
\big[1-A x\cdot x\big]_+^{1-s}=\varrho_A(x),\qquad A=R\mathrm{diag}\Big(\ds\frac1{\alpha_1},...,\ds\frac{1}{\alpha_N}\Big)R^\top=RA_\alpha R^\top.
$$
Note that $0\le E_s*\rho\le\det(A)^{1/2}m_{N,s}^{-1}b(A)$ by \eqref{eq:ferrers}.
We evaluate \eqref{EstarRho} at $R^\top x$, using 
$\sum_{k=1}^N \frac{(R^\top x)_k^2}{\lambda_k^2}=(R^\top \Lambda R)R^\top x \cdot R^\top x=\Lambda x\cdot x$
and $E_s(R^\top x)=E_s(x)$: it tells us that 
$\rho$  satisfies the Euler-Lagrange relations \eqref{EL1}-\eqref{EL2} with $C_0=\frac12\cV(\alpha)$ and 
with equality on $C_A=\mathrm{supp}(\rho)$.
By Corollary~\ref{cor:min}, $\rho$ is the unique minimizer of $\cE_\Lambda$ over $\cP(\R^N)$.

Coming back to \eqref{eq:gap-ferrers}, that we multiply by $\frac{\mathrm{det}(A)^{1/2}}{m_{N,s}}$, 
together with \eqref{relVB},
 leads to the matrix identity  
 \begin{equation}\label{eq:matrix}
\ds\frac{\mathrm{det}(A)^{1/2}}{m_{N,s}}\cB(A)
= \Lambda
 \end{equation}
 since $A=RA_\alpha R^\top$ and $\det(A)^{1/2}=\prod_k\alpha_k^{-1/2}$.
Suppose  that  $\frac{\mathrm{det}(A)^{1/2}}{m_{N,s}}\cB(A)=\frac{\mathrm{det}(A')^{1/2}}{m_{N,s}}\cB(A')=\Lambda\in \Symp$.
It follows from Proposition~\ref{cor:ferrers}-(a) that $\rho'(x)=\frac{\mathrm{det}(A')^{1/2}}{m_{N,s}}u_{A'}(x)$ 
also satisfies the Euler-Lagrange relations \eqref{EL1}-\eqref{EL2}.
By Corollary~\ref{cor:min}, we thus have $\rho=\rho'$, their support coincide  and $A=A'$. 
We conclude that $A=RA_\alpha R^\top$
is the unique solution in 
 $\Symp$ of \eqref{eq:matrix}.
This completes the proof of Theorem~\ref{thm:A}.
\QED

\noindent{\bf Proof of Proposition~\ref{new:thm:convex}.}
By Fatou's lemma, we see that $\cV$ is lower semicontinuous on $[0,\infty)^N$. Since $\alpha\mapsto (\tau+\alpha)^{-1/2}$ is nonincreasing, $\cV(\alpha)\ge\cV(|\alpha|_\infty,...,|\alpha|_\infty)=|\alpha|_\infty^{s-\frac N2}\cV(1,...,1)$, and $j(\alpha)\ge\frac{1}{\max_j\lambda_j^2}\sum_{k=1}^N\alpha_k$. Hence minimizing sequences are bounded and stay away from $0$, and $j$ admits a minimizer on $[0,\infty)^N$, with a finite value. 
By strict convexity,
the minimizer is unique.

If $\alpha\in(0,\infty)^N$ is the minimizer, then $\nabla j(\alpha)=\nabla\cV(\alpha)+(\lambda^{-2}_1,...,\lambda_N^{-2})=0$,  since $\alpha$ is an interior point. Conversely, assume $\nabla j(\alpha)=0$ and let $\beta\in[0,\infty)^N$. For any $0\le t<1$, $\alpha+t(\beta-\alpha)$ lies in $(0,\infty)^N$, and $t\mapsto \varphi(t)=j(\alpha+t(\beta-\alpha))$ is convex and differentiable on $[0,1)$, with $\varphi'(0)=\nabla j(\alpha)\cdot(\beta-\alpha)=0$; hence $\varphi(t)\ge\varphi(0)$ for $t\in[0,1)$, and $j(\beta)\ge\liminf_{t\to1}\varphi(t)\ge j(\alpha)$ by lower semicontinuity. Thus $\alpha$ is the minimizer. For $\alpha\neq\alpha'$ in $(0,\infty)^N$, we have
\[
\big(\nabla\cV(\alpha)-\nabla\cV(\alpha')\big)\cdot(\alpha-\alpha')=\int_0^1D^2\cV\big(\alpha'+r(\alpha-\alpha')\big)(\alpha-\alpha')\cdot(\alpha-\alpha')\ud r>0 ,
\]
which shows that $-\nabla\cV$ is injective, and its Jacobian matrix $-D^2\cV(\alpha)$ is invertible. By the inverse function theorem, $-\nabla\cV$ is a $C^\infty$ diffeomorphism onto its image, which is open and contained in $(0,\infty)^N$ 
(since we always have $\partial_j \cV(\alpha)<0$).

Let $\alpha$ be the minimizer, and suppose that $\cI=\{k\in \{1,...,N\},\, \alpha_k=0\}$ is nonempty. Nevertheless $\cI\neq\{1,...,N\}$ since $\cV(0)=+\infty$. Let $\hat e$ be the vector in $\R^N$ such that $\hat e_k=1$ if $k\in \cI$, $0$ otherwise. The function  $\zeta : t\in [0,\infty)\mapsto \cV(\alpha+t\hat e)$ is convex, finite, continuous at $0$ by monotone convergence, and for $t>0$
\[
\zeta'(t)=-\Big(\frac N2-s\Big)\Big(\frac N2+1-s\Big) \#\cI  \int_0^\infty\frac{\tau^{s-1}
}{\tau+t} \prod_{k=1}^{N} (\tau +\alpha_k+t\hat e_k)^{-1/2} \ud\tau .
\]
As $t\searrow0$, the integrand increases to $
\tau^{s-2}\prod_{k=1}^N(\tau+\alpha_k)^{-1/2}=
\tau^{s-2-\#\cI/2}\prod_{k\notin\cI}(\tau+\alpha_k)^{-1/2}$, which is not integrable near $\tau=0$ when $s\le1+\frac{\#\cI}2$, in particular when $s\le\frac32$. Therefore, in this case, by monotone convergence $\zeta'(t)\to-\infty$ as $t\to 0$, and $j(\alpha+t\hat e)-j(\alpha)=\int_0^t\big(\zeta'(r)+\sum_{k\in \cI}\lambda_k^{-2}\big)\ud r<0$ for $t$ small enough, a contradiction.

With the same argument, we see that for  $s\le\frac12$, $\cV(\alpha)=+\infty$ as soon as one coordinate of $\alpha$ vanishes (the integrand behaves like $\tau^{s-1-\#\cI/2}$ near $0$): $j$ acts as a barrier function for $(0,\infty)^N$. For $s>\frac32$ and $\#\cI=1$, $\varphi'(0^+)$ is finite: the minimum of $j$ may be attained on the boundary of $(0,\infty)^N$, 
 an observation that will be used in the proof of Theorem~\ref{thm:D}.
\QED

\begin{rmk}\label{new:rem:sphere}
We observe that 
\[
\cV(\alpha)=\frac{\Gamma(s)\Gamma(\frac N2+2-s)}{\pi^{N/2}}\int_{\Sph}\Big(\sum_{k=1}^N\alpha_k\theta_k^2\Big)^{s-\frac N2}\ud\theta.
\]
Indeed,  combining $\int_0^\infty\tau^{s-1}e^{-\tau|x|^2}\ud\tau=\Gamma(s)\,|x|^{-2s}$ and $\int_{\R^N}e^{-(\tau+\alpha_k)x_k^2}\ud x=\pi^{N/2}(\tau+\alpha_k)^{-1/2}$ yields
\[\begin{array}{lll}
\ds\int_0^\infty\tau^{s-1}\prod_{k=1}^N(\tau+\alpha_k)^{-1/2}\ud\tau
&=&\ds\frac{\Gamma(s)}{\pi^{N/2}}\int_{\R^N}|x|^{-2s}\exp\Big(-\sum_{k=1}^N \alpha_kx_k^2\Big)\ud x 
\\[.4cm]&=&\ds\frac{\Gamma(s)}{\pi^{N/2}}\ds\int_{\Sph}\left(\int_0^\infty r^{N-1-2s}\exp\Big(-r^2\ds\sum_{k=1}^N \alpha_k\theta_k^2\Big)\ud r\right)\ud\theta
\\[.4cm]&=&
\ds\frac{\Gamma(s)\Gamma(N/2-s)}{2\pi^{N/2}}
\ds\int_{\Sph}\Big(\ds\sum_{k=1}^N \alpha_k\theta_k^2\Big)^{s-\frac N2}\ud \theta.\end{array}
\]
Therefore, $\cV(\alpha)$ appears as the integral over the sphere of a negative power of the support function of the ellipsoid $C_{A_\alpha}$.  We will go back to this interpretation in  Lemma~\ref{new:lem:dual-h} below.
\end{rmk}

\section{Perturbation by even and homogeneous kernels}
\label{sec:perturb}

Let us collect some notation used throughout this section.
For an even function $h\in L^1(\Sph)$ and $A\in\Symp$ we define
\begin{align}
&m_h(A)=\int_{\Sph}h(\theta)\,(A\theta\cdot\theta)^{-s}\ud\theta,\qquad&
K_h(A)=\int_{\Sph}h(\theta)\,(A\theta\cdot\theta)^{-s-1}\,A\theta\otimes A\theta\ud\theta,\label{eq:mK}\\
&b_h(A)=\frac{c_s}2\,m_h(A),\qquad&
\cB_h(A)=\frac{c_s}2\big(m_h(A)\,A-2s\,K_h(A)\big)\in\Sym .\label{eq:Bf}
\end{align}
For  $x\in\R^N$ and $\theta\in\Sph$ we set
\begin{equation}\label{eq:tA}
T_A(x,\theta)=\frac{Ax\cdot\theta}{(A\theta\cdot\theta)^{1/2}}.
\end{equation}
Finally,  for $(t,d)\in\R^2$, let
\begin{equation}\label{eq:GP}
G(t,d)=\int_\R|r|^{2s-1}\big[d+t^2-(r+t)^2\big]_+^{1-s}\ud r,\qquad P(t,d)=c_s\,(d+2st^2).
\end{equation}
For proving Theorems~\ref{thm:C} and~\ref{thm:B}, we compute $W_h*u_A$ by means of the coefficients \eqref{eq:mK}--\eqref{eq:GP} and show that it is a quadratic polynomial in $C_A$. The Euler--Lagrange relations \eqref{EL1}--\eqref{EL2} then become conditions on the matrix $A$: \eqref{EL1} reduces to the equation $\det(A)^{1/2}\cB_h(A)=m_{N,s}\Lambda$, and \eqref{EL2} to a sign condition on the potential outside $C_A$. 
The assumptions of Theorem~\ref{thm:C} for $s\le\frac12$ are  considerably weakened compared to 
 Theorem~\ref{thm:B} that covers the whole range $0<s<1$; the latter
  needs the smallness of $h-1$ for different purposes:
\begin{itemize}
\item For $\frac12<s<1$, 
we have already seen in Proposition~\ref{prop:fourier} that positivity of $h$ no longer implies positivity of $M_h$
 and even at this preliminary stage a strengthened condition is needed.
 \item The first Euler--Lagrange condition relies on the  minimization of a  strictly
convex function so that the matrix equation  $\det(A)^{1/2}\cB_h(A)=m_{N,s}\Lambda$ has a unique solution for every
$\Lambda\in\Symp$ as soon as $M_h>0$ on $\Sph$. 
\item The second Euler--Lagrange condition holds for every solution of this equation and every
even $h\ge0$ when $s\le\frac12$. For $\frac12<s<1$, it is obtained by a perturbation argument,
which requires $h-1$ to be small in $C^2(\Sph)$.
\end{itemize}
In particular, Theorem~\ref{thm:C} only requires $h$ to be continuous, even and positive, so that large perturbations of the isotropic kernel are allowed,  in every space dimension (to be compared to \cite[Theorem~1.1]{FMMRSV} which requires
$N\le5+2s$).
 For $\frac12<s<1$, the two results are complementary: \cite{FMMRSV} needs no
smallness but requires $N\le5+2s$, whereas Theorem~\ref{thm:B} holds in every dimension for
kernels close to the Riesz kernel. The numerical experiments of Section~\ref{sec:algorithms} indicate that,
for $N>5+2s$, the positivity of $h$ and of $M_h$ does not suffice, so that some assumption of
this kind cannot simply be dropped.

\subsection{Computation of perturbed Riesz potentials}

The main result of the Section states as follows, in particular it shows that $W_h*u_A$ is quadratic in the ellipsoid $C_A$.

\begin{proposition}\label{cor:quadratic}
Let $h\in L^1(\Sph)$ be even, $A\in\Symp$, and 
$b_h(A)$ and $\cB_h(A)$ as in~\eqref{eq:mK}--\eqref{eq:Bf}, $T_A$, $G$ and $P$ as in \eqref{eq:tA} and \eqref{eq:GP}.
\begin{enumerate}\item[(a)] For every $x\in\R^N$,
\[
b_h(A)-\cB_h(A)x\cdot x =\frac12\int_{\Sph}h(\theta)(A\theta\cdot\theta)^{-s}P\big(T_A(x,\theta),1-Ax\cdot x\big)\ud\theta .
\]
\item[(b)] $W_h*u_A+ \cB_h(A)x\cdot x -b_h(A)=0$ on $C_A$.
\item[(c)] For every $x\in\R^N$,
\begin{equation}\label{eq:gap-slicing}
W_h*u_A(x)+ \cB_h(A)x\cdot x -b_h(A)=\frac12\int_{\Sph}h(\theta)(A\theta\cdot\theta)^{-s}\,(G-P)\big(T_A(x,\theta),1-Ax\cdot x\big)\ud\theta .
\end{equation}
\item[(d)] $b_1=b$ and $\cB_1=\cB$ on $\Symp$, where $b$ and $\cB$ are defined in~\eqref{eq:B}.
\end{enumerate}
\end{proposition}

Proposition~\ref{cor:quadratic}-(d) gives two different expressions for $\cB$: the Ferrers-type formula~\eqref{eq:B} and the angular formula~\eqref{eq:Bf} with $h\equiv1$.
The proof relies on  one-dimensional computations, which are summarized in the following claim.

\begin{lemma}\label{lem:1d}
For $s\in(0,1)$ and $\tau\in\R$. let
\[
\Phi_s(\tau)=\int_{-1}^1|\sigma-\tau|^{2s-1}(1-\sigma^2)^{1-s}\ud\sigma,\qquad
\Psi_s(\tau)=\Phi_s(\tau)-c_s\big(1-(1-2s)\tau^2\big).
\]
\begin{enumerate}
\item[(a)] $\Psi_s(\tau)=0$ for $|\tau|\le1$.
\item[(b)]  If $s<\frac12$, then $\Psi_s(\tau)>0$ for $|\tau|>1$.
\item[(c)]  If $s=\frac12$, then $\Psi_s\equiv0$ on $\R$.
\item[(d)]  If $s>\frac12$, then $\Psi_s(\tau)\to-\infty$ as $|\tau|\to\infty$.
\end{enumerate}
Let $G$ and $P$  be defined by~\eqref{eq:GP}. Then,  $G(t,d)=0$ if $d+t^2\le0$, and $G(t,d)=(d+t^2)\,\Phi_s\big(t/\sqrt{d+t^2}\big)$ if $d+t^2>0$. In particular $G(t,d)=P(t,d)$ whenever $d\ge0$, and
\begin{equation}\label{eq:G-P}
G(t,d)-P(t,d)=(d+t^2)\,\Psi_s\Big(\frac{t}{\sqrt{d+t^2}}\Big)\qquad\text{whenever }d+t^2>0 .
\end{equation}
\end{lemma}

\noindent{\bf Proof.}
The function $\Phi_s$ is nothing but $E_s*u_A$ in dimension $N=1$ with $A=1$.
When $s<\frac12$,   relation \eqref{eq:ferrers} and Proposition~\ref{cor:ferrers} apply;  we have 
$\Phi_s(\sigma)+\cB_*\sigma^2-b_*\geq 0$ for any $\sigma\in \R$, and it vanishes when $|\sigma|\leq 1$,  with  
\[
b_*=k_{1,s}B\big(s,\tfrac12-s\big),\qquad \cB_*=k_{1,s}B\big(s,\tfrac32-s\big)=(1-2s)\,k_{1,s}B\big(s,\tfrac12-s\big),
\]
by the identity $B(x,y+1)=B(x,y)\frac y{x+y}$. Moreover $k_{1,s}B(s,\frac12-s)=\Gamma(2-s)\Gamma(s)=c_s$. Hence $b_*-\cB_*\sigma^2=c_s(1-(1-2s)\sigma^2)$, and Proposition~\ref{cor:ferrers} gives (a) and (b) for $s< \frac12$.

Proposition~\ref{cor:ferrers} does not apply when  $N=1$,  $s>\frac12$; in particular the integrals that define 
$b_1$ and $\cB_1$ diverge. We proceed by analytic continuation with respect to $s$. 
Let $|\tau|\le1$; the function $s\mapsto\Phi_s(\tau)$ is holomorphic in the strip $\{s\in \mathbb C,\, 0<\mathrm{Re}( s)<1\}$. Indeed,  the integrand is entire in $s$ for $\sigma\notin\{\tau,\pm1\}$, and for $a\le\mathrm{Re}( s)\le b$, with $0<a<b<1$, it is bounded by $|\sigma-\tau|^{2a-1}+|\sigma-\tau|^{2b-1}$, which is integrable on $(-1,1)$. The function $s\mapsto c_s(1-(1-2s)\tau^2)$ is also holomorphic in the strip. The two functions coincide on $(0,\frac12)$, hence on $(0,1)$.
For $s=\frac12$, we have $\Phi_{1/2}(\tau)=\int_{-1}^1(1-\sigma^2)^{1/2}\ud\sigma=\frac\pi2=c_{1/2}$ for every $\tau$, which implies (c).

Finally, let $s>\frac12$; for $|\tau|\geq 1$, we have $\Phi_s(\tau)\le(|\tau|+1)^{2s-1}\int_{-1}^1(1-\sigma^2)^{1-s}\ud\sigma=\mathscr O(|\tau|^{2s-1})$ as $|\tau|\to \infty$, whereas $c_s(1-(1-2s)\tau^2)=c_s+c_s(2s-1)\tau^2$ grows quadratically. It justifies (d).

The integrand in~\eqref{eq:GP} vanishes for a.e.\ $r$ if $d+t^2\le0$. When $d+t^2>0$, the change of variable $r=-t+\sigma\sqrt{d+t^2}$ yields
\[
G(t,d)=\int_{-1}^1|\sigma\sqrt{d+t^2}-t|^{2s-1}(d+t^2)^{1-s}(1-\sigma^2)^{1-s}\sqrt{d+t^2}\ud\sigma=(d+t^2)\Phi_s\Big(\ds\frac{t}{\sqrt{d+t^2}}\Big).
\]
Moreover $c_s(d+t^2)\big(1-(1-2s)t^2/(d+t^2)\big)=c_s(d+2st^2)=P(t,d)$, which gives~\eqref{eq:G-P}. If $d\ge0$ and $d+t^2>0$,  then $|\frac{t^2}{d+t^2}|\le1$ and $G(t,d)=P(t,d)$ by (a). If $d\ge0$ and $d+t^2=0$, then $t=d=0$ and $G(t,d)=P(t,d)=0$.
This ends the proof.
\QED

We have set up all the material to compute $W_h*u_A$, which is realized by reducing to the  one-dimensional framework of Lemma~\ref{lem:1d}.

\begin{lemma}\label{prop:slicing}
Let $G$, $P$ and $T_A$ be defined by~\eqref{eq:GP} and~\eqref{eq:tA}.
Let $h\in L^1(\Sph)$ be even and $A\in\Symp$. For every $x\in\R^N$, we have
\begin{equation}\label{eq:slicing}
W_h*u_A(x)=\frac12\int_{\Sph}h(\theta)\,(A\theta\cdot\theta)^{-s}\,G\big(T_A(x,\theta),1-Ax\cdot x\big)\ud\theta ,
\end{equation}
where the integral converges absolutely.
\end{lemma}

\noindent{\bf Proof.}
 Since $W_h(r\theta)=h(\theta)r^{2s-N}$ we get 
\[
W_h*u_A(x)=\int_{\R_N}
W_h(y)u_{A}(x+y)\ud y=
\int_{\Sph}h(\theta)\left(\int_0^\infty r^{2s-1}u_A(x+r\theta)\ud r\right)\ud\theta,
\]
the integral being absolutely convergent because $h\in L^1(\Sph)$, $r\mapsto r^{2s-1}$ is integrable near $0$, and $u_{A}$ is bounded with compact support (evaluated by $\lambda_{\mathrm{min}}(A)$). Using that $h$ is even, it recasts as
\[
W_h*u_{A}(x)=\ds\frac12\int_{\Sph}h(\theta)\left(\int_\R|r|^{2s-1}u_{A}(x+r\theta)\ud r\right)\ud\theta. 
\]
We express $u_{A}(x+r\theta)$ by using
\begin{equation}\label{eq:line}
\begin{array}{lll}
1-A(x+r\theta)\cdot(x+r\theta)&=&
1-Ax\cdot x -2r\,Ax\cdot\theta-r^2 A\theta\cdot \theta
\\&=&
1-Ax\cdot x + \ds\frac{(Ax\cdot \theta)^2}{A\theta\cdot \theta} -
\Big(r\sqrt{A\theta\cdot \theta}+\ds\frac{Ax\cdot \theta}{\sqrt{A\theta\cdot \theta}}\Big)^2
\\&=&
1-Ax\cdot x+T_A(x,\theta)^2 -(r\sqrt{A\theta\cdot \theta}+T_A(x,\theta))^2.
\end{array}\end{equation}
We arrive at 
\[\begin{array}{l}
\ds\int_\R|r|^{2s-1}u_A(x+r\theta)\ud r=\ds\int_\R|r|^{2s-1}\big[1-Ax\cdot x+T(x,\theta)^2-(\sqrt {A\theta\cdot \theta}r+T_A(x,\theta))^2\big]_+^{1-s}\ud r
\\[.4cm]
\qquad=
\ds\int_\R
\sqrt {A\theta\cdot \theta}^{1-2s}
|r|^{2s-1}\big[1-Ax\cdot x+T(x,\theta)^2-(r+T_A(x,\theta))^2\big]_+^{1-s}
\ds\frac{\ud r}{\sqrt {A\theta\cdot \theta}}
\\[.4cm]
\qquad=(A\theta\cdot \theta)^{-s}\times G(T_A(x,\theta),1-Ax\cdot x),
\end{array}\]
which yields \eqref{eq:slicing}.
\QED

\begin{rmk}\label{rem:line}
Identity~\eqref{eq:line} explains the roles of $t$ and $d$ in \eqref{eq:GP} and \eqref{eq:G-P}. For  $x\in\R^N$, $\theta\in\Sph$, let us set $a=A\theta\cdot\theta$, $t=t_A(x,\theta)$ and $d=1-Ax\cdot x$. Then $d+t^2$ is the maximum of $
y\mapsto 1-Ay\cdot y$ on the line $x+\R\theta$. Thus $d+t^2>0$ if and only if this line meets the interior of $C_A$. In that case, the line meets $C_A$ along the segment $\{x+r\theta:\ |\sqrt a\,r+t|\le\sqrt{d+t^2}\}$. This segment has length $2\sqrt{d+t^2}/\sqrt a$, and the substitution $r=(\sqrt{d+t^2}\sigma-t)/\sqrt a$, $\sigma\in[-1,1]$, parametrises it. If $x\notin C_A$, i.e.\ $d<0$, the line meets the interior of $C_A$ only if $t^2>|d|$.
\end{rmk}

\noindent{\bf Proof of Proposition~\ref{cor:quadratic}.}
Since $(Ax\cdot\theta)^2=(A\theta\otimes A\theta)x\cdot x$, the right hand side in the equality (a)
reads
\[
\frac12\int_{\Sph} h(\theta)(A\theta\cdot\theta)^{-s}c_s\Big(1-Ax\cdot x+2s\frac{(Ax\cdot\theta)^2}{A\theta\cdot\theta}\Big)\ud\theta
=b_h(A)-\frac{c_s}2m_h(A)\,Ax\cdot x+s\,c_s\,K_h(A)x\cdot x ,
\]
which is the asserted relation. If $x\in C_A$, then $1-Ax\cdot x\ge0$ and 
for any $\theta\in \Sph$, $G(T_A(x,\theta),1-Ax\cdot x)=P(T_A(x,\theta),1-Ax\cdot x)$ by Lemma~\ref{lem:1d}; hence (b) follows from~\eqref{eq:slicing} and (a). Item (c) follows by subtracting (a) from~\eqref{eq:slicing}. For (d), we have $W_1=E_s$, so (b) and Proposition~\ref{cor:ferrers}-(a) show that the quadratic polynomials $b_1(A)-\cB_1(A)x\cdot x$ and $b(A)-\cB(A)x\cdot x$ coincide on $C_A$. Since $C_A$ has nonempty interior, their coefficients coincide.
\QED

\subsection{Euler--Lagrange conditions}\label{sec:EL1}

By Proposition~\ref{cor:quadratic}-(b), for $A\in\Symp$ and  $\varrho_A=\frac{\mathrm{det}(A)^{1/2}}{m_{N,s}}u_A$,
 the normalised profile in \eqref{eq:rhoA}, we have
\[
W_h*\varrho_A+\Lambda x\cdot x=\frac{\det(A)^{1/2}}{m_{N,s}}\,b_h(A)+\Big(\Lambda-\frac{\det(A)^{1/2}}{m_{N,s}}\cB_h(A)\Big)x\cdot x\quad\text{on }C_A,
\]
so that 
this function is constant on $C_A$ if and only if
\begin{equation}\label{eq:EL1}
\det(A)^{1/2}\cB_h(A)=
m_{N,s}\Lambda.
\end{equation}
For $h=1$, we recover the   matrix equation \eqref{eq:matrix}. However, for a general $h$, $\cB_h$ is not equivariant under multiplications by orthogonal 
matrices, and the solution of \eqref{eq:EL1} need not be diagonal in an eigenbasis of $\Lambda$ and we should  replace the mere unknown vector $\alpha$ of the perturbation-less case by a matrix $A\in\Symp$. Accordingly, we introduce 
\[
\cV_h(\Sigma)=\frac{\kappa_{N,s}}{\gamma_0}\int_{\Sph}M_h(\omega)(\Sigma\omega\cdot\omega)^{s-\frac N2}\ud\omega,
\qquad \kappa_{N,s}=\frac{\Gamma(s)\Gamma(\frac N2+2-s)}{\pi^{N/2}}.\] For $\Sigma\in\Symp$ and $H\in\Sym$, differentiation under the integral sign gives
\begin{equation}\label{new:eq:first-var}
\frac{\ud}{\ud\epsilon}\cV_h(\Sigma+\epsilon H)\Big|_{\epsilon=0}=-\mathrm{Tr}\big(\cG_h(\Sigma)H\big)=-\langle \cG_h(\Sigma),H \rangle,
\end{equation}
with 
\[\cG_h(\Sigma)=\frac{\kappa_{N,s}}{\gamma_0}\Big(\frac N2-s\Big)\int_{\Sph}M_h(\theta )(\Sigma\theta \cdot\theta )^{s-\frac N2-1}\,\theta \otimes\theta \ud\theta ,\]
For $h\equiv1$, $M_h\equiv\gamma_0$ and, by Remark~\ref{new:rem:sphere}, $\cV_1(\mathrm{diag}\,\alpha)=\cV(\alpha)$ and $\cG_1(\mathrm{diag}\,\alpha)=\mathrm{diag}(-\nabla\cV(\alpha))$.

\begin{lemma}\label{new:lem:dual-h}
Let $N\ge2$, $0<s<1$, and let $h\in L^2(\Sph)$ be even and such that $\widehat{W_h}(\xi)=|\xi|^{-2s}M_h(\frac{\xi}{|\xi|})$ in $\mathcal S'(\R^N)$, with $M_h\in L^2(\Sph)$. Then, for every $A\in\Symp$,
\begin{gather*}
(i)\quad m_h(A)=\frac{\det(A)^{-1/2}}{\kappa_{N,s}}\,\cV_h(A^{-1}),\qquad (ii)\quad b_h(A)=\frac{m_{N,s}}2\det(A)^{-1/2}\cV_h(A^{-1}),\\
(iii)\quad \cB_h(A)=m_{N,s}\det(A)^{-1/2}\cG_h(A^{-1}).
\end{gather*}
\end{lemma}

\noindent{\bf Proof.}
Note that the required assumptions are fulfilled by the kernels of Proposition~\ref{prop:fourier}.
We are going to compute the quantities in \eqref{eq:mK}-\eqref{eq:Bf} 
by means of Fourier transforms.

Let $h^{(n)}=\sum_{k\le n}h_k$. 
As in the proof of Proposition~\ref{prop:fourier}, we use the expansion in spherical harmonics with 
$h^{(n)}=\sum_{k\le n}h_k$, and 
$W_{h^{(n)}}$ converges to $W_h$ in $\mathcal S'(\R^N)$ as $n\to \infty$ (the argument there only uses $h^{(n)}\to h$ in $L^1(\Sph)$ and $0<s<\frac N2$), and $\widehat{W_{h^{(n)}}}\to\widehat{W_h}$. Let $Y\in\mathcal H_k$, $\chi\in C^\infty_c((0,\infty))$, and test with $\varphi(\xi)=\chi(|\xi|)Y(\frac{\xi}{|\xi|})$. By Lemma~\ref{lem:stein}, for $n\ge k$, 
we get the two identities 
$$\begin{array}{l}\langle\widehat{W_{h^{(n)}}},\varphi\rangle=\gamma_{k,2s}\ds\int_0^\infty\chi(r)r^{N-1-2s}\ud r\int_{\Sph}hY\ud\theta,\\
[.4cm]
 \langle\widehat{W_h},\varphi\rangle=\ds\int_0^\infty\chi(r)r^{N-1-2s}\ud r\int_{\Sph}M_hY\ud\theta.\end{array}$$ This identifies the  component of $M_h$ in $\mathcal H_k$ as $\gamma_{k,2s}h_k$.

We are going to determine the Fourier transform of $W_A:x\mapsto (Ax\cdot x)^{-s}$. We write 
 $W_A(x)=|x|^{(N-2s)-N}h_A(\frac{x}{|x|})$, with $h_A
 =W_A|_{\Sph}\in C^\infty(\Sph)$ even, and $0<N-2s<N$.  We apply the previous step, with 
 $2s$ replaced by $N-2s$
and we infer   $\widehat{W_A}(\xi)=|\xi|^{2s-N}M_{h_A}(\frac{\xi}{|\xi|})$, where the component of $M_{ h_A}$ in $\mathcal H_k$ is $\gamma_{k,N-2s}h_{A,k}$. 
Besides, we remind that, for any
$\varphi\in\mathcal S(\R^N)$ and $S\in \Symp$, $\widehat {\varphi\circ S}(\xi)=\mathrm{det}(S)^{-1}
\widehat\varphi(S^{-1}\xi)$. We combine this for $(Ax\cdot x)^{-s}=|A^{1/2}x|^{-2s}$ and Lemma~\ref{lem:stein} with   $k=0$
to obtain 
\[
M_{h_A}(\theta)=\gamma_{0,N-2s}\det(A)^{-1/2}\,(A^{-1}\theta\cdot\theta)^{s-\frac N2}.
\]
 By definition, $\gamma_{k,2s}\gamma_{k,N-2s}=(-1)^k(2\pi)^N$; in particular $\gamma_{0,N-2s}=\frac{(2\pi)^N}{\gamma_0}$. Since $h$ and $h_A$ are even, their 
 spherical harmonics expansion involves only even coefficients $k$. 
 Parseval's identity in $L^2(\Sph)=\bigoplus_k\mathcal H_k$ yields
 \[\begin{array}{l}
\ds\frac{(2\pi)^N}{\gamma_0}\det(A)^{-1/2}\int_{\Sph}M_h(\theta)(A^{-1}\theta\cdot\theta)^{s-\frac N2}\ud\theta
=\ds\sum_{k}\gamma_{k,2s}\gamma_{k,N-2s}\int_{\Sph}h_k(\theta)h_{A,k}(\theta)\ud\theta\\[.4cm]
\qquad=(2\pi)^N\ds\int_{\Sph}h(\theta) h_A\ud\theta
=(2\pi)^N\ds\int_{\Sph}h(\theta)  (A\theta\cdot \theta)^{-s}\ud\theta
=(2\pi)^Nm_h(A),
\end{array}\]
which is (i); (ii) follows from \eqref{eq:Bf} and $c_s=\kappa_{N,s}m_{N,s}$.

Let $\xi\in\R^N\setminus\{0\}$, and for $\epsilon>-\frac{1}{A\xi\cdot\xi}$ let us set 
$$A_\epsilon=A+\epsilon\,A\xi\otimes A\xi=A^{1/2}\big(I+\epsilon A^{1/2}\xi\otimes A^{1/2}\xi\big)A^{1/2}\in\Symp.$$ We check that \[
\det(A_\epsilon)=\det(A)\,(1+\epsilon A\xi\cdot\xi),\qquad
A_\epsilon^{-1}=A^{-1}-\frac{\epsilon}{1+\epsilon A\xi\cdot\xi}\,\xi\otimes\xi
\]
(by using  Sherman--Morrison's formula for the latter). 
It follows that  $\frac{\ud}{\ud\epsilon}\det(A_\epsilon)^{-1/2}\big|_{\epsilon=0}=-\frac12(A\xi\cdot\xi)\det(A)^{-1/2}$
and $\frac{\ud}{\ud\epsilon}A_\epsilon^{-1}\big|_{\epsilon=0}=-\xi\otimes\xi$.

Since  $A_\epsilon\theta\cdot\theta=A\theta\cdot\theta+\epsilon(A\theta\cdot\xi)^2$,
we have
\[
m_h(A_\epsilon)=\int_{\Sph}h(\theta)\big(A\theta\cdot\theta+\epsilon(A\theta\cdot\xi)^2\big)^{-s}\ud\theta .
\]
For $|\epsilon|$ small, $A\theta\cdot\theta+\epsilon(A\theta\cdot\xi)^2\ge\frac12\lambda_{\min}(A)>0$ on $\Sph$. The
derivative in $\epsilon$ of the integrand  is therefore bounded by $C|h|\in L^1(\Sph)$, and we may
differentiate under the integral sign:
\[
\frac{\ud}{\ud\epsilon}m_h(A_\epsilon)\Big|_{\epsilon=0}
=-s\int_{\Sph}h(\theta)(A\theta\cdot\theta)^{-s-1}(A\theta\cdot\xi)^2\ud\theta=-s\,K_h(A)\xi\cdot\xi.
\]
But, by (i), $m_h(A_\epsilon)=\kappa_{N,s}^{-1}\det(A_\epsilon)^{-1/2}\cV_h(A_\epsilon^{-1})$. 
Using $\Sigma\omega\cdot\omega\ge\lambda_{\min}(\Sigma)$ and $M_h\in L^1(\Sph)$, differentiation under the integral sign
shows that $\cV_h\in C^1(\Symp)$: we use the derivative given by \eqref{new:eq:first-var}
with $H=-\xi\otimes\xi$ and $-\Tr\big(\cG_h(A^{-1})H\big)=\cG_h(A^{-1})\xi\cdot\xi$; we obtain
\[
\frac{\ud}{\ud\epsilon}m_h(A_\epsilon)\Big|_{\epsilon=0}
=\frac{\det(A)^{-1/2}}{\kappa_{N,s}}\Big(-\frac12(A\xi\cdot\xi)\,\cV_h(A^{-1})+\cG_h(A^{-1})\xi\cdot\xi\Big).
\]
Comparing the two formulae leads to
\[
-2s\,K_h(A)\xi\cdot\xi=\frac{\det(A)^{-1/2}}{\kappa_{N,s}}\Big(-(A\xi\cdot\xi)\,\cV_h(A^{-1})+2\,\cG_h(A^{-1})\xi\cdot\xi\Big),
\]
while (i) gives $m_h(A)\,A\xi\cdot\xi=\kappa_{N,s}^{-1}\det(A)^{-1/2}\cV_h(A^{-1})\,A\xi\cdot\xi$. By the definition
of $\cB_h$, adding these two identities, the terms containing $\cV_h$ cancel:
\[\begin{array}{lll}
\cB_h(A)\xi\cdot\xi&=&\ds\frac{c_s}2\Big(m_h(A)\,A\xi\cdot\xi-2s\,K_h(A)\xi\cdot\xi\Big)
=\frac{c_s}{\kappa_{N,s}}\det(A)^{-1/2}\,\cG_h(A^{-1})\xi\cdot\xi
\\&=&m_{N,s}\det(A)^{-1/2}\,\cG_h(A^{-1})\xi\cdot\xi.
\end{array}\] Both sides are quadratic forms of symmetric matrices that agree
for every $\xi$, so the matrices are equal, which is (iii).
\QED

\begin{lemma}\label{new:lem:matrix}
Let $0<s<\frac N2$, $\Lambda\in\Symp$, $h$ be as in Lemma~\ref{new:lem:dual-h}. Assume moreover that $M_h\in C^0(\Sph)$, $M_-:=\min M_h>0$, $M_+:=\max M_h$. Set $\cJ_{h,\Lambda}(\Sigma)=\cV_h(\Sigma)+\mathrm{Tr}(\Lambda\Sigma)$.
\begin{enumerate}
\item[(a)] $\cJ_{h,\Lambda}$ is strictly convex on $\Symp$, and $\Sigma\in\Symp$ minimizes $\cJ_{h,\Lambda}$ on $\Symp$ if and only if $\cG_h(\Sigma)=\Lambda$. In particular this equation has at most one solution.
\item[(b)] If $s\le\frac32$, $\cJ_{h,\Lambda}$ has a minimizer in $\Symp$.
\item[(c)] Let $s\le\frac32$ and $0<m_-\le m_+$. If $m_-\gamma_0\le M_h\le m_+\gamma_0$ on $\Sph$, then
we can  find $c_1,c_2>0$ depending only on $N$, $s$, $\Lambda$, $m_\pm$ such that 
every solution of $\cG_h(\Sigma)=\Lambda$  
satisfies $c_1\mathbb I\le\Sigma\le c_2\mathbb I$.
\end{enumerate}
\end{lemma}

\noindent{\bf Proof.}
For $H\neq0$, $H\theta\cdot\theta\neq0$ for a.e.\ $\theta\in\Sph$, and $\epsilon\mapsto(\Sigma\theta\cdot\theta+\epsilon H\theta\cdot\theta)^{s-\frac N2}$ is then strictly convex; since $M_h>0$, $\epsilon\mapsto\cJ_{h,\Lambda}(\Sigma+\epsilon H)$ is strictly convex. Hence $\cJ_{h,\Lambda}$ is strictly convex on the convex set $\Symp$.
Morever \eqref{new:eq:first-var} gives $\frac{\ud}{\ud\epsilon}\cJ_{h,\Lambda}(\Sigma+\epsilon H)|_{\epsilon=0}=\mathrm{Tr}\big((\Lambda-\cG_h(\Sigma))H\big)$ 
 and $\Sigma$ is a minimizer if and only if all directional derivatives vanish, that is $\cG_h(\Sigma)=\Lambda$.
 This proves (a). 

For (b), we argue as in the proof of Proposition~\ref{new:thm:convex}. The function $\cV_h$, defined on the closed cone $\Symc$ of positive semi-definite matrices with values in $(0,+\infty]$, is lower semicontinuous by Fatou's lemma, $\cV_h(\Sigma)\ge\frac{M_-}{\gamma_0}\kappa_{N,s}|\Sph|\,|\Sigma|^{s-\frac N2}\geq 0$ since $0\leq \Sigma\theta\cdot\theta\le|\Sigma|$, and $\cJ_{h,\Lambda}(\Sigma)\ge\lambda_{\min}(\Lambda)\mathrm{Tr}(\Sigma)$. Thus 
minimizing sequences are bounded and 
$\cJ_{h,\Lambda}$ admits a minimizer $\Sigma$ on $\Symc$. We have to decide whether or not it lies in $\Symp$.
Suppose that $\mathrm{Ker}(\Sigma)$ has dimension $k\in\{1,...,N-1\}$, and let $\Pi$ be the orthogonal projection onto $\mathrm{Ker}(\Sigma)$. For $t>0$, we have
\[
\frac{\ud}{\ud t}\cJ_{h,\Lambda}(\Sigma+t\Pi)=\mathrm{Tr}(\Lambda\Pi)-\frac{\kappa_{N,s}}{\gamma_0}\Big(\frac N2-s\Big)\int_{\Sph}M_h(\theta)\big(\Sigma\theta\cdot\theta+t|\Pi\theta|^2\big)^{s-\frac N2-1}|\Pi\theta|^2\ud\theta .
\]
As $t\searrow0$, the integrand increases to $M_h(\theta)F(\theta)$, where
$F:x\in\R^N\setminus\{0\}\mapsto (\Sigma x\cdot x)^{s-\frac N2-1}|\Pi x|^2\in[0,+\infty]$.
The function $F$ is homogeneous of degree $2s-N>-N$, which allows us to  compute
\[
\int_{\R^N}F(x)e^{-|x|^2}\ud x=\int_0^\infty r^{2s-1}e^{-r^2}\ud r\times \int_{\Sph}F(\theta)\ud\theta
=\frac{\Gamma(s)}2\int_{\Sph}F(\theta)\ud\theta .
\]
Split $x=y+z$ with $y\in \mathrm{Ker}(\Sigma)$ and $z\in (\mathrm{Ker}(\Sigma))^\perp$ so that  $\Pi x=y$ and
$\Sigma x\cdot x=\Sigma z\cdot z\le|\Sigma|\,|z|^2$. Since $s-\frac N2-1<0$, we obtain
\[
\int_{\R^N}F(x)e^{-|x|^2}\ud x\ \ge\ |\Sigma|^{s-\frac N2-1}\int_{\mathrm{Ker}(\Sigma)}|y|^2e^{-|y|^2}\ud y
\int_{\mathrm{Ker}(\Sigma)^\perp}|z|^{2s-N-2}e^{-|z|^2}\ud z .
\]
The first integral is positive since $\dim (\mathrm{Ker}(\Sigma))=k\ge1$. The second one is over a space of dimension
$N-k\ge1$, and it is infinite when $s\le1+\frac k2$, in particular
when $s\le\frac32$. Since $M_h\ge M_->0$, monotone convergence gives
$\frac{\ud}{\ud t}\cJ_{h,\Lambda}(\Sigma+t\Pi)\to-\infty$ as $t\searrow0$.We deduce that  $\cJ_{h,\Lambda}(\Sigma+t\Pi)-\cJ_{h,\Lambda}(\Sigma)=\int_0^t \frac{\ud}{\ud s}\cJ_{h,\Lambda}(\Sigma+s\Pi)\ud s<0$ for $t>0$ small,
a contradiction.

We turn to (c).
Let $\Sigma\in\Symp$ be such that $\cG_h(\Sigma)=\Lambda$. By (a), $\Sigma$ minimizes $\cJ_{h,\Lambda}$
on $\Symp$, so that $\cJ_{h,\Lambda}(\Sigma)\le\cJ_{h,\Lambda}(\mathbb I)$. Since $\cV_h\ge0$, this gives
\[
\lambda_{\min}(\Lambda)\mathrm{Tr}(\Sigma)\le\cJ_{h,\Lambda}(\Sigma)\le\cJ_{h,\Lambda}(\mathbb I)\le\frac{M_+}{\gamma_0}\kappa_{N,s}|\Sph|+\mathrm{Tr}(\Lambda).\]
Since the eigenvalues of $\Sigma$ are positive, $\lambda_{\max}(\Sigma)\le\mathrm{Tr}(\Sigma)$, hence
$\Sigma x\cdot x \leq \mathrm{Tr}(\Sigma)|x|^2 \leq c_2|x|^2$ 
with
$c_2=\frac{m_+\kappa_{N,s}|\Sph|+\mathrm{Tr}(\Lambda)}{\lambda_{\min}(\Lambda)}$.
 Let $\omega$ be a unit eigenvector
$\Sigma\omega=\lambda_{\min}(\Sigma)\omega$.  As in (b), we  use homogeneity properties to write $$\int_{\Sph}(\Sigma \theta\cdot \theta)^{s-\frac N2-1}(\theta\cdot\omega)^2 \ud\theta=\frac2{\Gamma(s)}\int_{\R^N}(\Sigma x\cdot x)^{s-\frac N2-1}(x\cdot\omega)^2e^{-|x|^2}\ud x.$$
Write $x\in\R^N$ as $x=t\omega+\hat x$ with $t\in\R$ and $\hat x\cdot \omega=0$. Since
$\Sigma \hat x\cdot\omega=\lambda_{\min}(\Sigma) \hat x \cdot\omega=0$ and $\Sigma\le c_2\mathbb I$, we get
\[
\Sigma x\cdot x=\lambda_{\min} t^2+\Sigma \hat x\cdot \hat x\le\lambda_{\min}  t^2+c_2|\hat x|^2 .
\]
Owing to the equation $\cG_h(\Sigma)=\Lambda$, we obtain 
\[\begin{array}{lll}
\lambda_{\max}(\Lambda)\ge\Lambda\omega\cdot\omega&=&
\cG_h(\Sigma)\omega\cdot\omega
=\ds\frac{\kappa_{N,s}}{\gamma_0}\Big(\frac N2-s\Big)\int_{\Sph}M_h(\theta)
(\Sigma \theta\cdot \theta)^{s-\frac N2-1}(\theta\cdot\omega)^2
\ud\theta
\\[.4cm]
&\geq&
 \ds\frac{2m_-\kappa_{N,s}}{\Gamma(s)}\Big(\frac N2-s\Big)\int_{\R^N}(\Sigma x\cdot x)^{s-\frac N2-1}(x\cdot\omega)^2e^{-|x|^2}
\ud x
\\[.4cm]&\geq&
\underbrace{\ds\frac{2m_-\kappa_{N,s}}{\Gamma(s)}\Big(\frac N2-s\Big)}_{=\nu_0>0}\underbrace{\ds\int_{\R}\int_{\R^{N-1}}\big(\lambda_{\min}(\Sigma) t^2+c_2|\hat x|^2\big)^{s-\frac N2-1}\,t^2\,e^{-t^2-|\hat x|^2}\ud \hat x\ud t }_{=\Psi(\lambda_{\min}(\Sigma))}
\end{array}\]
We observe that  $\mu \in (0,\infty)\mapsto \Psi(\mu)$ is nonincreasing  and monotone convergence gives
\[
\ds\lim_{\mu \searrow 0}\Psi(\mu)=  c_2^{s-\frac N2-1}\int_{\R}t^2e^{-t^2}\ud t\int_{\R^{N-1}}|z|^{2s-N-2}e^{-|z|^2}\ud z=+\infty ,
\]
since $2s-N-2\le-(N-1)$ for $s\le\frac32$. Consequently, there exists  $c_1>0$ such that
$\nu_0\Psi(c_1)>\lambda_{\max}(\Lambda)$. Assuming  $\lambda_{\min}(\Sigma)<c_1$
would lead, by monotonicity of $\Psi$, to 
$\nu_0\Psi(\lambda_{\min}(\Sigma))\ge \nu_0\Psi(c_1)>\lambda_{\max}(\Lambda)$, a contradiction. We conclude that  $\Sigma\ge c_1\mathbb I$.
\QED

\begin{coro}\label{new:cor:Bh}
Let $N\ge2$, $0<s<1$, and let $h$ be as in Lemma~\ref{new:lem:matrix}.
\begin{enumerate}
\item[(a)] For every $A\in\Symp$, $\det(A)^{1/2}\cB_h(A)=m_{N,s}\cG_h(A^{-1})$, and
\(
W_h*\varrho_A=\frac12\cV_h(A^{-1})-\cG_h(A^{-1})x\cdot x\) on \(C_A .
\)
Consequently, for every $\Lambda\in\Symp$ there is a unique $A\in\Symp$ such that 
\eqref{eq:EL1} holds, 
namely $A=\Sigma^{-1}$, where $\Sigma$ is the unique minimizer of $\cJ_{h,\Lambda}$.
\item[(b)] If $\Lambda$ is diagonal and $h$ is invariant under the reflections $\theta_j\mapsto-\theta_j$, then the solution $A$ of (a) is diagonal.
\end{enumerate}
\end{coro}

\noindent{\bf Proof.}
The first assertion follows from Lemma~\ref{new:lem:dual-h} and Proposition~\ref{cor:quadratic}-(b). The equation \eqref{eq:EL1} thus reads $\cG_h(A^{-1})=\Lambda$, and Lemma~\ref{new:lem:matrix}-(a)-(b) concludes.

Let $R_j$ stand for the matrix of the reflexion on the $j$th coordinate. If $h\circ R_j=h$, then $W_h\circ R_j=W_h$, $\widehat{W_h}\circ R_j=\widehat{W_h}$ and $M_h\circ R_j=M_h$, so that $\cV_h(R_j\Sigma R_j)=\cV_h(\Sigma)$; and that $\Lambda$ is diagonal implies $\mathrm{Tr}(\Lambda R_j\Sigma R_j)=\mathrm{Tr}(\Lambda\Sigma)$. By uniqueness, the minimizer $\Sigma$ of $\cJ_{h,\Lambda}$ satisfies $R_j\Sigma R_j=\Sigma$ for all $j$, hence it is diagonal, and so is $A=\Sigma^{-1}$.
\QED

For an even function $h\in L^1(\Sph)$ and $A\in\Symp$ we define the \emph{gap}
\begin{equation}\label{eq:gap}
x\longmapsto \phi_{h,A}(x)=W_h*u_A(x)+\cB_h(A)x\cdot x-b_h(A),
\end{equation}
The application is linear with respect to  $h$ and, by Proposition~\ref{cor:quadratic}, it vanishes on $C_A$. Two observations reduce the second Euler--Lagrange condition to a sign condition on the gap. First, if 
 $A$ solves~\eqref{eq:EL1}, then 
\begin{equation}\label{eq:EL2-gap}
W_h*\varrho_A(x)+\Lambda x\cdot x-
\ds\frac{\mathrm{det}(A)^{1/2}}{m_{N,s}}
b_h(A)=\ds\frac{\mathrm{det}(A)^{1/2}}{m_{N,s}}\phi_{h,A}(x)
\qquad\text{on }\R^N 
\end{equation}
so that $\varrho_A$ satisfies \eqref{EL1} if and only if $\phi_{h,A}\ge0$ on $\R^N$.
Expanding $h=1+\Omega$, we get $\phi_{h,A}=\phi_{1,A}+\phi_{\Omega,A}$ with the same matrix $A$ in both terms.
Second, by Proposition~\ref{cor:ferrers}-(a) and Proposition~\ref{cor:quadratic}-(d), the unperturbed gap is given in closed form by
\begin{equation}\label{eq:gap0}
\phi_{1,A}(x)=k_{N,s}\int_0^\infty\big[(A^{-1}+\tau\mathbb I)^{-1}x\cdot x-1\big]_+\tau^{s-1}w_A(\tau)\ud\tau .
\end{equation}
The case $0<s\leq \frac12$ can be handled directly: the following claim establishes the 
second Euler-Lagrange condition.

\subsubsection{The case $0<s\leq \frac12$; proof of Theorem~\ref{thm:C}}

\begin{lemma}[Case $s\le\frac12$]\label{prop:slicing-positive}
Let $s\in(0,\frac12]$, $A\in\Symp$ and $h\in L^1(\Sph)$ be even with $h\ge0$. Then $\phi_{h,A}\ge0$ on $\R^N$. If $0<s<\frac12$ and $h\not\equiv0$, then $\phi_{h,A}>0$ on $\R^N\setminus C_A$.
\end{lemma}

\noindent{\bf Proof.}
For $x\notin C_A$ we have $1-Ax\cdot x<0$.
Coming back to \eqref{eq:gap-slicing}, 
it suffices to show that $(G-P)(t,d)\ge0$ for all $t\in\R$ and $d<0$,  since $h(\theta)(A\theta\cdot\theta)^{-s}\geq 0$. 
We distinguish two cases:

-- If $d+t^2\le0$, then $G(t,d)=0$ by Lemma~\ref{lem:1d}. With $t=t_A(x,\theta)$ and $d=1-Ax\cdot x$, this means that  the line $x+\R\theta$ does not meet the interior of $C_A$; see Remark~\ref{rem:line}. Moreover $t^2\le-d$ and $0<s\leq \frac12$ imply
\(
P(t,d)=c_s(d+2st^2)\le c_s(d-2sd)=-c_s(1-2s)|d|\le0 ,
\)
with strict inequality if $s<\frac12$. Thus $(G-P)(t,d)\ge0$.

-- Otherwise $0< d+t^2<t^2$, so $\frac{|t|}{\sqrt{d+t^2}}>1$, and by~\eqref{eq:G-P} and Lemma~\ref{lem:1d}-(b) \& (c), we have
\(
(G-P)(t,d)=d+t^2\,\Psi_s\big (\frac{t}{\sqrt{d+t^2}}\big)\ge0 ,
\)
with strict inequality if $s<\frac12$.
\QED

\begin{rmk}\label{rem:slicing-meaning}
Lemma~\ref{prop:slicing-positive} has a simple interpretation. By~\eqref{eq:gap-slicing}, the gap of an arbitrary nonnegative even kernel is a superposition, over directions $\theta$, of the gaps of the one-dimensional problems obtained by restricting $u_A$ to lines $x+\mathbb R\theta$. For $s\le\frac12$ the one-dimensional kernel $|r|^{2s-1}$ is nonincreasing in $|r|$, and each one-dimensional problem satisfies its own Euler--Lagrange inequality.  This fails for $s>\frac12$; see Remark~\ref{rem:s-large}.
\end{rmk}

\noindent
{\bf Proof of Theorem~\ref{thm:C}.}
By Proposition~\ref{prop:fourier}-(i)-(ii), $M_h$ is continuous and $M_h\ge\gamma_0\min h>0$
and Corollary~\ref{cor:min} then show that $\cE_{h,\Lambda}$ admits a unique minimizer. By Corollary~\ref{new:cor:Bh}, there is a unique $A\in\Symp$ such that \eqref{eq:EL1} holds. 
 By Proposition~\ref{cor:quadratic} and Lemma~\ref{prop:slicing-positive}, the gap $\phi_{h,A}$ of \eqref{eq:gap}--\eqref{eq:EL2-gap} is nonnegative on $\R^N$ and vanishes on $C_A$. 
Thus $\varrho_A$ satisfies \eqref{EL1}-\eqref{EL2},
with $C_0=\frac{\det(A)^{1/2}}{m_{N,s}}\,b_h(A)=\frac12\cV_h(A^{-1})$, and it is the minimizer of $\cE_{h,\Lambda}$ by Corollary~\ref{cor:min}. The last assertion follows from Corollary~\ref{new:cor:Bh}-(b).
\QED

\subsubsection{The case $\frac12<s< 1$; proof of Theorem~\ref{thm:B}}

When $0<s\leq \frac12$, Theorem~\ref{thm:B} follows from Theorem~\ref{thm:C}. 
For the case $\frac12<s<1$, we will obtain the second Euler-Lagrange condition by a perturbative argument and Theorem~\ref{thm:B} follows from the following claim, combined  to Corollary~\ref{cor:min}. 
  
\begin{lemma}\label{prop:EL2}
Let $K\subset\Symp$ be compact. There exists $0<\epsilon\leq 1$ that depends on $N,s,K$ such that, for every even $\Omega\in C^2(\Sph)$ with $\|\Omega\|_{C^2(\Sph)}\le\epsilon$ and every $A\in K$, the gap $\phi_{1+\Omega,A}$ vanishes on $C_A$ and is strictly positive on $\R^N\setminus C_A$.
\end{lemma}

We already know that the gap $\phi_{h,A}$ vanishes on $C_A$ by Proposition~\ref{cor:quadratic}-(b).
We are going to show that, for a certain constant $c'_K>0$,  \begin{equation}\label{below}
\phi_{1+\Omega,A}(x)=\phi_{1,A}(x)+\phi_{\Omega,A}(x)\ge
c'_K
\big(\delta^{1+s}+\delta^2\big)>0,\qquad \delta=\dist(x,C_A)
\end{equation}
holds for any $A\in K$ and $\|\Omega\|_{C^2}$ small enough. This will be obtained as a consequence of the following Lemmas.

\begin{lemma}\label{lem:gap0-lower}
Let $K\subset\Symp$ be compact. There exists $c_K>0$ such that, for every $A\in K$ and every $x\in\R^N\setminus C_A$,
\[
\phi_{1,A}(x)\ge c_K\big(\delta^{1+s}+\delta^2\big),\qquad\delta=\dist(x,C_A).
\]
\end{lemma}

\noindent{\bf Proof.}
Since $E_s$ is rotation invariant, for any orthogonal matrix $R$, we have $\phi_{1,RAR^\top}(Rx)=\phi_{1,A}(x)$ and $\dist(Rx,C_{RAR^\top})=\dist(x,C_A)$. We may therefore assume $A=\mathrm{diag}(a_1^{-2},...,a_N^{-2})$ with $a_j\in[a_*,a^*]^N$, where $0<a_*\le a^*<\infty$ depend only on $K$. Accordingly, $C_A\subset B(0,a^*)$. Let
\[
\beta_K=\min_{A\in K}\lambda_{\min}(\cB(A))>0,\qquad b_K=\max_{A\in K}b(A),\qquad R_K=\max\Big\{\sqrt{\frac{2b_K}{\beta_K}}, 1+a^*\Big\},
\]
which are all finite and positive by continuity of $b$ and $\cB$. 

Let $x\notin C_A$. The function $q_x:\tau\mapsto (A^{-1}+\tau \mathbb I)^{-1} x\cdot x=\sum_j\frac{x_j^2}{a^2_j+\tau}$ is strictly decreasing and convex on $[0,\infty)$, with $q_x(0)=Ax\cdot x>1$ and $\lim_{\tau\to \infty}q_x(\tau)=0$. Therefore, 
there exists a unique  $\lambda>0$ (depending on $x$) that satisfies   $q_x(\lambda)=1$. By convexity, for $0\le\tau\le\lambda$,
\[
q_x(\tau)-1\ge\big|\partial_\tau q_x(\lambda)\big|(\lambda-\tau),\quad
\big|\partial_\tau q_x(\lambda)\big|=\sum_j\frac{x_j^2}{(a_j^2+\lambda)^2}\geq \ds\frac{1}{a^{*2}+\lambda}\sum_j\frac{x_j^2}{a_j^2+\lambda}=
\frac{q_x(\lambda)}{a^{*2}+\lambda}=\frac1{a^{*2}+\lambda}.
\]
Since $\tau\mapsto w_A(\tau)$ is non increasing, we also have $w_A(\tau)\ge w_A(\lambda)\ge(1+\lambda/a^2_*)^{-N/2}$ on $[0,\lambda]$, and from \eqref{eq:gap0} we deduce the bound from below
\begin{equation}\label{eq:gap0-lambda}
\phi_{1,A}(x)\ge\frac{k_{N,s}}{(1+\lambda/a_*^2)^{N/2}(a^{*2}+\lambda)}\int_0^\lambda(\lambda-\tau)\tau^{s-1}\ud\tau
=\frac{k_{N,s}\,\lambda^{1+s}}{s(1+s)(1+\lambda/a_*^2)^{N/2}(a^{*2}+\lambda)} .
\end{equation}
Next, we also estimate $\delta$ by means of  $\lambda$. The point $y$ with coordinates $y_j=x_j\sqrt{\frac{a_j^2}{a^2_j+\lambda}}$ satisfies $Ay\cdot y=q_x(\lambda)=1$, so $y\in\partial C_A$. Using $1-(1+u)^{-1/2}\le \frac u2$ and $|x|^2\le(a^{*2}+\lambda)q_x(\lambda)=a^{*2}+\lambda$, we get
\begin{equation}\label{eq:delta-lambda}
\delta\le|x-y|
=\sqrt{\ds\sum_{j=1}^N \Big(x_j-x_j\sqrt{\frac{a_j^2}{a^2_j+\lambda}}\Big)^2}
=\sqrt{\ds\sum_{j=1}^N x_j^2(1-(1+\lambda/a^2_j)^{-1/2})^2}
\le\frac{\lambda}{2a_*^2}|x|\le\frac{\lambda\sqrt{a^{*2}+\lambda}}{2a_*^2} .
\end{equation}
We distinguish two situations that cover $\R^N\setminus C_A$:
 
--  Case $|x|\le R_K$. From $1=q_x(\lambda)\le\frac{|x|^2}{a^2_*+\lambda}$ we get $0<\lambda\leq R_K^2$
and, by \eqref{eq:delta-lambda}, $\delta\leq C_K\lambda$.
Then~\eqref{eq:gap0-lambda} gives $\phi_{1,A}(x)\ge c\,\lambda^{1+s}\ge c'\delta^{1+s}\ge c''(\delta^{1+s}+\delta^2)$.

-- Case  $|x|>R_K$. Since $E_s*u_A\ge0$, we have $\phi_{1,A}(x)\ge\cB(A)x\cdot x-b(A)\ge\beta_K|x|^2-b_K\ge\frac{\beta_K}2|x|^2$. Moreover $\delta\ge|x|-a^*\ge1$, so $\delta^{1+s}\le\delta^2$, and $\delta\le|x|$. Hence $\phi_{1,A}(x)\ge\frac{\beta_K}4(\delta^{1+s}+\delta^2)$.
\QED

\begin{lemma}\label{lem:holder}
Let $\beta\in(0,1)$ and let $\mathsf K\in C^1(\R^N\setminus\{0\})$ satisfy $|\mathsf K(y)|\le M|y|^{\beta-N}$ and $|\nabla\mathsf K(y)|\le M|y|^{\beta-N-1}$ for $y\neq0$. Let $\alpha>0$ such that  $\alpha+\beta<1$
and $g\in C^{0,\alpha}(\R^N)$ with compact support. Then $\mathsf K*g$ is H\"older continuous of order $\alpha+\beta$, and
\[
[\mathsf K*g]_{\alpha+\beta}\le C(N,\alpha,\beta)\,M\,[g]_\alpha,
\]
where $[g]_\alpha$ stands for  $\sup_{x\neq y}\frac{|g(x)-g(y)|}{|x-y|^\alpha}.$
\end{lemma}

\noindent
{\bf Proof.}
The kernel $\mathsf K$ is locally integrable since $\beta\in (0,1)$, so that, $g$ being compactly supported, 
 $\mathsf K*g$ is well defined. 
 Provided 
 \begin{equation}\label{diffK}
 \int_{\R^N}\big(\mathsf K(x-y)-\mathsf K(x'-y)\big)\ud y=0
 \end{equation}
 we can write
 \[
\mathsf K*g(x)-\mathsf K*g(x')=\int_{\R^N}\big(\mathsf K(x-y)-\mathsf K(x'-y)\big)\big(g(y)-g(x)\big)\ud y=
\int_{|x-y|<2|x-x'|}...\ud y+ \int_{|x-y|\geq 2 |x-x'|}...\ud y
.
\]
 We estimate, on the one hand,
\[\begin{array}{lll}
\Big| \ds\int_{|x-y|<2|x-x'|}...\ud y\Big|
&\leq&
M[g]_\alpha \Big(\ds\int_{|x-y|<2|x-x'|}
\big(
|x-y|^{\beta-N}+|x'-y|^{\beta-N} \big)
|x-y|^\alpha\ud y
\\[.4cm]
&\leq&
M[g]_\alpha \left(|\Sph| \ds\int_0^{2|x-x'|}\ds\frac{r^{N-1}}{r^{N-\alpha-
\beta}}\ud r
+|x-x'|^\alpha\ds\int_{|x'-y|<3|x-x'|}|x'-y|^{\beta-N}
\ud y\right)
\\[.4cm]
&\leq&
M[g]_\alpha |\Sph|\left(\ds\frac{2^{\alpha+\beta}}{\alpha+\beta}
+\ds\frac{3^\beta}\beta\right)
|x-x'|^{\alpha+\beta}
\end{array}\]
and, on the other hand,
\[\begin{array}{lll}
\Big| \ds\int_{|x-y|\geq 2|x-x'|}...\ud y\Big|
&\leq&  [g]_\alpha\ds\int_{|x-y|\geq 2|x-x'|}
\left(\ds\int_0^1 |\nabla \mathsf K(x-y+\theta(x'-x))|\ud \theta \right)|x'-x|\, |x-y|^\alpha\ud y
\\[.4cm]
&\leq& M[g]_\alpha |x'-x| \ds\int_{|x-y|\geq 2|x-x'|}\ds\int_0^1 |(x-y+\theta(x'-x))|^{\beta-N-1} |x-y|^\alpha\ud \theta\ud y
\end{array}\]
where in the integration domain $ |(x-y+\theta(x'-x))|\geq |x-y|-|x'-x|\geq \frac{|x-y|}{2}$ so that
\[\begin{array}{lll}
\Big| \ds\int_{|x-y|\geq 2|x-x'|}...\ud y\Big|&\leq& 2^{N+1-\alpha-\beta}M[g]_\alpha |x-x'| \ds\int_{|x-y|\ge 2|x-x'|} |x-y|^{-N-1+\beta+\alpha}\ud y\\[.4cm]
 &\leq&2^{N+1-\alpha-\beta}|\Sph|M[g]_\alpha\ds\int_{2|x-x'|}^\infty 
 \ds\frac{\ud r}{r^{2-\alpha-\beta}}
 \\
[.4cm]
&\leq&\ds\frac{2^{N}M[g]_\alpha|\Sph|}{1-\alpha-\beta}\, |x-x'|^{\alpha+\beta}.
\end{array}\]

 We are left with the task of justifying \eqref{diffK}.
 For $h\in\R^N$, let
\[
F(h)=\int_{\R^N}\big(\mathsf K(y)-\mathsf K(y+h)\big)\ud y .
\]
The integral converges absolutely, with
\begin{equation}\label{eq:F-bound}
\begin{array}{l}
\ds\int_{\R^N}|\mathsf K(y)-\mathsf K(y+h)|\ud y
=\ds\int_{|y|<2|h|}...\ud y+\int_{|y|\geq 2|h|}...\ud y
\\[.4cm]
\qquad\leq
 M\ds\int_{|y|<2|h|}\big( |y|^{-N+\beta}+|y+h|^{-N+\beta}\big)\ud y
+\ds\int_{|y|\geq 2|h|}\ds\int_0^1 |y+\theta h|^{-N+\beta-1}
|h| \ud\theta\ud y
\\[.4cm]\qquad\leq\ds\frac{M|\Sph|(2^\beta+3^\beta)}{\beta}|h|^\beta+
\frac{2^N|\Sph|}{1-\beta}\,M|h|^\beta=C_0|h|^\beta
.
\end{array}\end{equation}
Next, we observe that, for $h,h'\in\R^N$,
\[
F(h+h')=\int_{\R^N}\big(\mathsf K(y)-\mathsf K(y+h)\big)\ud y+\int_{\R^N}\big(\mathsf K(y+h)-\mathsf K(y+h+h')\big)\ud y=F(h)+F(h'),
\]
which implies  $F(nh)=nF(h)$ for $n\in\mathbb N\setminus \{0\}$. Therefore, with~\eqref{eq:F-bound}, we get
\[
|F(h)|=\frac{|F(nh)|}{n}\le \ds\frac{C_0|h|^\beta}{n^{1-\beta}}\xrightarrow[n\to\infty]{}0.
\]
Thus $F(h)=0$ for any $h\in \R^N$, and \eqref{diffK}
is nothing but $F(x'-x)=0$.
 \QED

\begin{lemma}\label{lem:gapOmega}
Let $s\in(\frac12,1)$ and let $K\subset\Symp$ be compact. There is $C_K<\infty$ such that, for every even $\Omega\in C^2(\Sph)$, every $A\in K$ and every $x\in\R^N\setminus C_A$,
\[
|\phi_{\Omega,A}(x)|\le C_K\,\|\Omega\|_{C^2(\Sph)}\big(\delta^{1+s}+\delta^2\big),\qquad\delta=\dist(x,C_A).
\]
\end{lemma}

\noindent{\bf Proof.}
We work on  $x\in \R^N\mapsto W_\Omega(x)=|x|^{2s-N}\Omega\big(\frac{x}{|x|}\big)=|x|^{2s-N}\tilde\Omega(x)$. 
Since $\nabla^j\tilde\Omega$ is homogeneous of degree $-j$, we have, for $y\neq0$,
\begin{equation}\label{eq:kappa-derivs}
|\nabla W_\Omega(y)|\le C\|\Omega\|_{C^1}|y|^{2s-N-1},\qquad |D^2W_\Omega(y)|\le C\|\Omega\|_{C^2}|y|^{2s-N-2}.
\end{equation}
In particular, 
 $\nabla W_\Omega$ is locally integrable, since $2s-1>0$. 
 We compute the distributional gradient of $W_\Omega$: for $\varphi\in C^\infty_c(\R^N)$,
 $\lim_{\epsilon\to 
 0} -\int_{|y|>\epsilon} W_\Omega(y)
 \nabla\varphi(y)\ud y
 =
 \lim_{\epsilon\to 
 0} \int_{|y|>\epsilon}  \nabla W_\Omega(y)
\varphi(y)\ud y-\int_{|y|=\epsilon}   W_\Omega(y)
\varphi(y) \frac{y}{|y|} \ud \sigma(y)$.
 The boundary term is of order $\mathscr O(\epsilon^{2s-1})$, and it thus tends to 0 as $\epsilon\to0$: the distributional gradient of $W_\Omega$ coincide with the pointwise gradient, and the formula $\nabla(W_\Omega*u_A)=(\nabla W_\Omega)*u_A$ holds  in $\mathcal D'(\R^N)$. We now analyze its continuity.

 We first show that $u_A$ is H\"older continuous of order $1-s$ on $\R^N$:
\begin{equation}\label{eq:uA-holder}
|u_A(x)-u_A(y)|\le(2|A|\lambda_{\min}(A)^{-1/2})^{1-s}|x-y|^{1-s},\qquad x,y\in\R^N,
\end{equation}
($\lambda_{\min}(A)^{-1/2}$ is the radius of the smallest ball centred at $0$ containing $C_A$). We use the elementary inequality $|a_+^{1-s}-b_+^{1-s}|\le|a-b|^{1-s}$ for $a,b\in\R$, and distinguish three cases:

-- If $x,y\in C_A$, then $|x+y|\le2\lambda_{\min}(A)^{-1/2}$, so $|Ax\cdot x-Ay\cdot y|=|A(x-y)\cdot(x+y)|\le2|A|\lambda_{\min}(A)^{-1/2} |x-y|$. It gives~\eqref{eq:uA-holder}.

-- If $x\in C_A$ and $y\notin C_A$, let $\hat y$ be the point where the segment $[x,y]$ meets $\partial C_A$; it exists because $r\mapsto A(x+r(y-x))\cdot(x+r(y-x))$ is continuous, at most $1$ at $r=0$ and larger than $1$ at $r=1$. Then $u_A(y)=u_A(\hat y)=0$ and $|x-\hat y|\le|x-y|$. Applying the previous estimate to $x,\hat y \in C_A$ yields
\[
|u_A(x)-u_A(y)|=|u_A(x)-u_A(\hat y)|\le(2|A|\lambda_{\min}(A)^{-1/2})^{1-s}|x-\hat y|^{1-s}\le(2|A|\lambda_{\min}(A)^{-1/2})^{1-s}|x-y|^{1-s}.
\]
The case $x\notin C_A$, $y\in C_A$ is symmetric.

-- If $x,y\notin C_A$, then $u_A(x)=u_A(y)=0$, and~\eqref{eq:uA-holder} is trivial.

\noindent
Thus $[u_A]_{1-s}\le(2|A|\lambda_{\min}(A)^{-1/2})^{1-s}$, and this is bounded uniformly for $A\in K$.
 Apply Lemma~\ref{lem:holder} to $\mathsf K=\partial_jW_\Omega$, which is homogeneous of degree $(2s-1)-N$, with $\beta=2s-1\in(0,1)$, $g=u_A$ and $\alpha=1-s$, so that $\alpha+\beta=s<1$. We obtain
\[
[\nabla(W_\Omega*u_A)]_s\le C\|\Omega\|_{C^2}[u_A]_{1-s}\le C_K\|\Omega\|_{C^2}.
\]

Eventually, we proceed with a Taylor expansion. By Proposition~\ref{cor:quadratic}-(b), $W_\Omega*u_A(x)=b_\Omega(A)-\cB_\Omega(A)x\cdot x$ on $C_A$. Both functions are $C^1$, and 
$\nabla W_\Omega*u_A(x)=-2\cB_\Omega(A)x$ on $C_A$. Let $x\notin C_A$ and let $\hat x\in\partial C_A$ with $|x-\hat x|=\delta$. Then, denoting $\Pi(x)=b_\Omega(A)-\cB_\Omega(A)x\cdot x$, we write
\[
\phi_{\Omega,A}(x)=\big(W_\Omega*u_A(x)-W_\Omega*u_A(\hat x)-\nabla W_\Omega*u_A(\hat x)\cdot(x-\hat x)\big)-\big(\Pi(x)-\Pi(\hat x)-\nabla\Pi(\hat x)\cdot(x-\hat x)\big).
\]
The first bracket equals $\int_0^1\big(\nabla v(x_0+r(x-x_0))-\nabla v(x_0)\big)\cdot(x-\hat x)\ud r$, so it is bounded by $[\nabla v]_s\,\delta^{1+s}\le C_K\|\Omega\|_{C^2}\delta^{1+s}$. The second bracket equals $-\cB_\Omega(A)(x-\hat x)\cdot(x-\hat x)$, and $|\cB_\Omega(A)|\le C_K\|\Omega\|_{L^1}\le C_K\|\Omega\|_{C^2}$ by~\eqref{eq:mK}--\eqref{eq:Bf}.
\QED

\medskip
\noindent{\bf Proof of Theorem~\ref{thm:B}.}
Lemmas~\ref{lem:gap0-lower} and~\ref{lem:gapOmega} give \eqref{below} for $x\notin C_A$,
as soon as $\|\Omega\|_{C^2}\le\epsilon=\min\{1,c_K/(2C_K)\}$.
This proves
Lemma~\ref{prop:EL2}.

By Proposition~\ref{prop:fourier}-(iii), 
possibly reducing $\epsilon$, this also
 implies $\min h\ge\frac12$ and $\frac12\gamma_0\le M_h\le\frac32\gamma_0$. 
For such $\Omega=1-h$, Proposition~\ref{lem:posdef} and Corollary~\ref{cor:min} apply, and 
for a given  $\Lambda\in\Symp$, 
Corollary~\ref{new:cor:Bh} provides a unique $A_\Omega\in\Symp$ such that $\det(A_\Omega)^{1/2}\cB_h(A_\Omega)=m_{N,s}\Lambda$.

By Lemma~\ref{new:lem:matrix}-(c) with $m_-=\frac12$ and $m_+=\frac32$, we have
$c_1\mathbb I\le A_\Omega^{-1}\le c_2\mathbb I$, with $c_1,c_2$ depending only on $N$, $s$ and $\Lambda$, so that
$A_\Omega$ belongs to the compact set $K=\{A\in\Symp,\, c_2^{-1}\mathbb I\le A\le c_1^{-1}\mathbb I\}$.
Shrinking again $\epsilon$ if necessary in order to comply with the conditions of 
Lemma~\ref{prop:EL2} for this $K$, 
we see that 
 the gap $\phi_{h,A_\Omega}$ vanishes on $C_{A_\Omega}$ and is positive outside. As in the proof of Theorem~\ref{thm:C}, $W_h*\varrho_{A_\Omega}+\Lambda x\cdot x-C_0=\det(A_\Omega)^{1/2}m_{N,s}^{-1}\phi_{h,A_\Omega}$ with $C_0=\frac12\cV_h(A_\Omega^{-1})$, so that $\varrho_{A_\Omega}$ satisfies \eqref{EL1}-\eqref{EL2}, and Corollary~\ref{cor:min} concludes. The last assertion follows from Corollary~\ref{new:cor:Bh}-(b).
\QED

\begin{rmk}
\label{rem:s-large}
For $s\le\frac12$, the integrand in~\eqref{eq:gap-slicing} is nonnegative for every direction $\theta$ (Lemma~\ref{prop:slicing-positive}). This fails for $s>\frac12$. Let $x\notin C_A$, so that $d=1-Ax\cdot x<0$, and let $t=t_A(x,\theta)$. In the variable $z=A^{1/2}x$, $d+t^2=1-\Updelta^2$, where $\Updelta$ is the distance from $0$ to the line corresponding to $x+\R\theta$. Hence $d+t^2$ is small and positive for the directions $\theta$ whose lines cross $C_A$ close to its boundary. For these directions, $t^2>-d$ gives $\tau^2=t^2/(d+t^2)>|d|/(d+t^2)$, which is large, so that $G-P<0$ by~\eqref{eq:G-P} and Lemma~\ref{lem:1d}-(d). The integrand in~\eqref{eq:gap-slicing} is therefore negative on an open set of directions. For $h\equiv1$ the gap is nevertheless positive, see Lemma~\ref{lem:gap0-lower}, through compensations between directions, but for a non trivial perturbation $h\ge0$ concentrated on such directions its sign is not clear. 
This is why, for $s>\frac12$, Theorem~\ref{thm:B} requires $h$ to be close to $1$.

This obstruction comes from slicing in physical space. In \cite{FMMRSV} the potential is instead decomposed over the Fourier directions $\omega$, with weights proportional to $M_h(\omega)(A^{-1}\omega\cdot\omega)^{s-\frac N2}$; in our notation each slice is then a one-dimensional problem of the type of Lemma~\ref{lem:1d}, with the exponent $\sigma'=s-\frac{N-1}2$ in place of $s$. Since $\sigma'<\frac12$, the one-dimensional gap has a sign \cite[Eq.~(3.15)]{FMMRSV}, and the second Euler--Lagrange condition holds as soon as $M_h\ge0$. The analytic continuation underlying this argument, through Bessel and hypergeometric functions, requires $\sigma'\ge-2$, that is $N\le5+2s$. 
For $N\ge5+2s$ the one-dimensional weights are no longer integrable; we are led to a finite-part distribution rather than a positive measure, and it may take negative values on some $M_h\ge0$. Section~\ref{sec:algorithms} gives numerical evidence that, for $N>5+2s$, the positivity of $h$ and of $M_h$ is indeed not sufficient.
\end{rmk}

\begin{rmk}[The endpoint $s=1$]\label{rem:s=1}
For $s=1$, $u_A=\mathbf 1_{C_A}$, and extending \eqref{eq:ferrers} by continuity  as $s\to 1$, reduces to the classical formula for the Newtonian potential of a homogeneous ellipsoid \cite{Ferr, Kellogg}: for $N=3$ and $A=\mathrm{diag}(a_1^{-2},a_2^{-2},a_3^{-2})$, $k_{3,1}=\pi$ and
\[
\big(|\cdot|^{-1}*\mathbf 1_{C_A}\big)(x)=\pi a_1a_2a_3\int_0^\infty\Big[1-\sum_{k=1}^3\frac{x_k^2}{a_k^2+\tau}\Big]_+\frac{\ud\tau}{\sqrt{\prod_k(a_k^2+\tau)}} .
\]
For $h\equiv1$, Proposition~\ref{new:thm:convex} holds at $s=1$ for $N\ge3$, and the proof of Theorem~\ref{thm:A} shows that
for $\Lambda=R\,\mathrm{diag}(\lambda_k^{-2})R^\top$
 the minimizer of $\cE_\Lambda$ is $x\mapsto|C_A|^{-1}\mathbf 1_{C_A}(x)$, with $A=RA_\alpha R^\top$,  and $\alpha$  the unique solution of $-\partial_j\cV(\alpha)=\lambda_j^{-2}$ (note that $m_{N,1}=|B|$). This recovers the results of \cite{chiron}. The normalised formulation avoids the degeneracy of $\cB$, which is homogeneous of degree $0$ for $s=1$.

The proof of Proposition~\ref{cor:quadratic} also extends verbatim to $s=1$: the one-dimensional identity reads $\int_{-1}^1|\sigma-\tau|\ud\sigma=1+\tau^2$ for $|\tau|\le1$, and $c_1=1$. One obtains, for every even $h\in L^1(\Sph)$ and every $A\in\Symp$,
\[
\int_{C_A}|x-y|^{2-N}\,h\Big(\frac{x-y}{|x-y|}\Big)\ud y=\frac12\int_{\Sph}h(\theta)(A\theta\cdot\theta)^{-1}\Big(1-Ax\cdot x+2\frac{(Ax\cdot\theta)^2}{A\theta\cdot\theta}\Big)\ud\theta,\qquad x\in C_A .
\]
This is an elementary and explicit counterpart, for the perturbation part, of the quadratic structure on ellipsoids obtained in \cite[Lemma~2.3 and \S4.1.1]{MMRSV} by means of Calder\'on--Zygmund operators.
\end{rmk}

\section{Beyond $s=1$}
\label{sec:large-s}

In this section we go back to the perturbation-less case ($h=1$) in dimension $N\ge3$, and with $s$ satisfying
\begin{equation}\label{eq:range-s}
1<s<\frac N2,\qquad s\le2 .
\end{equation}
Thus $s\in(1,\frac32)$ if $N=3$, $s\in(1,2)$ if $N=4$, and $s\in(1,2]$ if $N\ge5$. Lemma~\ref{lem:stein}, Proposition~\ref{lem:posdef}  (with the regularization step with the heat kernel) and Corollary~\ref{cor:min} only use $0<2s<N$, so they hold in this range, and we still have $\widehat{E_s}(\xi)=\gamma_0|\xi|^{-2s}$ with $\gamma_0=2^{2s}\pi^{N/2}\frac{\Gamma(s)}{\Gamma(\frac N2-s)}>0$. We set
\[
\hat k_{N,s}=\frac{\pi^{N/2}}{\Gamma(\frac N2-s)},\qquad \hat m_{N,s}=\frac{\pi^{N/2}}{\Gamma(\frac N2+2-s)} .
\]
The analysis of the Riesz kernel extends beyond $s=1$, provided the profiles are appropriately renormalised. For $A\in\Symp$ and $0<\sigma<2$, we set 
\begin{equation}\label{eq:v-intro}
x\longmapsto v_{A,\sigma}(x)=\frac{[1-Ax\cdot x]_+^{1-\sigma}}{\Gamma(2-\sigma)},
\end{equation}
which, for $\sigma>1$, is integrable but unbounded near $\partial C_A$,
and  $v_{A,2}$ stands for the measure  defined by 
\begin{equation}\label{eq:v2}
\int_{\R^N}\varphi\ud v_{A,2}=\frac{\det(A)^{-1/2}}2\int_{\Sph}\varphi\big(A^{-1/2}\theta\big)\ud\theta,\qquad\varphi\in C^0(\R^N).
\end{equation}
 The measure $v_{A,2}$ is carried by $\partial C_A$ (formally, $v_{A,2}=\delta_{Ax\cdot x=1}$); by the coarea formula, $\int\varphi\ud v_{A,2}=\int_{\partial C_A}\varphi(x)\,|2Ax|^{-1}\ud\mathcal H^{N-1}(x)$. 
These definitions are reminiscent to \cite[Theorems~1 \& 2]{FrMa} for isotropic cases.
 We 
 adapt \eqref{eq:B} by setting
\begin{equation}\label{eq:Bs-intro}
\hat b_s(A)=\hat k_{N,s}\int_0^\infty\tau^{s-1}w_A(\tau)\ud\tau,\qquad
\cB_s(A)=
\widehat k_{N,s}\int_0^\infty\tau^{s-1}w_A(\tau)\,(A^{-1}+\tau I)^{-1}\ud\tau ,
\end{equation}
(so that $\cB_s(A)=\frac{\cB(A)}{\Gamma(2-s)}$ for $s<1$). 
If $1<s<\frac N2$, the same identities as in \eqref{relVB} hold for $\widehat b_s$ and the diagonal entries of $\cB_s$ 
defined in \eqref{eq:Bs-intro}, with $\widehat m_{N,s}$ in place of $m_{N,s}$
 (since $K_{N,s}=\frac{k_{N,s}}{m_{N,s}}=\frac{\widehat k_{N,s}}{\widehat m_{N,s}}$).
Thus the function $\cV$ and the cone $\mathcal C_s=-\nabla\cV((0,\infty)^N)$ of Proposition~\ref{new:thm:convex}, which is stated for
$0<s<\frac N2$, are the same as before.
Our findings for $s>1$ are collected in the following statement.
\begin{theorem}\label{thm:D}
Let $N\ge3$ and $s\in(1,2]$ with $s<\frac N2$. Let $\Lambda=R\,\mathrm{diag}(\frac{1}{\lambda_1^2},...,\frac{1}{\lambda_N^2})R^\top\in\Symp$ with $R$  an orthogonal matrix.
\begin{enumerate}
\item[(a)] If $(\frac{1}{\lambda_1^2},...,\frac{1}{\lambda_N^2})\in\mathcal C_s$, the energy $\cE_\Lambda$ has a unique minimizer on $\cP(\R^N)$, namely $x\mapsto\varrho_\alpha(R^\top x)$, where $\alpha$ is the unique solution of $-\partial_j\cV(\alpha)=\frac{1}{\lambda_j^2}$ for every $j\in \{1,...,N\}$ and 
$$\varrho_\alpha
=
\Big(\widehat m_{N,s}\prod_{k=1}^N\alpha_k^{1/2}\Big)^{-1}v_{A_\alpha,s},$$
with $v_{A_\alpha,s} $ defined in \eqref{eq:v-intro}-\eqref{eq:v2}. For $s<2$ it has a density which is unbounded near the boundary of the ellipsoid $RC_{A_\alpha}$; for $s=2$ it is carried by $R\,\partial C_{A_\alpha}$. Equivalently, the minimizer is $\varrho_A=\det(A)^{1/2}\widehat m_{N,s}^{-1}v_{A,s}$, where $A=R\mathrm{diag}A_\alpha R^\top$ is the unique solution in $\Symp$ of $\det(A)^{1/2}\cB_s(A)=\widehat m_{N,s}\Lambda$. This equation has a solution if and only if $(\frac{1}{\lambda_1^2},...,\frac{1}{\lambda_N^2})\in\mathcal C_s$, and the set of such $\Lambda$ is an open cone of $\Symp$.
\item[(b)] If $s\le\frac32$, then $\mathcal C_s=(0,\infty)^N$.
\item[(c)] If $s>\frac32$ (which forces $N\ge4$), then $\mathcal C_s\neq(0,\infty)^N$. More precisely, $(\frac{1}{\lambda_1^2},...,\frac{1}{\lambda_N^2})\notin\mathcal C_s$ if and only if $(\frac{1}{\lambda_1^2},...,\frac{1}{\lambda_N^2})=-\nabla\cV(\alpha)+\zeta e_i$ for some $i\in\{1,...,N\}$,  $\zeta\ge0$ and  $\alpha\in[0,\infty)^N$ with $\alpha_{i}=0$ and $\alpha_{k}>0$ for $k\neq i$. In this case, the minimizer of $\cE_\Lambda$ is not of the form $c\,v_{A,s}$ for any $c>0$ and $A\in\Symp$.
\end{enumerate}
\end{theorem}

Item (c) reflects a genuine change of behaviour. For $s>\frac32$, flattening ellipsoids are held
by confinements that stay in the interior of $\Symp$, so that $\mathcal C_s$ is a proper open subcone of
$(0,\infty)^N$; see Section~\ref{sec:algorithms} for
explicit examples. 
After the
change of variables $y=\Lambda^{1/2}x$, the problem becomes a minimization with the confinement
$|y|^2$ and the kernel $|\Lambda^{-1/2}y|^{2s-N}$, which is even and positive, and whose Fourier
transform is a positive multiple of $|\Lambda^{1/2}\xi|^{-2s}$: \cite[Theorem~1.1]{FMMRSV}
applies to such kernels under two restrictions, $s\le\frac32$ and $N-2s\le5$. 
For this family of
kernels, our results are sharp in both directions. On the one hand, the restriction $N-2s\le5$ is
not needed: for $0<s\le\frac32$, $s\ne1$, the minimizer is an ellipsoid for every $\Lambda$ and
in every dimension (Theorem~\ref{thm:A}, Remark~\ref{rem:s-large} and Theorem~\ref{thm:D}-(b)). On the other hand, the restriction $s\le\frac32$
cannot be removed. In the range $\frac32<s\le2$ the minimizer is an ellipsoid if and only if the eigenvalues of
$\Lambda$ lie in $\mathcal C_s$, and for the other confinements no ellipsoid satisfies even the first
Euler--Lagrange condition. This settles the question raised in \cite{FMMRSV}. For general
even kernels with $h>0$ and $M_h>0$, the experiments of Section~\ref{sec:algorithms} suggest
that the restriction $N-2s\le5$ is genuine as well, due to the second Euler--Lagrange condition.
The key ingredients for proving Theorem~\ref{thm:D} are the analog to \eqref{eq:ferrers} -- the Ferrers-type formula for $1<s\le2$ -- and the variational principle of Section~\ref{sec:unperturbed}. Note that the statement does not cover
the concentration cases that occur in dimension $N=3$ and $N=4$ for the isotropic case, see
 \cite[Theorem~1]{FrMa}.

\begin{proposition}\label{prop:ferrers-large}
Assume~\eqref{eq:range-s}. For every $A\in\Symp$ and $x\in\R^N$, we have
\begin{equation}\label{eq:ferrers-large}
E_s*v_{A,s}(x)=\hat k_{N,s}\int_0^\infty\big[1-(A^{-1}+\tau \mathbb I)^{-1}x\cdot x\big]_+\,\tau^{s-1}\,w_A(\tau)\ud\tau.
\end{equation}
Moreover, the following assertions hold:
\begin{enumerate}
\item [(a)] For every $x\in\R^N$,
\[
E_s*v_{A,s}(x)+\cB_s(A)x\cdot x-\hat b_s(A)=\hat k_{N,s}\int_0^\infty\big[(A^{-1}+\tau\mathbb I)^{-1}x\cdot x-1\big]_+\tau^{s-1}w_A(\tau)\ud\tau 
\left\{\begin{array}{l}
=0\text{ on $C_A$},
\\
>0\text{ on $\R^N\setminus C_A$.}
\end{array}\right.
\]
\item [(b)] $A\mapsto \cB_s(A)$ is of class $C^\infty$ on $\Symp$ with values in $\Symp$.
Moreover $\cB_s(A)$ commutes with $A$, $\cB_s(RAR^{\top})=R\,\cB_s(A)R^{\top}$ for every orthogonal matrix $R$.
\end{enumerate}
\end{proposition}

\noindent
For proving and exploiting Proposition~\ref{prop:ferrers-large}, we need a couple of technical lemmas.

\begin{lemma}\label{lem:v}
Let $A\in\Symp$.
\begin{enumerate}
\item[(a)] For $0<\sigma\le2$, the total mass of $v_{A,\sigma}$ is $\hat m_{N,\sigma}\det(A)^{-1/2}$.
\item[(b)] For every $\varphi\in C^0(\R^N)$, $\lim_{\sigma\to 2}\int\varphi\,v_{A,\sigma}\ud x=\int\varphi\ud v_{A,2}$.
\end{enumerate}
\end{lemma}

\noindent{\bf Proof.}
For $\sigma<2$, by changing variables, we obtain
\begin{align*}
\int_{\R^N} v_{A,\sigma}(x)\ud x&=\frac{\det(A)^{-1/2}|\Sph|}{\Gamma(2-\sigma)}\int_0^1(1-r^2)^{1-\sigma}r^{N-1}\ud r\\
&=\det(A)^{-1/2}\,\frac{|\Sph|}2\,\frac{B(\frac N2,2-\sigma)}{\Gamma(2-\sigma)}=\hat m_{N,\sigma}\det(A)^{-1/2}.
\end{align*}
For $\sigma=2$, we simply take $\varphi\equiv1$ in~\eqref{eq:v2}. This proves item (a).

More generally, for $\sigma\in(1,2)$ and $\varphi\in C^0(\R^N)$, we have
\[
\int\varphi(x)\,v_{A,\sigma}(x)\ud x=\det(A)^{-1/2}\int_0^1g(r)K_\sigma(r)\ud r,
\]
where
\[
g(r)=\int_{\Sph}\varphi(A^{-1/2}r\theta)\ud\theta,\qquad K_\sigma(r)=\frac{(1-r^2)^{1-\sigma}r^{N-1}}{\Gamma(2-\sigma)} .
\]
The function $g$ is continuous on $[0,1]$, and $K_\sigma\ge0$ with $\int_0^1K_\sigma(r)\ud r=\frac{\Gamma(N/2)}{2\Gamma(\frac N2+2-\sigma)}\to\frac12$ as $\sigma\to 2$. Since $1-\sigma<0$, the function $r\mapsto (1-r^2)^{1-\sigma}$ is increasing on $[0,1)$; hence, for any $\eta\in(0,1)$, we obtain $0\leq \int_0^{1-\eta}K_\sigma\ud r\le\frac{(1-(1-\eta)^2)^{1-\sigma}}{\Gamma(2-\sigma)}\to0$ as $\sigma\to 2$. Consequently, we deduce that $$\lim_{\sigma\to 2}\int_0^1gK_\sigma(r)\ud r =\frac12g(1),$$ which is  (b).
\QED

\begin{lemma}\label{lem:superharmonic}
Let $1\le s<\frac N2$, and let $\mu$ be a finite positive Borel measure with compact support. Then $u=E_s*\mu:\R^N\to(0,\infty]$ is lower semicontinuous and satisfies $\frac{1}{|B(x,r)|}\int_{B(x,r)}u(y)\ud y\le u(x)$ for all $x\in\R^N$ and $r>0$. Consequently, $u(x)=\lim_{r\to0}\frac{1}{|B(x,r)|}\int_{B(x,r)}u$ for every $x$. In particular, if $u$ coincides a.e.\ with a continuous function $\tilde u$, then $u=\tilde u$ everywhere.
\end{lemma}

\noindent {\bf Proof.}
Note that $N-2s\in(0,N-2]$. For $\epsilon>0$, we introduce  $f_\epsilon(x)=(|x|^2+\epsilon^2)^{s-N/2}$. A direct computation gives the super-harmonic inequality
\[
\Delta f_\epsilon(x)=(N-2s)\,(|x|^2+\epsilon^2)^{-\frac{N-2s}2-2}\big(2(1-s)|x|^2-N\epsilon^2\big)\le0 ,
\]
so $\frac{1}{|B(x,r)|}\int_{B(x,r)}f_\epsilon(y)\ud y\le f_\epsilon(x)$, see \cite[Theorem~2.1]{GT}. As $\epsilon\searrow0$, $f_\epsilon$ increases to $E_s$, and monotone convergence gives $\frac{1}{|B(x,r)|}\int_{B(x,r)}E_s(y)\ud y\le E_s(x)$. 
We deduce that
\[\begin{array}{lll}
\ds\frac{1}{|B(x,r)|}\int_{B(x,r)}u(y)\ud y&=&\ds
\frac{1}{|B(x,r)|}\int_{B(x,r)}\int_{\R^N} E_s(y-z)\ud\mu(z) \ud y
\\[.4cm]&=&\ds\int_{\R^N} \left(\frac{1}{|B(x,r)|}\int_{B(x,r)}E_s(y-z)\ud y\right)\ud\mu(z) 
\\[.4cm]&\leq &\ds\int_{\R^N} E_s(x-z)\ud\mu(z) =u(x).\end{array}\]
Lower semicontinuity of $u$ follows from Fatou's lemma, since $E_s$ is continuous with values in $(0,\infty]$. It implies $\liminf_{r\to0}\frac{1}{|B(x,r)|}\int_{B(x,r)}u(y)\ud y\ge u(x)$; consequently we derive the equality $u(x)=\lim_{r\to0}\frac{1}{|B(x,r)|}\int_{B(x,r)}u(y)\ud y$ for every $x\in \R^N$. If $u=\tilde u$ a.e.\ with $\tilde u$ continuous, then $\frac{1}{|B(x,r)|}\int_{B(x,r)}u(y)\ud y=\frac{1}{|B(x,r)|}\int_{B(x,r)}\tilde u(y)\ud y$ and both tend to $ \tilde u(x)$ as $r\to 0$.
\QED

\noindent{\bf Proof of Proposition~\ref{prop:ferrers-large}.}
The proof  of (a)-(b) follows from \eqref{eq:ferrers-large} exactly as Proposition~\ref{cor:ferrers} follows from \eqref{eq:ferrers}.  
We turn to the proof of \eqref{eq:ferrers-large}.
Let $\mathcal I(s,x)$ stand for 
the integral in the right hand side of \eqref{eq:ferrers-large}; for $s$ fixed in the range of \eqref{eq:range-s}, 
$x\mapsto \mathcal I(s,x)$ 
defines a  continuous function on $\R^N$, by dominated convergence: the integrand depends continuously on $x$ and is bounded by $\tau^{s-1}w_A(\tau)$, which is integrable because $s<\frac N2$.
Observe also that, since $0\leq [1-A^{-1}+\tau\mathbb I)^{-1}x\cdot x]_+\leq 1$, \eqref{eq:ferrers-large}
 implies the bound $0<E_s*v_{A,s}\le\hat b_s(A)$ on $\R^N$.

-- Let  $s<2$ and $x\notin\partial C_A$. We denote $\delta=\dist(x,\partial C_A)>0$.
Let us set 
\[
\mathcal L(s,x)=\frac1{\Gamma(2-s)}\int_{C_A}|x-y|^{2s-N}(1-Ay\cdot y)^{1-s}\ud y .
\]
By Proposition~\ref{cor:ferrers}, $\mathcal L(s,x)=\mathcal I(s,x)$.
We now consider these quantities for $s\in \mathbb C$.
In $\{s\in \mathbb C,\, 0<\mathrm{Re}( s)<\frac N2\}$, the function $s\mapsto \mathcal I(s,x)$  is holomorphic, since $|\tau^{s-1}|=\tau^{\mathrm{Re}( s)-1}$ and $s\mapsto \frac1{\Gamma(N/2-s)}$ is entire. 
Let $S=\{s\in \mathbb C,\, 0<\mathrm{Re}( s)<\min\{2,\frac N2\}\}$.
On $C_A\cap B(x,\delta/2)$ -- which is empty if $x\notin C_A$ --  the factor $1-Ay\cdot y$ is bounded below by a positive constant, while $|x-y|^{2s-N}$ is integrable locally uniformly for $\mathrm{Re}( s)>0$. 
On $C_A\setminus B(x,\delta/2)$, the factor $|x-y|^{2s-N}$ is bounded locally uniformly in $s$, and $|(1-Ay\cdot y)^{1-s}|\le(1-Ay\cdot y)^{1-a}$ for $0<\mathrm{Re}( s)\leq  a<2$, which is integrable. Hence $s\mapsto \mathcal L(s,x)$ is holomorphic in $S$. 
We conclude that equality $\mathcal L(s,x)=\mathcal I(s,x)$ holds on $S\cap\R$.

-- Let $s=2$ (and thus $N\ge5$) and $x\notin\partial C_A$. Applying the previous step with $s$ replaced by $\sigma\in(1,2)$, $E_\sigma*v_{A,\sigma}(x)$ equals $\mathcal I(\sigma,x)$. As $\sigma\to2$, it tends to $ \mathcal I(2,x)$ by dominated convergence, since $\tau^{\sigma-1}\le1+\tau$ and $(1+\tau)w_A(\tau)$ is integrable for $N\ge5$. For the left-hand side, let $\chi\in C_c^\infty(B(x,\delta/2))$ with $0\le\chi\le1$ and $\chi=1$ near $x$, and split
\[
E_\sigma*v_{A,\sigma}(x)=\int_{\R^N} \chi(y)E_\sigma(x-y)v_{A,\sigma}(y)\ud y+\int_{\R^N} 
(1-\chi(y))\,E_\sigma(x-y)\,v_{A,\sigma}(y)\ud y.
\]
The first integral vanishes if $x\notin C_A$. If $x$ lies in the interior of $C_A$, then $0\leq v_{A,\sigma}(x)\le \frac{C}{\Gamma(2-\sigma)}\to0$ as $\sigma\to 2$, uniformly on $\mathrm{supp}(\chi)$, so the first integral tends to $0$. The functions $y\mapsto (1-\chi(y))\,E_\sigma(x-y)\,v_{A,\sigma}(y)$ are continuous and converge to $(1-\chi(y))\,E_2(x-y)\,v_{A,2}(y)$ uniformly on $C_A$. By Lemma~\ref{lem:v}, the second integral thus tends to $\int\phi_2\ud v_{A,2}(y)\ud y$. Since $v_{A,2}$ is carried by $\partial C_A$, which does not meet $\mathrm{supp}(\chi)$, this limit equals $E_2*v_{A,2}(x)$.

-- Let $x\in\partial C_A$. We have obtained  $E_s*v_{A,s}(x)=\mathcal I(s,x)$ on $\R^N\setminus\partial C_A$, hence a.e. Since $s\ge1$ and $x\mapsto \mathcal I(s,x)$ is continuous, Lemma~\ref{lem:superharmonic} gives $E_s*v_{A,s}(x)=\mathcal I(s,x)$ everywhere.
\QED

\noindent{\bf Proof of Theorem~\ref{thm:D}.}
Let $1<s\le2$, $s<\frac N2$. 
By Proposition~\ref{prop:ferrers-large}-(a), together with the adapted version of \eqref{relVB} 
(with $\widehat m_{N,s}$ in place of $m_{N,s}$) and Lemma~\ref{lem:v}-(a), 
for $\alpha\in(0,\infty)^N$
the probability measure $\varrho_\alpha=(\widehat m_{N,s}\prod_k\alpha_k^{1/2})^{-1}v_{A_\alpha,s}$ satisfies \eqref{EstarRho}, with equality on $C_{A_\alpha}$.
It is supported by $C_{A_\alpha}$ if $s<2$ and by $\partial C_{A_\alpha}$ if $s=2$.
Moreover,  $E_s*\varrho_\alpha$ is bounded and continuous.

 If $(\lambda_1^{-2},...,\lambda_N^{-2})\in\mathcal C_s$,
Proposition~\ref{new:thm:convex}-(ii) gives $\alpha\in(0,\infty)^N$ satisfying
$-\nabla\cV(\alpha)=(\lambda_1^{-2},...,\lambda_N^{-2})$, and the proof of Theorem~\ref{thm:A} applies
verbatim, with $\cB_s$, $\widehat m_{N,s}$ and Proposition~\ref{prop:ferrers-large} in place of $\cB$,
$m_{N,s}$ and Proposition~\ref{cor:ferrers} (for $s=2$, $\partial C_A$ still determines $A$).

 Conversely, let $A\in\Symp$ solve $\det(A)^{1/2}\cB_s(A)=\widehat m_{N,s}\Lambda$, and diagonalize $A=QA_{\alpha'}Q^\top$, with $Q$ an orthogonal matrix and $\alpha'_k>0$ the inverses of the eigenvalues of $A$. The
analog of \eqref{relVB} and Proposition~\ref{prop:ferrers-large}-(b) give
$\Lambda=Q\,\mathrm{diag}\big(-\nabla\cV(\alpha')\big)Q^\top$, so that 
the entries of $-\nabla\cV(\alpha')$
are the eigenvalues of $\Lambda$, or, in other words, 
$(\lambda_1^{-2},...,\lambda_N^{-2})$ is
a permutation of $-\nabla\cV(\alpha')\in\mathcal C_s$, hence it lies in $\mathcal C_s$. Finally, the set of admissible
$\Lambda$ is an open cone, since $\mathcal C_s$ is an open cone invariant under permutations and the eigenvalues
depend continuously on $\Lambda$.

Item (b) corresponds to  Proposition~\ref{new:thm:convex}-(iii).
We can make more precise what happens when  $s\in(\frac32,2]$, $s<\frac N2$: we are going to show that the following assertions are equivalent:
\begin{enumerate}
\item[(i)] $(\frac1{\lambda_1^2},...,\frac1{\lambda_N^2})\notin\mathcal C_s$;
\item[(ii)] the minimizer of $j$ on $[0,\infty)^N$ has a vanishing coordinate;
\item[(iii)] $(\frac1{\lambda_1^2},...,\frac1{\lambda_N^2})=-\nabla\cV(\alpha)+\zeta e_i$ for some $i\in \{1,...,N\}$, $\zeta\ge0$ and  $\alpha\in [0,\infty)^N$ with $\alpha_{i}=0$ and $\alpha_{k}>0$ for $k\neq i$.
\end{enumerate}
Indeed, by Proposition~\ref{new:thm:convex}, we already know that (i) and (ii) are equivalent.

If $\alpha_{i}=0$ and $\alpha_{k}>0$ for $k\neq i$, the integrand of $\partial_i\cV(\alpha)$ behaves near $\tau=0$ like $\tau^{s-\frac52}$ while $\partial_k\cV(\alpha)$, for $k\neq i$,  behaves like $\tau^{s-\frac32}$, and they are both integrable since $s>\frac32$. Similarly, $j(\alpha)<\infty$.
 In terms of ellipsoids, this corresponds to  an ellipsoid collapsed onto the hyperplane $\{x_i=0\}$ (in (iii), according to  an eigenbasis of $\Lambda$).  

Assume 
(ii). Let $\alpha$ be the minimizer and $\mathcal I=\{k\in \{1,...,N\},\ \alpha_k=0\}\neq\emptyset$. The proof of Proposition~\ref{new:thm:convex}-(iii) shows that $\#\mathcal I\ge2$ is impossible, since $s\le2\le1+\frac{\#\mathcal I}2$; hence $\mathcal I=\{i\}$. By dominated convergence, the partial derivatives of $\cV$ are continuous up to $\alpha$, which is an interior point in the directions $e_k$, $k\neq i$, and a boundary point in the direction $e_i$. Minimality thus gives $\frac1{\lambda_k^2}+\partial_k\cV(\alpha)=0$ for $k\neq i$ and $\zeta=\frac1{\lambda_i^2}+\partial_i\cV(\alpha)\ge0$, that is (iii).

Next, assume that (iii) holds.
 The convexity of $j$ along the segment $[\alpha,\alpha']$
for $\alpha'\in [0,\infty)^N$ such that $j(\alpha')<\infty$,
 gives
\[
j(\alpha')\ge j(\alpha)+\big(\nabla\cV(\alpha)+(\lambda^{-2}_1,...,\lambda^{-2}_N)\big)\cdot(\alpha'-\alpha)=j(\alpha)+\zeta\,\alpha_i'\ge j(\alpha).
\]
Hence $\alpha$, which  has a  vanishing coordinate, is the minimizer of $j$, which proves (ii).

Moreover, the confinement $\Lambda_\alpha=-\nabla\cV(\alpha)$, which lies in $(0,\infty)^N$,
is still of the form (iii), with the same $\alpha$ and with $\zeta=0$. This implies (i) applied to $\Lambda_\alpha$
that is   $\Lambda_\alpha=-\nabla\cV(\alpha)\notin\mathcal C_s$.
For $\epsilon>0$, $\alpha+\epsilon e_i\in(0,\infty)^N$ is
the minimizer of $\alpha\mapsto\cV(\alpha)+\Lambda^\epsilon\cdot\alpha$, where
$\Lambda^\epsilon=-\nabla\cV(\alpha+\epsilon e_i)$, since it is a critical point of this convex
function. Hence $\Lambda^\epsilon\in\mathcal C_s$. As $\epsilon\searrow0$,  $\Lambda^\epsilon\to-\nabla\cV(\alpha)$
by monotone convergence.  Therefore $-\nabla\cV(\alpha)$ belongs to
the boundary of $\mathcal C_s$, and $\mathcal C_s\neq(0,\infty)^N$.
\\

We can now end the proof of Theorem~\ref{thm:D}-(c), when $s>\frac 32$.
Suppose that the minimizer of $\cE_\Lambda$ is $\mu=c\,v_{A,s}$ for some $c>0$ and $A\in\Symp$. In fact, since $\mu$ is a probability measure, 
Lemma~\ref{lem:v}-(a) imposes
$c=\det(A)^{1/2}\widehat m_{N,s}^{-1}$ (that is $\mu=\varrho_A$).
Set $\Lambda_A=\det(A)^{1/2}\widehat m_{N,s}^{-1}\cB_s(A)$ and $C_A'=\det(A)^{1/2}\widehat m_{N,s}^{-1}\widehat b_s(A)$. Multiplying the identity of Proposition~\ref{prop:ferrers-large}-(a) by $\det(A)^{1/2}\widehat m_{N,s}^{-1}$, we get
\[
E_s*\mu(x)+\Lambda x\cdot x-C_A'=\psi(x)+(\Lambda-\Lambda_A)x\cdot x\qquad\text{on }\R^N,
\]
where
\[
\psi(x)=\frac{\det(A)^{1/2}}{\widehat m_{N,s}}\,\widehat k_{N,s}\int_0^\infty\big[(A^{-1}+\tau I)^{-1}x\cdot x-1\big]_+\tau^{s-1}w_A(\tau)\ud\tau\ \ge0
\]
vanishes on $C_A$, and $E_s*\mu$ is continuous.
\begin{itemize}
\item If $s<2$, $\mu$ has a positive density on the interior of $C_A$, so that \eqref{EL1} and the continuity of $E_s*\mu$ show that $x\mapsto E_s*\mu(x)+\Lambda x\cdot x$ is constant on $C_A$. Hence $(\Lambda-\Lambda_A)x\cdot x$ is constant on an open set, which imposes $\Lambda=\Lambda_A$.
\item If $s=2$, $\mathrm{supp}(\mu)=\partial C_A$, and $\mu$ charges every relatively open subset of $\partial C_A$, so that \eqref{EL1} gives $(\Lambda-\Lambda_A)x\cdot x=c_*$ on $\partial C_A$ for some $c_*\in\R$. The quadratic form $x\mapsto (\Lambda-\Lambda_A-c_*A)x\cdot x$ then vanishes on $\partial C_A$, hence on $\R^N$ by homogeneity, so that $\Lambda-\Lambda_A=c_*A$. Now, the constant of \eqref{EL1} reads $C_0=C_A'+c_*$, and \eqref{EL2} becomes $\psi(x)+c_*(Ax\cdot x-1)\ge0$ on $\R^N$. At $x=0$, where $\psi$ vanishes, this gives $c_*\le0$. Next, let $z\in\partial C_A$ and $x=(1+t)z$, $t>0$. Since $(A^{-1}+\tau I\mathbb )^{-1}=A(\mathbb I+\tau A)^{-1}\le(1+\tau\lambda_{\min}(A))^{-1}A$, the bracket in 
the integral that defines $\psi((1+t)z)$ is at most $A1+t)z \cdot 1+t)z-1=2t+t^2$, and it vanishes for $\tau\ge \frac{2t+t^2}{\lambda_{\min}(A)}$. As $0<w_A\le1$, we get $\psi((1+t)z)\le C(2t+t^2)^{s+1}$, which is negligible compared to $t$ as $t\to 0$.
Therefore, letting $t\to 0$ from $ 
\frac{\psi((1+t)z)+c_*(2t+t^2)}{t}\ge0$ 
 gives $c_*\ge0$. We conclude that  $c_*=0$ and $\Lambda=\Lambda_A$.
\end{itemize}
In both cases $\Lambda=\Lambda_A$, that is, $A$ solves $\det(A)^{1/2}\cB_s(A)=\widehat m_{N,s}\Lambda$. By (a),
this equation has a solution only if $(\lambda_1^{-2},...,\lambda_N^{-2})\in\mathcal C_s$, which contradicts the
assumption of (c).
\QED

\begin{rmk}\label{rem:s>2}
For $s>2$ the renormalised family no longer consists of positive measures. Indeed, $\sigma\mapsto\frac{[1-Ax\cdot x]_+^{1-\sigma}}{\Gamma(2-\sigma)}$ extends to an entire family of distributions, but for $\sigma>2$ these distributions involve finite parts, or derivatives of $\delta(1-Ax\cdot x)$ when $\sigma$ is an integer; see \cite[Ch.~I, \S3]{GS}. The argument above therefore stops at $s=2$.
Nevertheless, the surface measures $v_{A,2}$ remain natural candidates, 
according to what is already known 
in the radial case $\Lambda=\mathbb I$: the minimizer is a Barenblatt-type profile on a ball for $0<s<2$ \cite{CarrilloShu}, and the uniform measure on a sphere for $2\le s<\frac N2$ \cite{CSW,FrMa}. 
\end{rmk}

\section{Computing the ellipsoid: algorithms and numerical illustrations}\label{sec:algorithms}

\subsection{Numerical methods}

 Theorems~\ref{thm:A}--\ref{thm:D} characterize the minimizer through the minimization of convex functions: for the perturbation-free cases the unknown is the vector $\alpha\in[0,\infty)^N$ of the squared semi-axes of the support, and for a perturbed kernel  the unknown is a symmetric matrix, thus $\frac{N(N+1)}2$ variables need to be determined.
Both functions are smooth and strictly convex, their gradients and Hessians are explicit integrals, and the problems can be treated by using the  Newton method. 

For the perturbation-free problem the  numerical strategy has three steps: first, compute the spectral decomposition of $\Lambda=R\mathrm{diag}(1/\lambda_1^{2},...,1/\lambda_N^{2})R^\top$, with $R$ an orthogonal matrix, by a standard symmetric eigensolver, which can be made at  cost $\mathscr O(N^3)$ \cite{LAPACK}. 
Second, compute the minimizer $\alpha$ of $j$. Third, return $A=R\,\mathrm{diag}(\alpha_1^{-1},...,\alpha_N^{-1})R^\top$; the minimizer of $\cE_\Lambda$ is the normalised profile $\varrho_A$. For $s\le\frac32$ the minimizer $\alpha$ lies in $(0,\infty)^N$, as stated in Proposition~\ref{new:thm:convex}; for $\frac32<s\le2$ this holds if and only if $(1/\lambda_1^{-2},...,1/\lambda_N^{-2})\in\mathcal C_s$, and we shall explain how to decide it.

\medskip\noindent{\it Quadrature.} 
We need to evaluate integrals of the form 
 $\int_0^\infty\tau^{s-1}\prod_{k=1}^N(\tau+\alpha_k)^{-1/2}g(\tau)\ud\tau$, with $g(\tau)=1$, $(\tau+\alpha_j)^{-1}$ or $(\tau+\alpha_j)^{-1}(\tau+\alpha_k)^{-1}$. 
 It is convenient to work with the change of variable $\tau=e^u$:
  the integrand becomes $e^{su}\prod_{k=1}^N(e^u+\alpha_k)^{-1/2}g(e^u)$, which 
  is analytic in the strip $\{u\in \mathbb C,\, |\mathrm{Im}\,u|<\pi\}$ and decays like $e^{su}$ as $u\to-\infty$ and like $e^{(s-\frac N2-m)u}$ as $u\to+\infty$, where $m\in\{0,1,2\}$ is the number of factors in $g$, so the trapezoidal rule with step $\delta u$ converges geometrically in $\frac{1}{\delta u}$ \cite{TrefethenWeideman}. The quantities $\alpha_j$ may range over many orders of magnitude, but in the variable $u$ each factor $\frac{(1+e^{u-\log(\alpha_k)})^{-1/2}}{\sqrt{\alpha_k}}$ of the integrand is, up to a constant factor, a translate of a fixed function, which varies on a region of width of order one around $u=\log\alpha_k$. A uniform grid in $u$ thus resolves all scales at once. We truncate at $u_0=\log\min_k\alpha_k-\log N-14$ and $u_1=\log\max_k\alpha_k+\log N+14$.
Outside $[u_0,u_1]$, we replace 
$\prod_{k=1}^N(\tau+\alpha_k)^{-1/2} g(\tau)$ by its two-term expansion  
$\prod_{k=1}^N(\alpha_k)^{-1/2}g(0)(1+c_0\tau)$ at $\tau=0$, and 
 $\tau^{-\frac N2-m}\big(1+c_1\tau^{-1})$ at  $\tau=\infty$,
with explicit $c_0$, $c_1$. The outer contributions are  thus replaced by  geometric series, which are summed exactly. The relative size of the neglected terms is $\mathscr O(e^{-28})$.  In $[u_0,u_1]$
 the number of nodes is $n_q\simeq\big(\log(\max_k\alpha_k/\min_k\alpha_k)+2\log N+28\big)/\delta u$. We evaluate $\prod_{k=1}^N(\tau+\alpha_k)^{-1/2}$ as $\exp\big(-\frac12\sum_{k=1}^N\log(\tau+\alpha_k)\big)$; this is a product of $N$ factors, its size in the strip of analyticity grows with $N$, so that a smaller step is needed for large $N$ (Table~\ref{new:tab:quad}): $\delta u=\frac14$ gives a relative error below $3\cdot10^{-14}$ up to $N=10^4$.

\medskip\noindent{\it Newton's method.} The quadrature gives
\[
D^2j(\alpha)=D^2\cV(\alpha)=\frac{K_{N,s}}2\big(UU^\top+2D\big),\qquad U_{jq}=\frac{\big(\delta u\,e^{su_q}
\prod_{k=1}^N(e^{u_q}+\alpha_k)^{-1/2}
\big)^{1/2}}{e^{u_q}+\alpha_j},
\]
where 
$K_{N,s}=(\frac N2-s)(\frac N2+1-s)$ and 
$D=\mathrm{diag}(UU^\top)$.
For the nodes outside $[u_0,u_1]$ we keep only
the leading terms of the expansions, so that each side contributes a rank-one matrix, that is, one more column of $U$.
That the Newton matrix $UU^\top+2D$ appears as a diagonal matrix, $2D$, whose entries
$2\sum_q U_{jq}^2$ are positive, plus a positive semi-definite matrix of low rank (at most $n_q+2$) makes the method cheap even for large $N$. 
By the Sherman--Morrison--Woodbury formula  \cite{Hager},
\[
(2D+UU^\top)^{-1}=(2D)^{-1}-(2D)^{-1}U\big(\mathbb I+U^\top(2D)^{-1}U\big)^{-1}U^\top(2D)^{-1},
\]
where the inner matrix is symmetric positive definite, of size $n_q+2$. 
 We do not
 form the $N\times N$ matrix $D^2j(\alpha)$, which would require $\mathscr O(N^2)$ memory and
$\mathscr O(N^2n_q)$ operations: we only store $U$ and $D$, and compute the Newton direction from this formula,
with $\mathscr O(Nn_q^2+n_q^3)$ operations and $\mathscr O(Nn_q)$ memory. Since $n_q$ depends on $N$ only
through $\log N$ (and on the spread of the $\alpha_k$), the cost of a Newton step is essentially linear in $N$.
We use the damped Newton method
in which the Newton step
 $d_k=-D^2j(\alpha_k)^{-1}\nabla j(\alpha_k)$  is replaced by $t_kd_k$
 with $t_k\in(0,1]$ 
  obtained by halving $t=\min\big\{1,\ 0.99\min_{i,\,d_{k,i}<0}\frac{\alpha^k_i}{|d_{k,i}|}\big\}$ -- which keeps the iterate in $(0,\infty)^N$ -- until, say,   $j(\alpha_k+t_kd_k)\le j(\alpha_k)+10^{-4}t_k\,\nabla j(\alpha_k)\cdot d_k$
  Near the minimizer the full step $t_k=1$ is accepted, and the convergence is quadratic. 
   The standard Newton's method, with $t_k=1$ throughout, has the same local behaviour but no global guarantee  \cite[Section~9.5]{BoydVandenberghe}. In all our tests the method converged from every starting point.
  As initial guess we take the first-order approximation 
\begin{equation}\label{new:eq:guess}
\alpha^{(0)}_k=t_0\big(\lambda_k^2\overline\Lambda\big)^p,\qquad \overline\Lambda=\Big(\prod_{k=1}^N\ds\frac{1}{\lambda_k^2}\Big)^{1/N},\qquad t_0=\Big(\frac{K_{N,s}B(s,q)}{\overline\Lambda}\Big)^{1/q},
\end{equation}
with $q=\frac N2+1-s$ and $p=\frac{N+2}{N+2-2s}$. This guess is exact for isotropic confinements, since $-\partial_j\cV(t\mathbf 1)=K_{N,s}B(s,q)\,t^{-q}$, with $\mathbf 1=(1,...,1)$.

\medskip\noindent{\it Gradient methods.} Since we are dealing with a convex minimization problem, where the evaluation of  $\nabla j$ costs only $\mathscr O(Nn_q)$ operations, gradient methods are a natural alternative. However, their speed is governed by the condition number of $D^2j$, which grows like the square of the spread of the $\alpha_k$. A diagonal (Jacobi) scaling 
can reduce it
to about
$\frac{N+2}2$. Indeed, $D^2\cV(t\mathbf 1)$ is a multiple of $\mathbf 1\otimes\mathbf 1+2\mathbb I$ (see the proof of \eqref{new:eq:shape}), whose eigenvalues are $N+2$ on $\mathbf 1$ and $2$ on $\mathbf 1^\perp$.
The stiff direction $\mathbf 1$ corresponds to the dilations of the ellipsoid. In our tests, Newton's method has always been more efficient, in terms of cost for a given accuracy.

\medskip
The quadrature was checked against the closed forms available for isotropic $\alpha$, against the spherical formula of Remark~\ref{new:rem:sphere} for $N=3$, and against adaptive quadrature for $N=4$: with $\delta u=\frac14$, the relative errors were below $3\cdot10^{-11}$.  Table~\ref{new:tab:quad} evaluates the influence of $\delta u$.
In Tables~\ref{new:tab:newton} and~\ref{new:tab:cond} the test problems are manufactured: $\alpha^*$ has independent entries with $\log\alpha^*_k$ uniformly distributed in $[-\sigma,\sigma]$, and $\frac1{\lambda_k^2}=-\partial_k\cV(\alpha^*)$. In Table~\ref{new:tab:newton}, $\Lambda$ is computed with the finer step $\delta u=0.05$ and the solver uses $\delta u=\frac14$, so that the error $\max_k|\alpha_k/\alpha^*_k-1|$ includes the quadrature error of the solver. From the initial guess \eqref{new:eq:guess}, Newton's method needs 3 to 9 iterations, for every $s$, from $N=4$ to $N=10^4$, and reaches a relative error below $5\cdot10^{-13}$. From an isotropic start it still converges, after a damped phase whose length grows with $N$ and with the spread of the $\alpha^*_k$. For large $N$ the diagonalization of $\Lambda$ dominates the cost. Table~\ref{new:tab:cond} confirms the relevance of Newton's method.

\begin{table}[ht]
\centering\small
\caption{Relative error $\max_j|\partial_j\cV^{(\delta u)}(\alpha)/\partial_j\cV^{(0.05)}(\alpha)-1|$ of the trapezoidal rule with step $\delta u$ in the variable $u=\log\tau$, for random $\alpha$ with $\log\alpha_k$ uniformly distributed in $[-3,3]$. With $\delta u=\frac14$ the error is at most $2.2\cdot10^{-14}$ in all cases. Last column: number $n_q$ of nodes in $[u_0,u_1]$, for $\delta u=\frac12$ and $\delta u=\frac14$.}\label{new:tab:quad}
\setlength{\tabcolsep}{4pt}
\begin{tabular}{r|cc|cc|cc|cc|c}
 & \multicolumn{2}{c|}{$s=0.3$} & \multicolumn{2}{c|}{$s=0.75$} & \multicolumn{2}{c|}{$s=1.25$} & \multicolumn{2}{c|}{$s=1.75$} & \\
$N$ & $\delta u=0.5$ & $0.35$ & $0.5$ & $0.35$ & $0.5$ & $0.35$ & $0.5$ & $0.35$ & $n_q$\\ \hline
6 & $4\cdot10^{-16}$ & $4\cdot10^{-16}$ & $2\cdot10^{-15}$ & $2\cdot10^{-16}$ & $3\cdot10^{-15}$ & $<10^{-16}$ & $5\cdot10^{-15}$ & $2\cdot10^{-16}$ & 72--143\\
100 & $1\cdot10^{-11}$ & $7\cdot10^{-16}$ & $1\cdot10^{-10}$ & $4\cdot10^{-16}$ & $4\cdot10^{-10}$ & $9\cdot10^{-16}$ & $2\cdot10^{-9}$ & $3\cdot10^{-15}$ & 88--174\\
1000 & $1\cdot10^{-9}$ & $1\cdot10^{-13}$ & $3\cdot10^{-9}$ & $3\cdot10^{-13}$ & $4\cdot10^{-8}$ & $8\cdot10^{-12}$ & $2\cdot10^{-7}$ & $4\cdot10^{-11}$ & 97--193\\
$10^4$ & $3\cdot10^{-9}$ & $5\cdot10^{-13}$ & $1\cdot10^{-8}$ & $3\cdot10^{-12}$ & $6\cdot10^{-9}$ & $2\cdot10^{-12}$ & $2\cdot10^{-7}$ & $7\cdot10^{-11}$ & 106--211
\end{tabular}
\end{table}

\begin{table}[ht]
\centering\small
\caption{Damped Newton method for $j$ ($\delta u=\frac14$, stopping when $\max_k|1+\partial_k\cV(\alpha)/\Lambda_k|<10^{-12}$). Columns: number $n_q$ of quadrature nodes; error $\max_k|\alpha^{(0)}_k/\alpha^*_k-1|$ of the initial guess \eqref{new:eq:guess} (maximum over $s$); numbers of iterations from $\alpha^{(0)}$ for $s\in\{0.3,\ 0.75,\ 1.25,\ 1.75\}$; numbers of iterations from the isotropic start $t_0\mathbf 1$ (range over the four values of $s$); final error $\max_k|\alpha_k/\alpha^*_k-1|$ (maximum over the eight runs); time in seconds of the slowest run from $\alpha^{(0)}$ (Python and NumPy on a two-core machine, on which the eigendecomposition of a dense symmetric matrix took $0.13$\,s for $N=1000$ and $2.6$\,s for $N=3000$).}\label{new:tab:newton}
\setlength{\tabcolsep}{4pt}
\begin{tabular}{rr|r|c|cccc|c|c|c}
 & & & error of & \multicolumn{4}{c|}{iterations from $\alpha^{(0)}$} & iterations & final & \\
$N$ & $\sigma$ & $n_q$ & $\alpha^{(0)}$ & $s=0.3$ & $0.75$ & $1.25$ & $1.75$ & from $t_0\mathbf 1$ & error & time\\ \hline
4 & 1 & 130 & $1\cdot10^{-1}$ & 3 & 4 & 4 & 4 & 6--7 & $1\cdot10^{-13}$ & 0.005\\
4 & 4 & 152 & $8\cdot10^{0}$ & 5 & 7 & 9 & 7 & 9--12 & $2\cdot10^{-14}$ & 0.008\\
100 & 1 & 158 & $2\cdot10^{-2}$ & 3 & 4 & 4 & 4 & 9--10 & $4\cdot10^{-13}$ & 0.006\\
100 & 4 & 182 & $2\cdot10^{-1}$ & 5 & 6 & 7 & 7 & 23 & $3\cdot10^{-14}$ & 0.012\\
1000 & 1 & 177 & $2\cdot10^{-3}$ & 3 & 4 & 4 & 4 & 17 & $9\cdot10^{-15}$ & 0.020\\
1000 & 4 & 201 & $2\cdot10^{-2}$ & 5 & 5 & 5 & 5 & 49--50 & $3\cdot10^{-13}$ & 0.030\\
$10^4$ & 1 & 195 & $2\cdot10^{-4}$ & 3 & 4 & 4 & 4 & 37 & $6\cdot10^{-15}$ & 0.23\\
$10^4$ & 4 & 219 & $2\cdot10^{-3}$ & 5 & 5 & 5 & 5 & 137--138 & $6\cdot10^{-14}$ & 0.41
\end{tabular}
\end{table}

\begin{table}[ht]
\centering\small
\caption{Condition number $\kappa$ of $D^2j$ at the solution and $\kappa_J$ of its Jacobi scaling $\mathrm{diag}(D^2j)^{-1/2}D^2j\,\mathrm{diag}(D^2j)^{-1/2}$, for $s=0.75$, and numbers of iterations from $\alpha^{(0)}$ to reach $\max_k|1+\partial_k\cV(\alpha)/\Lambda_k|<10^{-7}$, for Newton's method and for the gradient method without and with Jacobi scaling, both with exact line search ($\delta u=\frac14$; ``$>3000$'' means that the tolerance was not reached in $3000$ iterations).}\label{new:tab:cond}
\setlength{\tabcolsep}{4pt}
\begin{tabular}{rr|cc|ccc|ccc}
 & & & & \multicolumn{3}{c|}{$s=0.75$} & \multicolumn{3}{c}{$s=1.75$}\\
$N$ & $\sigma$ & $\kappa$ & $\kappa_J$ & Newton & gradient & Jacobi & Newton & gradient & Jacobi\\ \hline
4 & 1 & $1.1\cdot10^{1}$ & 3.0 & 3 & 53 & 7 & 3 & 29 & 7\\
4 & 4 & $3.8\cdot10^{5}$ & 2.9 & 6 & $>3000$ & 24 & 8 & $>3000$ & 18\\
100 & 1 & $7.6\cdot10^{2}$ & 51.0 & 3 & $>3000$ & 7 & 4 & $>3000$ & 7\\
100 & 4 & $2.2\cdot10^{7}$ & 51.0 & 5 & $>3000$ & 299 & 5 & $>3000$ & 19\\
1000 & 1 & $6.8\cdot10^{3}$ & 501.0 & 3 & $>3000$ & 5 & 4 & $>3000$ & 5\\
1000 & 4 & $2.7\cdot10^{8}$ & 501.0 & 4 & $>3000$ & 68 & 5 & $>3000$ & 157
\end{tabular}
\end{table}

\subsection{Shape of the minimizers}\label{new:sec:num-shape}

How does the shape of the support compare with that of the level sets of the confinement $\Lambda x\cdot x$? For $\Lambda=\mathrm{diag}(\lambda_1^{-2},...,\lambda_N^{-2})$, these level sets have semi-axes proportional to $\lambda_j$, while the support of the minimizer has semi-axes $a_j=\alpha_j^{1/2}$. Near the isotropic case the comparison can be made explicit. Let $0<s<\frac N2$, $s\le2$.
Let $\Lambda=\mathrm{diag}(\lambda_1^{-2},...,\lambda_N^{-2})$ with $\lambda_j=\lambda_0e^{\delta_j}$, and let $a_1,...,a_N$ be the semi-axes of the support of the minimizer of $\cE_\Lambda$ (for $s>\frac32$ and $\delta$ small, $\Lambda\in\mathcal C_s$, which is open and contains the isotropic confinements). Set $\bar v=\frac1N\sum_kv_k$ for $v\in\R^N$. Then, as $\delta\to0$,
\begin{equation}\label{new:eq:shape}
\log a_j-\overline{\log a}=p\,(\delta_j-\bar\delta)+\mathscr O(|\delta|^2),\qquad p=\frac{N+2}{N+2-2s}.
\end{equation}
In other words, to first order the semi-axes of the support are proportional to $\lambda_j^p$, whereas those of the level sets of $\Lambda x\cdot x$ are proportional to $\lambda_j$. The support is therefore more eccentric than the level sets, which correspond to $p=1$, as observed in \cite{chiron}. The exponent $p$ increases with $s$ and decreases with $N$; $p\to1$ as $s\to0$, and $p=\frac{N+2}N$ for $s=1$.
Indeed, by Proposition~\ref{new:thm:convex}, $\alpha=(a_1^2,...,a_N^2)$ is the solution of
\begin{equation}\label{betell}
-\nabla\cV(\alpha)=\lambda_0^{-2}(e^{-2\delta_1},...,e^{-2\delta_N}),
\end{equation} and it is a smooth function of $\delta$. We check that 
\[
-\partial_j\cV(\mathbf 1)=K_{N,s}B(s,q),\qquad \partial^2_{jk}\cV(\mathbf 1)=\frac{K_{N,s}}2(1+2\delta_{jk})B(s,q+1)=\frac{K_{N,s}}2(1+2\delta_{jk})\frac{q}{s+q}B(s,q),
\]
with $q=\frac N2+1-s$.
By homogeneity we may assume $\lambda_0^{-2}=K_{N,s}B(s,q)$, so that $\alpha=\mathbf 1$ for $\delta=0$. Differentiating \eqref{betell} at $\delta=0$ leads to the relation for the variation
\(
\frac{K_{N,s}}2\,\frac{q}{s+q}B(s,q)\,(\mathbf 1\otimes\mathbf 1+2\mathbb I)\,\tilde\alpha=2K_{N,s}B(s,q)\,\tilde\delta,\) 
which simply casts as \[(\mathbf 1\otimes\mathbf 1+2\mathbb I)\,\tilde\alpha=4p\,\tilde\delta,
\]
since $\frac{s+q}q=p$. Projecting onto $\mathbf 1^\perp$, where $\mathbf 1\otimes\mathbf 1$ vanishes, gives $\tilde\alpha-\overline{\tilde\alpha}\,\mathbf 1=2p\,(\tilde\delta-\overline{\tilde\delta}\,\mathbf 1)$. As $\log a_j=\frac12\log\alpha_j$ and $\alpha=\mathbf 1$ at $\delta=0$, this is \eqref{new:eq:shape}.
Figures~\ref{fig:shapes-2d}--\ref{fig:aspect-ratio} illustrate this beyond the linear regime. In the examples of Figures~\ref{fig:shapes-2d} and~\ref{fig:ellipsoid-3d}, in dimensions two and three, the support is more eccentric than the level set of the same area or volume, and increasingly so as $s$ grows.
\\

The case of \emph{ellipsoids of revolution} is of specific interest and it can be addressed easily.
For confinements of the form $\Lambda=\mathrm{diag}(\lambda_1^{-2},\lambda_2^{-2},...,\lambda_2^{-2})$, the support is expected to be an ellipsoid of revolution, with one 
semi-axis $a_1$ and $N-1$ semi-axes $a_2$. This case is well understood since it can be handled by working
with polar coordinates and reducing to the two-dimensional framework, see \cite{Abatangelo, CarrilloShu3d,GM25}.
The support of the minimizer of $\cE_\Lambda$ is always such an ellipsoid when $0<s\le\frac32$.
When $\frac32<s\le2$, we claim that
\begin{equation}\label{cond:ell}
(\lambda_1^{-2},\lambda_2^{-2},...,\lambda_2^{-2})\in\mathcal C_s\quad\text{iff}\quad\frac{\lambda_2^2}{\lambda_1^2}<\frac{N-1}{2s-3}.
\end{equation}
Indeed, $j$ is invariant under the permutations of the last $N-1$ coordinates, so that, by uniqueness, its
minimizer has the form $(\alpha_1,\alpha_2,...,\alpha_2)$. By Theorem~\ref{thm:D}-(c), it has at most one
vanishing coordinate; since $N\ge4$, this can only be $\alpha_1$
(we cannot have $N-1\geq 3$ coordinates that vanish) and 
$(\lambda_1^{-2},\lambda_2^{-2},...,\lambda_2^{-2})\notin\mathcal C_s$ if and only if
$(\lambda_1^{-2},\lambda_2^{-2},...,\lambda_2^{-2})=-\nabla\cV(0,\alpha_2,...,\alpha_2)+\zeta e_1$ for some
$\alpha_2>0$ and $\zeta\ge0$. Since
\[
\frac{\partial_1\cV(0,\alpha_2,...,\alpha_2)}{\partial_2\cV(0,\alpha_2,...,\alpha_2)}
=\frac{\int_0^\infty\tau^{s-\frac52}(\tau+\alpha_2)^{-\frac{N-1}2}\ud\tau}{\int_0^\infty\tau^{s-\frac32}(\tau+\alpha_2)^{-\frac{N+1}2}\ud\tau}
=\frac{B(s-\frac32,\frac N2+1-s)}{B(s-\frac12,\frac N2+1-s)}=\frac{N-1}{2s-3},
\]
we obtain $\zeta=\lambda_1^{-2}-\frac{N-1}{2s-3}\,\lambda_2^{-2}$.
It is 
 nonnegative if and only if
$\lambda_2^2/\lambda_1^2\ge\frac{N-1}{2s-3}$, which leads to \eqref{cond:ell}.
In particular, \eqref{cond:ell} always holds when $\lambda_1\ge\lambda_2$:
elongated ellipsoids never degenerate, and the obstruction only concerns flattened ones.

We use this case as a test of the method above, for $N=4$, $s=\frac74$, where $\frac{N-1}{2s-3}=6$, and
$\lambda_2=1$. For $\lambda_1^{-2}\in\{5,\,5.9,\,5.99,\,5.999\}$, the minimizer of $j$ lies in $(0,\infty)^4$, with
$\alpha_1/\alpha_2=2.2\cdot10^{-4}$, $2.2\cdot10^{-8}$, $2.2\cdot10^{-12}$ and $2.2\cdot10^{-16}$ respectively, that is
$\alpha_1/\alpha_2\simeq2.2\cdot10^{-4}\big(6-\lambda_1^{-2}\big)^4$, which agrees with the behaviour
$\partial_1\cV(\alpha_1,\alpha_2,...,\alpha_2)-\partial_1\cV(0,\alpha_2,...,\alpha_2)\sim c\,\alpha_1^{s-\frac32}$.
For $\lambda_1^{-2}\in\{6.001,\,6.01,\,6.1,\,7,\,10\}$, the minimizer lies on the face $\{\alpha_1=0\}$, and the
computed multiplier $\zeta_1$ agrees with $\lambda_1^{-2}-6$ to a relative accuracy of $10^{-12}$.
Figure~\ref{fig:aspect-ratio} explores the whole range of anisotropies, in any dimension. For $s<1$, the axis
ratio $a_2/a_1$ of the support grows like a power of $\lambda_2/\lambda_1$, with an exponent starting at $p$ and
slightly decreasing for large anisotropies. For $s=\frac74$ and $N=4$, it blows up at $\lambda_2/\lambda_1=\sqrt6$,
in accordance with \eqref{cond:ell}.

For a spread-out spectrum, the deviation from the level sets is not uniform across directions, and it fades as $N$ grows. Take $\lambda_j=10^{-2(j-1)/(N-1)}$, $j\in\{1,...,N\}$, and $s=\frac34$, so that the level sets of $\Lambda x\cdot x$ have axis ratio $\lambda_1/\lambda_N=100$. For $N=10$, the support has axis ratio $a_1/a_N\simeq169$, and the local slope of the points $(\log\lambda_j,\log a_j)$ increases from $1.00$ in the least confined directions to $1.50$ in the most confined ones: the additional flattening is concentrated in the most confined directions. For $N=1000$, $a_1/a_N\simeq101$, and the local slope stays within $1.4\%$ of $1$, which is consistent with $p=1+\mathscr O(1/N)$.

\begin{figure}[ht]
\centering
\includegraphics[width=0.7\textwidth]{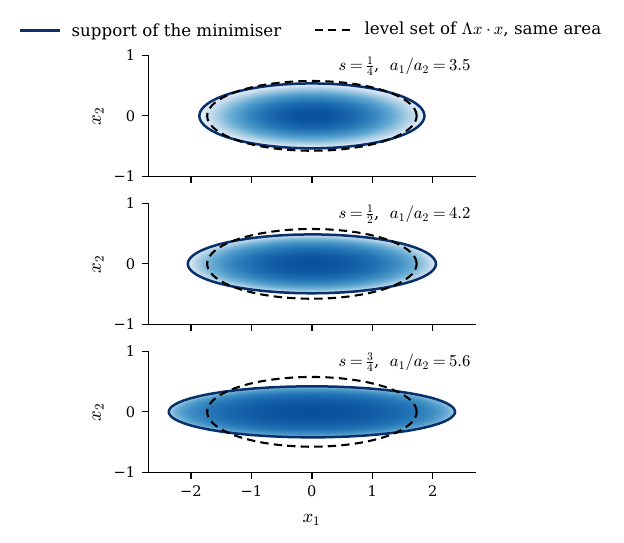}
\caption{minimizers in dimension $N=2$ for $\Lambda=\mathrm{diag}(1,9)$ and $s\in\{\frac14,\frac12,\frac34\}$ (top to bottom). Shading: the density $\varrho_A$ of the minimizer, normalised by its maximum. Solid line: boundary of its support. Dashed line: the level set of $\Lambda x\cdot x$ enclosing the same area. Lengths are rescaled so that both ellipses have area $\pi$. The level sets of $\Lambda x\cdot x$ have axis ratio $3$; the support has axis ratio $3.5$, $4.2$ and $5.6$, against $3^p\approx3.5$, $4.3$ and $5.8$ predicted by~\eqref{new:eq:shape}.}\label{fig:shapes-2d}
\end{figure}

\begin{figure}[ht]
\centering
\includegraphics[width=\textwidth]{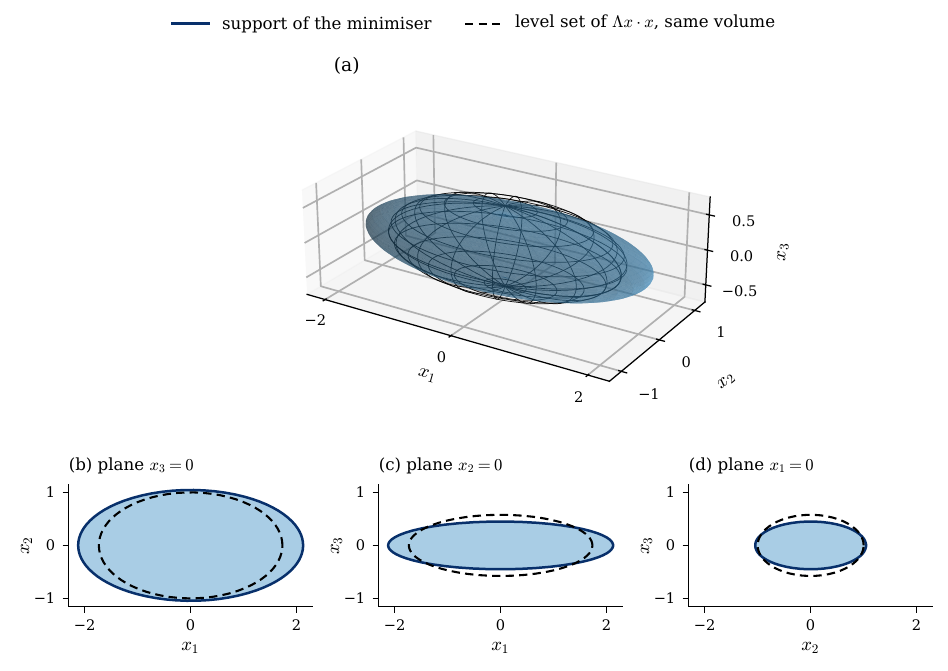}
\caption{minimizer in dimension $N=3$ for $s=\frac34$ and $\Lambda=\mathrm{diag}(1,3,9)$. (a) Support of the minimizer (shaded surface) and the level set of $\Lambda x\cdot x$ enclosing the same volume (wire frame). (b)--(d) Sections by the coordinate planes, at a common scale. Lengths are rescaled so that both ellipsoids have volume $\frac43\pi$. The semi-axes of the support are in the ratios $4.7, 2.3,1$, those of the level set in the ratios $3,1.7,1$.}\label{fig:ellipsoid-3d}
\end{figure}

\begin{figure}[ht]
\centering
\includegraphics[width=\textwidth]{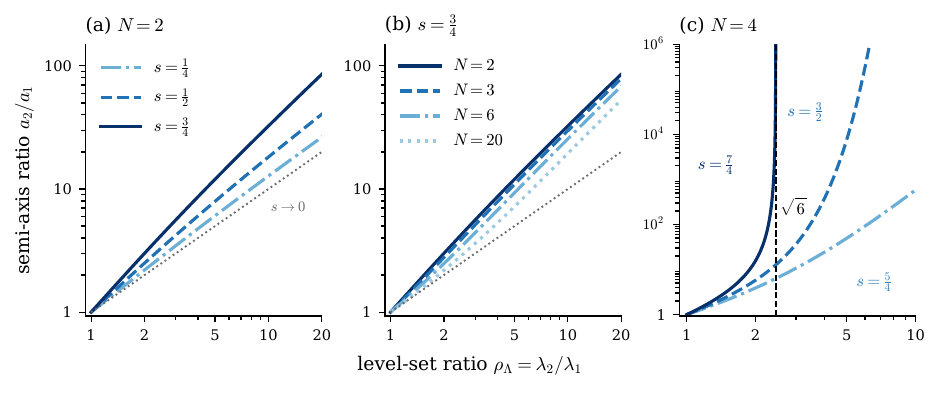}
\caption{Axis ratio $a_2/a_1$ of the support against the axis ratio $\lambda_2/\lambda_1$ of the level sets of $\Lambda x\cdot x$, for $\Lambda=\mathrm{diag}(\lambda_1^{-2},\lambda_2^{-2},...,\lambda_2^{-2})$, $\lambda_2\ge\lambda_1$, on logarithmic axes. Dotted line: $a_2/a_1=\lambda_2/\lambda_1$, the shape of the level sets, which is the limit $s\to0$. (a) $N=2$ and $s\in\{\frac14,\frac12,\frac34\}$. (b) $s=\frac34$ and $N\in\{2,3,6,20\}$. (c) $N=4$ and $s\in\{\frac54,\frac32,\frac74\}$; for $s=\frac74$ the support collapses as $\lambda_2/\lambda_1\to\sqrt6=\big(\frac{N-1}{2s-3}\big)^{1/2}$ (dashed line). Near $\lambda_2/\lambda_1=1$ the curves have slope $p=\frac{N+2}{N+2-2s}$}\label{fig:aspect-ratio}
\end{figure}

\subsection{Admissible confinements when $\frac32<s\le2$}\label{new:sec:num-adm}

Let $\frac32<s\le2$, $s<\frac N2$, and $\Lambda=\mathrm{diag}(\lambda_1^{-2},...,\lambda_N^{-2})$. By Theorem~\ref{thm:D}-(c), the minimizer of $j$ on $[0,\infty)^N$ has at most one vanishing coordinate and 
it lies in $(0,\infty)^N$  if and only if
$(\lambda_1^{-2},...,\lambda_N^{-2})\in\mathcal C_s$. For $s>\frac32$, the integrals  that give $\partial_j \cV(\alpha)$ and  $\partial^2_{jk} \cV(\alpha)$ remain convergent at the points of $[0,\infty)^N$ with exactly one vanishing coordinate (while two vanishing
coordinates would make the integrand of $\partial_k\cV$  behave like $\tau^{s-3}$ near $\tau=0$). This gives a possible test. For $i$ in increasing order of $\lambda_i$, minimize $j$ on the face $\{\alpha_i=0\}$, a strictly convex problem in $N-1$ variables and compute $\zeta_i=\partial_ij$ at the minimizer on the face. By convexity, if $\zeta_i\ge0$ for some $i$, this point is the minimizer of $j$ on $[0,\infty)^N$.
Thus
$(\lambda_1^{-2},...,\lambda_N^{-2})\notin\mathcal C_s$ if and only if $\zeta_i\ge0$ for some $i\in\{1,...,N\}$, as seen in  the proof of Theorem~\ref{thm:D}. 
We stop at the first $\zeta_i\ge0$; if
there is none, the minimizer lies in $(0,\infty)^N$ and is computed as above.

The vectors $-\nabla\cV(\alpha)$, where $\alpha$ has exactly one vanishing coordinate, which are the confinements approached when one semi-axis of the ellipsoid collapses, lie on the boundary of $\mathcal C_s$. For $1<s\le\frac32$, by contrast, the integrand of $\partial_1\cV$ behaves like $\tau^{s-\frac52}$ near $\tau=0$ when $\alpha_1=0$ and is not integrable, so that $-\partial_1\cV(\alpha)\to+\infty$ as $\alpha_1\to0$, whereas the other components remain bounded: a collapsing ellipsoid can only be held by confinements whose anisotropy tends to infinity. This is consistent with $\mathcal C_s=(0,\infty)^N$ for $s\le\frac32$.

Figure~\ref{new:fig:admissible} shows, for $N=4$ and $s=\frac74$, the confinements
$\Lambda=\mathrm{diag}(\lambda_1^{-2},\lambda_2^{-2},2,1)$ that hold an ellipsoidal minimizer. The solid curve
consists of the points
\[
\big(\lambda_1^{-2},\lambda_2^{-2}\big)=\Big(\frac{\partial_1\cV(\alpha)}{\partial_4\cV(\alpha)},
\frac{\partial_2\cV(\alpha)}{\partial_4\cV(\alpha)}\Big),\qquad \alpha=(0,\alpha_2,\alpha_3,1),
\]
where $\alpha_2$ ranges over $[e^{-25},e^5]$ and $\alpha_3$ is determined by
$\partial_3\cV(\alpha)=2\,\partial_4\cV(\alpha)$, a one-dimensional root-finding problem: these are the vectors
$-\nabla\cV(\alpha)$, rescaled so that $\lambda_3^{-2}=2$ and $\lambda_4^{-2}=1$. The dashed curve is its mirror
image, which corresponds to the collapse of the $x_2$-axis. Independently, the test above was run at the
$196$ points $(\lambda_1^{-2},\lambda_2^{-2})$ of a logarithmic grid of $[0.3,100]^2$. The minimizer of $j$ lies in
$(0,\infty)^4$ at the $88$ grid points lying in the region bounded by the two curves, and on the face
$\{\alpha_1=0\}$ or $\{\alpha_2=0\}$ at the $108$ points outside ($54$ each), without exception; the multipliers
satisfied $\lambda_i^2|\zeta_i|\ge0.013$ at all grid points, so that no point was ambiguous.
Two new features appear compared to the simple case of ellipsoids of revolution. First, the threshold
depends on the whole spectrum: as $\lambda_2\to\infty$, the $x_1$-axis collapses when $\lambda_1^{-2}$ reaches
about $6$ ($6.09$ for $\lambda_2^{-2}=0.045$), that is, three times $\lambda_3^{-2}=2$, the second largest
eigenvalue of $\Lambda$, and not six times as when $\lambda_2=\lambda_3=\lambda_4$. Second, the admissible region extends along the diagonal: the confinement
may be very strong in two directions, provided that it is balanced between them. More precisely, as
$\lambda_1,\lambda_2\to0$, the ratio $\lambda_1^{-2}/\lambda_2^{-2}$ tends to $\frac1{2s-3}$ along the solid curve
and to $2s-3$ along the dashed one, here $2$ and $\frac12$ (on the solid curve,
$\lambda_1^{-2}/\lambda_2^{-2}=2.003$ for $\lambda_1^{-2}=4.4\cdot10^3$). Indeed, for
$\alpha=(0,\epsilon,\alpha_3,\alpha_4)$ and $\epsilon\to0$, the substitution $\tau=\epsilon\sigma$ in their integral
expressions shows that $\partial_1\cV$ and $\partial_2\cV$ are of order $\epsilon^{s-2}$, with
\[
\frac{\partial_1\cV(\alpha)}{\partial_2\cV(\alpha)}\longrightarrow
\frac{\int_0^\infty\sigma^{s-\frac52}(\sigma+1)^{-\frac12}\ud\sigma}{\int_0^\infty\sigma^{s-\frac32}(\sigma+1)^{-\frac32}\ud\sigma}
=\frac{B(s-\frac32,2-s)}{B(s-\frac12,2-s)}=\frac1{2s-3},
\]
which is the threshold \eqref{cond:ell} for a collapse inside a plane ($N-1$ replaced by $1$).
The obstruction thus concerns the gap between the two largest eigenvalues of $\Lambda$ rather than its
anisotropy.

\begin{figure}[ht]
\centering
\includegraphics[width=0.55\textwidth]{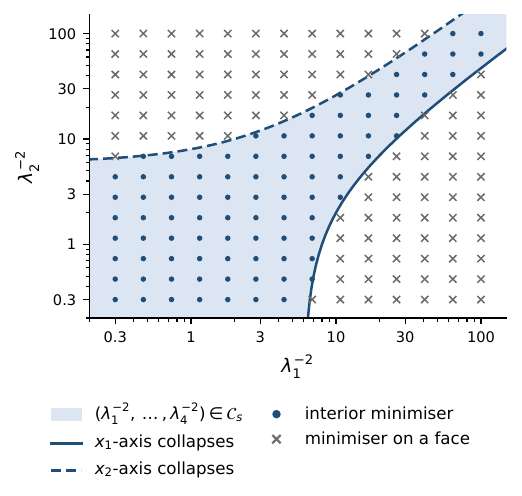}
\caption{Confinements $\Lambda=\mathrm{diag}(\lambda_1^{-2},\lambda_2^{-2},2,1)$ that hold an ellipsoidal minimizer,
for $N=4$ and $s=\frac74$, on logarithmic axes. Shaded: the corresponding slice of $\mathcal C_s$, bounded by the
confinements for which the $x_1$-axis (solid curve) or the $x_2$-axis (dashed curve) of the ellipsoid collapses,
computed from $-\nabla\cV(0,\alpha_2,\alpha_3,1)$. Dots and crosses: grid points at which the minimizer of $j$ on
$[0,\infty)^4$ lies in $(0,\infty)^4$, or on a face $\{\alpha_i=0\}$, respectively.}\label{new:fig:admissible}
\end{figure}

\subsection{Perturbed kernels}\label{new:sec:num-pert}

For $h\not\equiv1$, the map $\cB_h$ is not equivariant and the reduction to a diagonal problem is lost. By Corollary~\ref{new:cor:Bh}, the minimizer is $\varrho_{\Sigma^{-1}}$  where $\Sigma$ is the minimizer of the strictly convex function $\cJ_{h,\Lambda}(\Sigma)=\cV_h(\Sigma)+\Tr(\Lambda\Sigma)$ on $\Symp$, a function of $\frac{N(N+1)}2$ variables. Its gradient is $\Lambda-\cG_h(\Sigma)$, by \eqref{new:eq:first-var}, and its Hessian is
\[
D^2\cJ_{h,\Lambda}(\Sigma)[H,H']=\frac{\kappa_{N,s}}{\gamma_0}\Big(\frac N2-s\Big)\Big(\frac N2+1-s\Big)\int_{\Sph}M_h(\omega)(\Sigma\omega\cdot\omega)^{s-\frac N2-2}(H\omega\cdot\omega)(H'\omega\cdot\omega)\ud\omega ,
\]
for $H,H'\in\Sym$. These are integrals over $\Sph$ of the Fourier symbol $M_h$, which is computed from the expansion of $h$ in spherical harmonics, $M_h=\sum_k\gamma_kh_k$ (see the proof of Lemma~\ref{new:lem:dual-h}). We use the damped Newton method as above, in which the steps are halved until $\Sigma$ remains positive definite and the decrease condition holds. In low dimension the integrals over $\Sph$ are computed by tensor-product quadrature; for large $N$ such an evaluation is unaffordable, and it should be replaced by Monte Carlo integration with uniform samples $\omega=g/|g|$, $g$ standard Gaussian.

Table~\ref{new:tab:pert} reports a test in dimension $N=3$ with $\Lambda=\mathrm{diag}(1,2,4)$ and $h(\theta)=1+\eta\,(\theta_1^2-\theta_2\theta_3-\frac13)$, which is even and not invariant under reflections, so that $A$ is not diagonal. Since $\theta_1^2-\frac13$ and $\theta_2\theta_3$ are spherical harmonics of degree $2$, Lemma~\ref{lem:stein} gives $M_h(\theta)=\gamma_0\big(1-\frac{2s\eta}{3-2s}(\theta_1^2-\theta_2\theta_3-\frac13)\big)$. The integrals over $\mathbb S^2$ were computed with $120\times240$ Gauss--Legendre and trapezoidal nodes; with $200\times400$ nodes the solutions are unchanged, the residual remaining below $10^{-12}$. Newton's method converges in $3$ to $5$ iterations from the solution $\Sigma_1$ for $h\equiv1$, which is diagonal and computed as explained above, and in $6$ to $8$ iterations from an isotropic matrix, for all values of $\eta$ up to $1.1$, where $\min h=0.08$. As an independent check, the residual of the equation \eqref{eq:EL1} was computed at $A=\Sigma^{-1}$ with $\cB_h$ given by \eqref{eq:mK}--\eqref{eq:Bf};
it is at the level of rounding errors, which confirms Lemma~\ref{new:lem:dual-h} and Corollary~\ref{new:cor:Bh}. Since $N=3\le5+2s$ and $h$, $M_h$ are positive, $\varrho_{\Sigma^{-1}}$ is the minimizer of $E_{h,\Lambda}$ in all these cases.

\begin{table}[ht]
\centering\small
\caption{Perturbed kernels, $N=3$, $\Lambda=\mathrm{diag}(1,2,4)$, $h(\theta)=1+\eta\,(\theta_1^2-\theta_2\theta_3-\frac13)$: minima of $h$ and of $M_h/\gamma_0$ on $\mathbb S^2$; numbers of damped Newton iterations for $\cJ_{h,\Lambda}$ from the solution $\Sigma_1$ for $h\equiv1$ and from an isotropic matrix (tolerance $10^{-12}$ on $|\cG_h(\Sigma)-\Lambda|/|\Lambda|$); relative residual $|\det(A)^{1/2}\cB_h(A)-m_{N,s}\Lambda|/|m_{N,s}\Lambda|$ of \eqref{eq:EL1} at $A=\Sigma^{-1}$, with $\cB_h$ computed from $h$ by \eqref{eq:mK}--\eqref{eq:Bf}; relative distance $|\Sigma-\Sigma_1|/|\Sigma_1|$; relative size $|A-\mathrm{diag}\,A|/|A|$ of the off-diagonal part of $A$ (Frobenius norms).}\label{new:tab:pert}
\setlength{\tabcolsep}{5pt}
\begin{tabular}{cc|cc|cc|c|cc}
 & & & & \multicolumn{2}{c|}{Newton iterations} & residual & & \\
$s$ & $\eta$ & $\min h$ & $\min M_h/\gamma_0$ & from $\Sigma_1$ & isotropic & of \eqref{eq:EL1} & $\frac{|\Sigma-\Sigma_1|}{|\Sigma_1|}$ & $\frac{|A-\mathrm{diag}A|}{|A|}$\\ \hline
0.3 & 0.1 & 0.92 & 0.98 & 3 & 7 & $5\cdot10^{-14}$ & 0.005 & 0.005\\
0.3 & 0.3 & 0.75 & 0.95 & 4 & 8 & $5\cdot10^{-14}$ & 0.015 & 0.016\\
0.3 & 0.6 & 0.50 & 0.90 & 4 & 7 & $5\cdot10^{-14}$ & 0.030 & 0.031\\
0.3 & 0.9 & 0.25 & 0.85 & 4 & 7 & $5\cdot10^{-14}$ & 0.044 & 0.045\\
0.3 & 1.1 & 0.08 & 0.82 & 4 & 7 & $5\cdot10^{-14}$ & 0.054 & 0.054\\ \hline
0.75 & 0.1 & 0.92 & 0.93 & 4 & 7 & $6\cdot10^{-14}$ & 0.022 & 0.025\\
0.75 & 0.3 & 0.75 & 0.80 & 4 & 7 & $6\cdot10^{-14}$ & 0.068 & 0.072\\
0.75 & 0.6 & 0.50 & 0.60 & 5 & 6 & $6\cdot10^{-14}$ & 0.140 & 0.133\\
0.75 & 0.9 & 0.25 & 0.40 & 5 & 6 & $6\cdot10^{-14}$ & 0.216 & 0.185\\
0.75 & 1.1 & 0.08 & 0.27 & 5 & 6 & $5\cdot10^{-14}$ & 0.271 & 0.216
\end{tabular}
\end{table}

\subsection{On the smallness assumption in Theorem~C}\label{new:sec:counter}

For $N\le 5+2s$, that is $N\le6$ when $s<1$, \cite[Theorem~1.1]{FMMRSV} shows, after the change of variables $y=\Lambda^{1/2}x$, that the conclusion of Theorem~\ref{thm:B} holds as soon as $h>0$ and $M_h>0$; by Corollary~\ref{new:cor:Bh}, the minimizer is then $\varrho_A$, with $A$ the unique solution of \eqref{eq:EL1}.
For $N>5+2s$ the situation seems to be different.

Let $h\in C^0(\Sph)$ be even, with $\min h>0$ and $\min M_h>0$, let $A\in\Symp$, and set $\Lambda=\det(A)^{1/2}m_{N,s}^{-1}\cB_h(A)$. By Corollary~\ref{new:cor:Bh}, $A$ is the only matrix for which the normalized profile $\varrho_A$ satisfies the first Euler--Lagrange condition \eqref{EL1}. 
 Consequently, the minimizer of
$E_{h,\Lambda}$ is of the form $\varrho_{A'}$ with $A'\in\Symp$ if and only if it is $\varrho_A$,
and, by Corollary~\ref{cor:min}, this holds if and only if $\phi_{h,A}\ge0$ on $\R^N$.
We have tested this condition numerically with $A=\mathbb I$, perturbed by axisymmetric kernels $h(\theta)=f(\theta_1)$, and points $x=r\,e_1$, $r>1$. By \eqref{eq:gap-slicing}, $\phi_{h,\mathbb I}(re_1)$ depends linearly on $f$, and we minimize it by linear programming over even polynomials $f$ of degree at most $40$, normalized by $\frac1{|\Sph|}\int_{\Sph}h\ud\theta=1$, under the constraints $h\ge10^{-3}$ and $M_h\ge10^{-3}\gamma_0$, imposed on a fine grid and checked a posteriori on a grid twenty times finer; $M_h$ is computed from the multipliers $\gamma_k$ of Lemma~\ref{lem:stein} acting on zonal harmonics. Table~\ref{new:tab:counter} gives the smallest value found of $\frac{\phi_{h,\mathbb I}(re_1)}{\phi_{1,\mathbb I}(re_1)}$ for $r\in\{1.02,1.05,1.1,1.3,2\}$.

\begin{table}[ht]
\centering\small
\caption{Smallest value found for the normalised gap $\frac{\phi_{h,\mathbb I}(re_1)}{\phi_{1,\mathbb I}(re_1)}$, $r\in\{1.02,1.05,1.1,1.3,2\}$, over axisymmetric kernels with $h\ge10^{-3}$ and $M_h\ge10^{-3}\gamma_0$. ``n.c.'' (no conclusion): the candidates found slightly violate $h\ge0$ between the grid points. For $N=6$ the value found equals the margin $10^{-3}$ imposed on $h$ and on $M_h/\gamma_0$.
}\label{new:tab:counter}
\begin{tabular}{c|cccc}
 & $N=6$ & $N=7$ & $N=8$ & $N=10$\\ \hline
$s=0.55$ & $10^{-3}$ & $-1.0\cdot10^{-2}$ & $-1.9\cdot10^{-2}$ & n.c. \\
$s=0.75$ & $10^{-3}$ & $-5.0\cdot10^{-2}$ & $-1.3\cdot10^{-1}$ & $-2.0\cdot10^{-1}$\\
$s=0.95$ & $10^{-3}$ & n.c. & $-3.2\cdot10^{-1}$ & $-5.5\cdot10^{-1}$
\end{tabular}
\end{table}

For $N=6$, the smallest value found is $1.0\cdot10^{-3}$ for the three values of $s$, that is,
exactly the margin imposed on $h$ and $M_h$: the optimal kernels sit on the constraints
$h\ge10^{-3}$ and $M_h\ge10^{-3}\gamma_0$, and no kernel with a negative gap was found, in
agreement with  \cite{FMMRSV}. For $s=0.95$, the case $N=7$ lies just above the threshold $5+2s=6.9$. As controls, for $h\equiv1$ formula \eqref{eq:gap-slicing} agrees with \eqref{eq:gap0} to about $10^{-5}$, and for $s=0.4$ all minima are positive, as Lemma~\ref{prop:slicing-positive} requires. The negative values occur close to the boundary of the ball (the best value of $r$ is $1.02$), and the minimizing kernels concentrate on the directions of the lines through $x$ that graze $\partial B$, along which the one-dimensional gaps are negative, see Remark~\ref{rem:s-large}.

These experiments suggest that, for $\frac12<s<1$ and $N>5+2s$, the positivity of $h$ and of $M_h$ does not ensure the second Euler--Lagrange condition, so that an additional assumption, such as the smallness of $h-1$ in Theorem~\ref{thm:B}, cannot be dispensed with.
They also suggest that 
 the restriction $N-2s\le5$ of \cite{FMMRSV} is sharp for the second Euler--Lagrange condition, just as Theorem~\ref{thm:D}-(c) shows that the restriction $s\le\frac32$ of \cite{FMMRSV} is needed for the first one. A heuristic explanation is suggested by Remark~\ref{rem:s-large}.

\section*{Acknowledgements}
This work has benefited from many fruitful discussions with Antoine Mellet (University of Maryland) made possible by the
support of the CNRS International Research Project KinEq; his encouragement is warmly acknowledged.

 \section*{AI usage disclosure}
Claude (version Opus 5.5, through academic subscription) has been used 
sporadically to explore candidate proof strategies, in particular methods based on analytical continuation,  test preliminary ideas, and double-check  explicit computations. It has provided a Python code
under guided instructions, which has permitted the simulations and realization of the illustrations. 
All mathematical arguments, proofs, and final text were independently verified and written by the author, who takes full responsibility for the content of this manuscript.

 \bibliography{Ellipsoid_Riesz}

@article{chiron,
author={Barr\'e, J. and Chiron, D. and  Goudon, T. and  Masmoudi, N.},
title={From {V}lasov-{P}oisson and {V}lasov-{P}oisson-{F}okker-{P}lanck systems to incompressible {E}uler equations: the case with finite charge},
 journal={J. \'Ecole Polytechnique}, volume={2}, year={2015}, pages={ 247-296},}

@article{ARO20,
author={N. Abatangelo and X. Ros-Oton}, title={Obstacle problems for integro-differential operators:
higher regularity of free boundaries}, journal={Adv. Math.}, volume={ 360}, year={ 2020}, pages={article no. 106931},}

@book{DLMF,
editor={F.~W.~J.~Olver and D.~W.~Lozier and R.~F.~Boisvert and C.~W.~Clark},
title={{NIST} Handbook of Mathematical Functions},
publisher={Cambridge University Press}, address={Cambridge}, year={2010},
note={Online version: NIST Digital Library of Mathematical Functions, \url{https://dlmf.nist.gov/}},}

@book{FG,
title={Distributions, analyse de {F}ourier, \'equations aux d\'eriv\'ees partielles},
author={F. Golse}, publisher={Ecole Polytechnique}, year={2020},}

@book{Lan,
author={N. S. Landkof}, title={Foundations of Modern Potential Theory},
publisher={Springer}, series={Die Grundlehren der Mathematischen Wissenschaften}, volume={180},year={1972},}

@article{Fuglede,
author={B. Fuglede}, title={On the theory of potentials in locally compact spaces}, journal={Acta Math.}, volume={ 103}, year={1960}, pages={139-215},}

@book{LAPACK,
  author    = {Anderson, E. and Bai, Z. and Bischof, C. and Blackford, S. and Demmel, J. and Dongarra, J. and Du Croz, J. and Greenbaum, A. and Hammarling, S. and McKenney, A. and Sorensen, D.},
  title     = {{LAPACK} Users' Guide},
  edition   = {Third},
  publisher = {SIAM, Philadelphia, PA},
  year      = {1999},
  doi       = {10.1137/1.9780898719604},
}

@book{BoydVandenberghe,
  author    = {Boyd, S. and Vandenberghe, L.},
  title     = {Convex Optimization},
  publisher = {Cambridge University Press, Cambridge},
  year      = {2004},
  doi       = {10.1017/CBO9780511804441},
}

@article{TrefethenWeideman,
  author  = {Trefethen, L. N. and Weideman, J. A. C.},
  title   = {The exponentially convergent trapezoidal rule},
  journal = {SIAM Rev.},
  volume  = {56},
  number  = {3},
  year    = {2014},
  pages   = {385--458},
  doi     = {10.1137/130932132},
}

@article{Hager,
  author  = {Hager, W. W.},
  title   = {Updating the inverse of a matrix},
  journal = {SIAM Rev.},
  volume  = {31},
  number  = {2},
  year    = {1989},
  pages   = {221--239},
  doi     = {10.1137/1031049},
}

@book{GT,
  author    = {Gilbarg, D. and Trudinger, N. S.},
  title     = {Elliptic Partial Differential Equations of Second Order},
  series    = {Classics in Mathematics},
  publisher = {Springer-Verlag, Berlin},
  year      = {2001},
  note      = {Reprint of the 1998 edition},
  doi       = {10.1007/978-3-642-61798-0},
}

@article{Ferr,
author={N.~M.~Ferrers},
title={On the potentials of ellipsoids, ellipsoidal shells, elliptic laminae and elliptic
rings of variable densities},
journal={Quart. J. Pure Appl. Math.}, volume={14}, year={1877}, pages={1--22},}

@book{Chand,
author={S.~Chandrasekhar},
title={Ellipsoidal Figures of Equilibrium},
publisher={Yale University Press}, address={New Haven}, year={1969},}

@article{Dyda,
author={B.~Dyda},
title={Fractional calculus for power functions and eigenvalues of the fractional {L}aplacian},
journal={Fract. Calc. Appl. Anal.}, volume={15}, number={4}, year={2012}, pages={536--555},
note={arXiv:1103.3387},}

@book{BCD,
title={Fourier Analysis and Nonlinear Partial Differential Equations},
author={H. Bahouri and J.-Y. Chemin and R. Danchin},
publisher={Springer}, year={2011}, series={Grundlehren der mathematischen Wissenschaften}, volume={343},}

@book{Aba,
author={N. Abatangelo and S. Dipierro and  E. Valdinoci}, title={A gentle invitation to the fractional world}, year={2025},
series={Unitext}, volume={176},
publisher={Springer},}

@article{BMS, 
author={A. Blanchet and  P. Mossay and F. Santambrogio}, 
title={Existence And Uniqueness Of Equilibrium For A Spatial Model Of Social Interactions},
year={2016}, journal={Int. Econ. Rev.}, volume={ 57}, number={1}, pages={31-60},}

@misc{PG,
author={P. Garrett}, title={Harmonic analysis on spheres}, 
note={Lecture Notes at University of Minnesota (Math 8207-8208), \url{http://www.math.umn.edu/\~garrett/m/mfms/notes 2013-14/09 spheres.pdf}}, 
year={2014},}

@article{Abatangelo,
title={
Fractional Laplacians on ellipsoids},
author={
    N. Abatangelo and 
    S. Jarohs and  
    A. Salda{\~n}a},
journal={Math. in Engineering},
year={2021}, volume={3}, number={5}, pages={1-34},}

@book {Kellogg,
    AUTHOR = {Kellogg, O. D.},
     TITLE = {Foundations of potential theory},
    series = {Die Grundlehren der
              Mathematischen Wissenschaften}, volume={ 31},
 PUBLISHER = {Springer-Verlag},
 note={Reprint from the first edition of 1929},
      YEAR = {1967},
     PAGES = {ix+384},
}

@article{Furman_1994,
author={Furman, M. A.},
title={Compact complex expressions for the electric field of two-dimensional 
elliptical charge distributions},
journal={Am. J. Phys.}, year={1994}, volume={62 (12)},  
pages={1134-1140},
}

@article{PLLcomp,
author={P.-L. Lions}, title={ The concentration-compactness principle in the calculus of variations. The locally compact
case. {I}}, journal={ Ann. Inst. H. Poincar\'e Anal. Non Lin\'eaire}, volume={1}, number={2}, pages={109-145}, year={1984},}

@article{Bailo,
title={Aggregation-diffusion Equations for Collective Behavior in the Sciences},
author={ R. Bailo and  J. A. Carrillo and D. G\'omez-Castro}, year={2024},journal={SIAM News},}

@article{ShuTadmor,
title={Newtonian repulsion and radial confinement:
Convergence toward steady state},
author={R. Shu and E. Tadmor},
journal={Math. Mod. Meth. Appl. Sci.},
volume={31}, number={ 7}, year={2021}, pages={ 1297-1321},}

@article{Simione,
title={Existence of Ground States of Nonlocal-Interaction Energies}, 
year={ 2015}, journal={J.  Stat. Phys.}, volume={ 159}, number={4}, pages={972-986}, 
author={R. Simione and
D. Slep\v{c}ev and
I. Topaloglu},}

@article{Lieb,
journal={Ann. Sc. Norm. Super. Pisa Cl. Sci.}, number={5},
volume={ XXII}, year={2021}, pages={1241-1263},
title={Proof of spherical flocking
based on quantitative rearrangement inequalities}, author={R. L. Frank and E. H. Lieb},}

@article{Carr2,
author={J. A. Ca{\~n}izo and J. A. Carrillo and F. Patacchini}, title={Existence of compactly supported
global minimizers for the interaction energy}, journal={Arch. Ration. Mech. Anal.}, volume ={217}, year={ 2015},
pages={1197-1217},}

@article{Carr1,
author={D. Balagu\'e and  J. A. Carrillo and T. Laurent and G. Raoul}, title={Nonlocal interactions by
repulsive-attractive potentials: Radial instability}, journal={Physica D}, volume={ 260}, number={1}, year={2013}, pages={ 5-25},}

@article{Choksi,
journal={Ann. IHP Anal. non lin.},
volume={ 32}, number={6}, year={2015}, pages={1283-1305},
title={On minimizers of interaction functionals with competing attractive and repulsive potentials},
author={R. Choksi and R. C. Fetecau and I. Topaloglu},}

@article{Vic2,
	Author = {Vicsek, T. and Zafeiris, A.},
	Journal = {Phys. Reports},
	Number = {3--4},
	Pages = {71--140},
	Title = {Collective motion},
	Volume = {517},
	Year = {2012}}

@article{Xue,
title={
Macroscopic equations for bacterial chemotaxis: integration of detailed 
biochemistry of cell signaling}, 
author={Xue, C.}, journal={J. Math. Biol.}, year={ 2015}, volume={ 70}, pages={1--44},}

@article{fish,
author = {C. K. Hemelrijk and H. Hildenbrandt}, title={ Self-organized shape and frontal density of fish schools},
journal={Ethology},
volume={
114},
pages={245-254},
	Year = { 2008},}

@article{bact,
author = {A. L. Koch and D. White}, title={ The social lifestyle of myxobacteria},
journal={BioEssays},
volume={ 20}, number={12}, pages={1030-1038},
	Year = {1998},}

@article{Fourc,
author = {A. Dussutour and S.C. Nicolis and J.-L. Deneubourg and V. Fourcassi\'e}, title={Collective decision in ants under crowded
conditions},
journal={ Behavioral Ecology and Sociobiology},
volume={ 61},
pages={17-30},
	Year = {2006},}

@article{Amo,
author={Amorim, P.}, title={Modeling ant foraging: A chemotaxis approach with
pheromones and trail formation}, journal={J. Theor. Biol.},  volume={385},
pages={160-173}, year={2015},}

@article{Parrish,
author = {J. Parrish and L. Edelstein-Keshet}, title={ Complexity, pattern, and evolutionary trade-offs
 in animal aggregation},
journal={
Science},
volume={284}, number={5411}, pages={99 -101},
	Year = {1999},}

@article{Pain,
title={Mathematical models for chemotaxis and their applications in self-organisation phenomena},
author={Painter, K. J.},
journal={J. Theor. Biol.},
volume={481}, year={2019}, pages={162-182},}

@article{CuS1,
	Author = {Cucker, F. and Smale, S.},
	Journal = {Japan. J. Math.},
	Pages = {197-- 227},
	Title = {On the mathematics of emergence},
	Volume = {2},
	Year = {2007}}

@article{CuS2,
	Author = {Cucker, F. and Smale, S.},
	Journal = {IEEE Trans. Automat. Control},
	Pages = {852--862},
	Title = {Emergent behavior in flocks},
	Volume = {52},
	Year = {2007}}

@article{CMMRSV1,
author={J.~A.~Carrillo and  J.~Mateu and  M.~G.~Mora and  L.~Rondi and  L.~Scardia and J.~Verdera},
title={The ellipse law: {K}irchhoff meets dislocations},
journal={Comm. Math. Phys.}, volume={373},  year={2020}, pages={507--524},}

@article{CMMRSV2,
author={J.~A.~Carrillo and  J.~Mateu and M.~G.~Mora and  L.~Rondi and  L.~Scardia and  J.~Verdera},
title={The equilibrium measure for an anisotropic nonlocal energy},
journal={Calc. Var. Partial Differential Equations}, volume={60}, number={3}, year={2021}, pages={article no. 109},}

@article{MMRSV2,
author={J.~Mateu and  M.~G.~Mora and  L.~Rondi and  L.~Scardia and  J.~Verdera},
title={Explicit minimisers of some nonlocal anisotropic energies: a short proof},
journal={Izv. Math.}, volume={85}, number={3}, year={2021}, pages={468--482},}

@article{MMRSV,
author={J.~Mateu and  M.~G.~Mora and  L.~Rondi and  L.~Scardia and  J.~Verdera},
title={Stability of ellipsoids as the energy minimisers of perturbed {C}oulomb energies},
journal={SIAM J. Math. Anal.},  volume={ 55}, number={ 4}, pages={3650--3676},  year={2023},}

@book{ST,
author={E.~B.~Saff and  V.~Totik},
title={Logarithmic Potentials with External Fields},
series={Die Grundlehren der Mathematischen Wissenschaften}, volume={ 316},
publisher={Springer-Verlag}, year={1997},}

@book{Stein,
author={E.~M.~Stein},
title={Singular Integrals and Differentiability Properties of Functions},
publisher={Princeton University Press}, year={1970},}

@book{SW,
author={E.~M.~Stein and G.~Weiss},
title={Introduction to Fourier Analysis on Euclidean Spaces},
publisher={Princeton University Press}, year={1971},}

@article{CDM,
author={J. A. Carrillo and  M. G. Delgadino and A. Mellet}, title={Regularity of local minimizers of the interaction energy via obstacle problems}, journal={Comm. Math. Phys.}, volume={ 343}, year={2016}, pages={ 747-781},}

@article{CaVa,
author={L. A. Caffarelli and J. L. V\'azquez}, title={ Asymptotic behaviour of a porous medium
equation with fractional diffusion}, journal={ Discrete Contin. Dyn. Syst.}, volume={ 29}, pages={1393-1404},
year={2011},}

@article {CarrilloShu,
    AUTHOR = {Carrillo, J. A. and Shu, R.},
     TITLE = {From radial symmetry to fractal behavior of aggregation
              equilibria for repulsive-attractive potentials},
   JOURNAL = {Calc. Var. Partial Differential Equations},
  FJOURNAL = {Calculus of Variations and Partial Differential Equations},
    VOLUME = {62},
      YEAR = {2023},
    NUMBER = {1},
     PAGES = {Paper No. 28, 61},
      ISSN = {0944-2669,1432-0835},
   MRCLASS = {49J20 (49K20)},
  MRNUMBER = {4507152},
       DOI = {10.1007/s00526-022-02368-4},
       URL = {https://doi.org/10.1007/s00526-022-02368-4},
}

@article{Balag,
title={Dimensionality of local minimizers of the interaction energy},
author = {D. Balagu\'e and J. A. Carrillo and T. Laurent and G. Raoul}, 
journal={Arch. Ration. Mech. Anal.},
volume={209},
pages={ 1055-1088},
	Year = {2013},}

@article{FrMa,
      title={Minimizers for an aggregation model with attractive-repulsive interaction}, 
      author={R. L. Frank and R. W. Matzke},
      journal={ Arch. Rational Mech. Anal.}, volume={249}, year={2025}, pages={article no. 15},}

@article{DuSe,
author={M. Duerinckx and S. Serfaty},
title={Mean-field dynamics for Ginzburg-Landau vortices with
pinning and forcing},
journal={Ann. PDE}, volume={ 4}, year={2018},pages={article no. 19},}

@techreport{Ser_bk,
author={S. Serfaty},
title={Lectures on {C}oulomb and {R}iesz gases}, year={2024}, note={arXiv:2407.21194},institution={Courant Institute Math. 
Sci.},}

@article{RS,
author={M. Rosenzweig and  S. Serfaty},
title={The lake equation as a supercritical mean-field limit}, 
 journal={J. \'Ecole Polytechnique}, volume={12}, year={2025}, pages={1019-1068},}

@article {Imbert,
    AUTHOR = {Biler, P. and Imbert, C. and Karch, G.},
     TITLE = {The nonlocal porous medium equation: {B}arenblatt profiles and
              other weak solutions},
   JOURNAL = {Arch. Ration. Mech. Anal.},
  FJOURNAL = {Archive for Rational Mechanics and Analysis},
    VOLUME = {215},
      YEAR = {2015},
    NUMBER = {2},
     PAGES = {497--529},
      ISSN = {0003-9527,1432-0673},
   MRCLASS = {35K59 (35C05 35C06 35K15 35R11 76S05)},
  MRNUMBER = {3294409},
MRREVIEWER = {Maria\ Chiricotto},
       DOI = {10.1007/s00205-014-0786-1},
       URL = {https://doi.org/10.1007/s00205-014-0786-1},
}

@techreport{GM25,
title={Constrained hydrodynamic flocking models in the limit of large
attraction-repulsion interactions}, author={T. Goudon and A. Mellet},
year={2026}, institution={Universit\'e C\^ote d'Azur-CNRS}, note={arXiv:2511.01721},}

@techreport{GM26,
title={Constrained hydrodynamic flocking models in the limit of large
attraction-repulsion interactions: unbounded density profiles}, author={T. Goudon and A. Mellet},
year={2027}, institution={Universit\'e C\^ote d'Azur-CNRS},}

@article {CarrilloShu3d,
    AUTHOR = {Carrillo, J. A. and Shu, R.},
     TITLE = {Minimizers of $3{D}$ anisotropic interaction energies},
journal={
Adv. Calc. Var.},
volume ={17},number={ 3},
year={2024},pages={775-803},}

@article {CarrilloShu2d,
    AUTHOR = {Carrillo, J. A. and Shu, R.},
     TITLE = {Global minimizers of a large class of anisotropic attractive-repulsive interaction energies in $2{D}$},
journal={Comm. Pure Appl. Math.},
year={2024},volume={77}, number={2},
pages={1353-1404
},
}

@article{FMMRSV,
author={R.~L.~Frank and J.~Mateu and M.~G.~Mora and L.~Rondi and L.~Scardia and J.~Verdera},
title={Explicit minimisers for anisotropic {R}iesz energies},
journal={Calc. Var. Partial Differential Equations},
year={2026}, pages={article 34}, volume={65},
note={Published online; doi:10.1007/s00526-025-03185-1. Also arXiv:2504.11644},}

@article{MMRSV3,
author={J.~Mateu and M.~G.~Mora and L.~Rondi and L.~Scardia and J.~Verdera},
title={Explicit minimisers for anisotropic {C}oulomb energies in {3D}},
journal={Adv. Math.}, volume={434}, year={2023}, pages={article no. 109333},}

@article{CSW,
author={D.~Chafa\"{\i} and E.~B.~Saff and R.~S.~Womersley},
title={Threshold condensation to singular support for a {R}iesz equilibrium problem},
journal={Anal. Math. Phys.}, volume={13}, year={2023}, pages={article no. 19},}

@book{GS,
author={I.~M.~Gel'fand and G.~E.~Shilov},
title={Generalized Functions. {V}ol.~1: {P}roperties and Operations},
publisher={Academic Press}, address={New York}, year={1964},}
\bibliographystyle{plain}

\end{document}